\documentclass{amsart}

\usepackage[english]{babel}
\usepackage[utf8]{inputenc}
\usepackage[T1]{fontenc}
\usepackage{amsmath}
\usepackage{amsfonts}
\usepackage{mathrsfs}
\usepackage{mathtools}
\mathtoolsset{showonlyrefs}

\usepackage{esint}
\usepackage[colorlinks=true, allcolors=red, linktocpage=true]{hyperref}
\usepackage{amssymb}
\usepackage{graphicx}
\usepackage{commath}
\usepackage{cases}
\usepackage{bm}
\usepackage{dsfont}
\usepackage{xcolor}
\usepackage{verbatim}
\usepackage{todonotes}

\usepackage{amsthm}

\theoremstyle{plain}

\newtheorem{thm}{Theorem}[section]
\newtheorem{prop}[thm]{Proposition}
\newtheorem{lem}[thm]{Lemma}

\newtheorem{cor}[thm]{Corollary}

\newtheorem{thmx}{Theorem}

\numberwithin{equation}{section}

\theoremstyle{definition}

\newtheorem{defn}[thm]{Definition}

\newtheorem{rem}[thm]{Remark}

\newtheorem{notation}[thm]{Notation}

\makeatletter
\newcommand*{\rom}[1]{\expandafter\@slowromancap\romannumeral #1@}
\makeatother

\newcommand{\ve}{\varepsilon}

\newcommand{\DistTree}{{\delta}}

\newcommand{\B}{\mathbb{B}}
\newcommand{\C}{\mathbb{C}}

\newcommand{\N}{\mathbb{N}}

\newcommand{\R}{\mathbb{R}}

\newcommand{\Z}{\mathbb{Z}}

\newcommand{\calB}{\mathcal{B}}

\newcommand{\calD}{\mathcal{D}}

\newcommand{\calF}{\mathcal{F}}
\newcommand{\calH}{\mathcal{H}}
\newcommand{\calI}{\mathcal{I}}
\newcommand{\calL}{\mathcal{L}}
\newcommand{\calM}{\mathcal{M}}

\newcommand{\calQ}{\mathcal{Q}}

\newcommand{\calS}{\mathcal{S}}

\newcommand{\diam}{\mathrm{diam}}

\def\dist{\mathop\mathrm{dist}}
\def\supp{\mathop\mathrm{supp}}

\newcommand{\WCD}{\mathrm{WCD}}
\newcommand{\WLLC}{\mathrm{WLLC}}
\newcommand{\UR}{\mathrm{UR}}
\newcommand{\LLC}{\mathrm{LLC}}
\newcommand{\cubes}{\mathcal{D}}

\newcommand{\metricreg}{H}
\newcommand{\metrichatreg}{\hat{H}}
\newcommand{\boundaryhatreg}{\hat{\Gamma}}

\newcommand{\unionreg}{U}

\newcommand{\badLLC}{\mathcal{B}_{\mathrm{LLC}}}
\newcommand{\badWCD}{\mathcal{B}_{\mathrm{CD}}}
\newcommand{\badCD}{\mathcal{B}_{\mathrm{CD}}}
\newcommand{\goodLLC}{\mathcal{G}_{\mathrm{LLC}}}
\newcommand{\goodWCD}{\mathcal{G}_{\mathrm{CD}}}
\newcommand{\badlarge}{\calB_{\mathrm{Large}}}

\newcommand{\tree}{T}

\newcommand{\Corona}{\Lambda}
\newcommand{\nspaces}{\mathcal{N}}

\newcommand{\jordan}{\mathcal{J}}
\newcommand{\unionjordan}{\mathcal{UJ}}
\newcommand{\cuberatio}{\varrho}
\newcommand{\zd}{\zeta}

\newcommand{\Cregularity}{C_{AR}}
\newcommand{\Cchord}{C_{0}}

\newcommand{\Csmooth}{C_0}
\newcommand{\Cneighbours}{C_1}
\newcommand{\Ctopball}{C_2}
\newcommand{\Cseparation}{C_3}
\newcommand{\CHdomain}{C_4}

\title[Weak constant density planes are UR]{Uniformly rectifiable metric spaces: Weak constant density planes are UR}

\author{David Bate}

\address{David Bate\\
	Mathematics Institute \\
	Zeeman Building \\
	University of Warwick \\
	Coventry, CV4 7AL.}

\email{david.bate@warwick.ac.uk}

\author{Matthew Hyde }

\address{Matthew Hyde \\ University of Jyv\"askyl\"a
\\
Department of Mathematics and Statistics
\\
P.O. Box 35 (MaD)
\\
FI-40014 University of Jyv\"askyl\"a, Finland}
\email{matthew.j.hyde@jyu.fi}

\author{Raanan Schul}

\address{Raanan Schul\\
	Department of Mathematics \\
	Stony Brook University \\
	NY 11794-3651.}

\email{raanan.schul@stonybrook.edu}

\thanks{D. Bate and M. Hyde are supported by the European Union's Horizon 2020 research and innovation programme (Grant agreement No. 948021). M. Hyde is also supported by the Research Council of Finland via the project \textit{Quantitative differentiability and rectifiability in metric spaces}, grant no. 363800. R. Schul is supported by the National Science Foundation under Grant No. DMS-2154613}


\begin{document}

	    \begin{abstract}
        In Euclidean space, the connection between rectifiability and density is well understood, as is the connection between uniform rectifiability and quantitative approximate density information.
        We study the quantitative connection for metric spaces, specifically, for geodesic planes.
        On route we study spaces with quantitative control over local linear contractibility constants. We conclude with a characterization of uniformly rectifiable geodesic metric planes.
\end{abstract}

\maketitle

	\tableofcontents

    \section{Introduction}\label{s:intro}

A set $E\subset \R^n$ is called \textit{$k$-rectifiable} if $0<\calH^k(E)<\infty$ and, up to a set of zero $\calH^k$-measure, is contained in a countable union of Lipschitz images of $\R^n$. Here, $\calH^k$ is the $k$-dimensional Hausdorff measure.  Equivalently, one may replace the requirement of Lipschitz with $C^1$ regularity. In this way, rectifiable sets generalize the notion of manifolds. Rectifiability dates back to Besicovitch \cite{besicovitch1928fundamental}, and admits many equivalent characterizations. For instance, it can be characterized by looking at pointwise tangents almost everywhere \cite{marstrand1961hausdorff,mattila1975hausdorff}, or by looking at pointwise density almost everywhere \cite{marstrand1961hausdorff,mattila1975hausdorff,besicovitch1938fundamental}.
That is, these articles obtain characterisations of rectifiability of $E\subset \R^n$ in terms of the existence of the limit, as $r\to 0$, of $\calH^k(E\cap B(x,r))(2r)^{-k}$, for $\calH^k$ almost every $x\in E$ (and provided the limit equals 1 in the case of \cite{marstrand1961hausdorff,mattila1975hausdorff}).
The work of Preiss \cite{preiss1987geometry} finally completed the picture by showing that rectifiability of a measure $\mu$ on $\R^n$ follows from the existence of the limit $\mu(B(x,r))/r^k$ $\mu$-a.e.

Uniform rectifiability is a well-studied and natural quantitative analogue of rectifiability, introduced in \cite{david1991singular,david1993analysis}. 
David--Semmes \cite[Part III, Chapter 5]{david1993analysis} introduced the notion of \emph{weak constant density} and proved that uniformly $k$-rectifiable subsets of $\R^n$ satisfy this condition.
They also prove the converse statement for $k=1,2$ and $n-1$.
Tolsa \cite{tolsa2015uniform} proves the converse for general $k$.
Another quantitative variant of this problem was considered in \cite{chousionis2016square}.

In the metric setting, the study of rectifiability date  back to Kirchheim \cite{kirchheim1994rectifiable}, where it is shown that rectifiability implies the existence of Banach spaces tangents. The converse to this is shown in \cite{bate2022characterising}. Kirchheim also proves the existence of the density of a rectifiable set at almost every point. The converse problem for general metric spaces is much more delicate, not least because the analogue of Preiss's theorem is false:
for any $0<\alpha<1$, the metric space $(\mathbb{R},|\cdot|^{\alpha})$ has the property that $\mathcal L^1(B(x,r))=2r^{\frac{1}{\alpha}}$ for each $x\in \mathbb R$ and $r>0$.
However, the 1-dimensional case is completely understood.
In \cite{uniform1} it is shown that there are exactly three metric measure spaces $(X,d,\mu)$ (up to isometry) for which $\mu(B(x,r))=r$ for each $x\in X$ and $r>0$.
Consequently, a characterisation of 1-rectifiability in terms of densities is given in terms of Gromov--Hausdorff tangents.

In Euclidean space there are many characterizations of uniformly rectifiable sets, notably by quantitative tangency and density conditions \cite{david1993analysis,tolsa2015uniform,chousionis2016square}.
However, uniformly rectifiable metric spaces are much less understood.
In \cite{bate2023uniformly}, the authors studied tangency properties, in relation to uniform rectifiability, in the metric setting. For example, we characterized uniform rectifiability in terms of Gromov-Hausdorff distances to a $k$-dimensional Banach space.
The 1-dimensional case is better understood, see \cite{Ha-AR, Schul-AR,MR4963423} and few other tools exist for $k\geq 1$ (but see \cite{Schul-lip-bilip, david2016bi, krandel2021iterating,krandel2024weak}).

The results of \cite{uniform1} may be used to obtain sufficient conditions for a metric space to be uniformly 1-rectifiable in terms of uniform 1-density.
In this work, we address the higher dimensional question. Our methods force us to restrict our study to the case of $k=2$.
To rule out the case of the space $(\mathbb{R},|\cdot|^{\frac{1}{2}})$, we impose an underlying assumption that the space is homeomorphic to a plane. We on this expand in Remark \ref{r:sqrt-metric}.

Let $X$ be a metric space, and consider a collection of balls $\calB\subset X\times (0,\diam(X))$.
We say that $\calB$ satisfies a \textit{Carleson condition} if there exists a constant $C=C(\calB)>0$ such that $\mu=\calH^k \times\frac{dt}{t}$ satisfies
$\mu(B(x,r)\times (0,r)\cap \calB)\leq Cr^k$ for all $x \in X$ and $r \in (0,\diam(X))$. This is a quantitative way of saying that the set of points $z$ where $z$ is a limit of (shrinking) balls in $\calB$ has zero $\calH^k$-measure. See Definition \ref{d:packing} in Section \ref{s:cubes} for a more detailed and discrete version of this.

In our main theorems will consider two collections of balls, $\badLLC$ and $\badCD$, which we now describe. A ball $B$ is said to be \textit{linearly contractible with parameter $M$} if it is contractible within a ball of radius $Mr_B$.  For a fixed constant $M$ we define $\badLLC(M)$ to be the collection of balls which are {\it not} linearly contractible with parameter $M$ (i.e., within a ball of radius $Mr_B$).

A ball $B$ is said to have \textit{constant density with parameters}
$C,\epsilon$ if  there is an Ahlfors regular measure $\mu_B$, with regularity constant $C$, such that $|\mu_B(B(x,r))-r^k|<\epsilon r^k$ for all
$x\in B$ and $r \in (0,r_B)$. For fixed constants $C,\epsilon$, we define $\badCD(C,\ve)$ to be the collection of balls which do not have constant density with parameters $C,\ve$. Again, more details are given in Section \ref{s:cubes} where a discrete version is given.

A metric space $X$  is said to be \textit{uniformly $n$-rectifiable} (UR) if it is \textit{Ahlfors $k$-regular}, meaning
	\begin{align}
		\calH^k(B(x,r)) \sim r^k \quad \mbox{for all } x \in X \mbox{ and } r \in (0,\diam(X)),
	\end{align}
	and has \textit{Big Pieces of Lipschitz Images (BPLI) of $\R^k$} i.e., there exist constant $\theta, L \geq 0$ such that, for each $x \in X$ and $0 < r < \diam(X)$, there is a set $F\subset B_{k}(0,r)$ and  an $L$-Lipschitz map $f \colon F \to X$ such that
	\begin{align}
		\calH^k(B_k(0,r) \cap f(F)) \geq \theta r^k,
	\end{align}
	where $B_k(0,r)$ denotes the ball in $\R^k$ centred at the origin with radius $r.$ \\

From here on, we will consider the above  only with $k=2$.

	\begin{thmx}\label{theorem-WCD}
	Let $(X,d)$ be an Ahlfors $2$-regular geodesic metric space which is homeomorphic to $\R^2$ and let $C>1$.
	If $\badCD(C,\epsilon)$ satisfies a Carleson condition for some $\ve > 0$ sufficiently small (depending on the Ahlfors regularity constant and $C$), then $\badLLC(M)$ satisfies a Carleson condition for all $M$ sufficiently large (depending on the Ahlfors regularity constant and $C$). 
	\end{thmx}

	\begin{thmx}\label{theorem-WLLC}
	Let $(X,d)$ be an Ahlfors $2$-regular geodesic metric space which is homeomorphic to $\R^2$ and let $M>1$. If $\badLLC(M)$ satisfies a Carleson condition then $X$ is $\UR$.
	\end{thmx}

Note, if $\badLLC(M)=\emptyset$ then UR follows from a result of Guy C. David \cite{david2016bi}. Combining Theorem \ref{theorem-WCD} and Theorem \ref{theorem-WLLC}, one can deduce UR from a Carleson condition on $\badCD$ (we shall be more precise below). The converse to this was shown by Krandel for all dimensions.

	\begin{thm}[{\cite[Theorem A]{krandel2024weak}}]\label{t:Jared}
		Let $X$ be a uniformly ($k$-)rectifiable metric space. There exists $C > 1$ such that $\badCD(C,\ve)$ satisfies a Carleson condition for each $\ve > 0$.
	\end{thm}

Combining Krandel's Theorem \ref{t:Jared} with our Theorems \ref{theorem-WCD} and \ref{theorem-WLLC} we get the following.

\begin{thmx}
\label{t:equivalence}
	Let $(X,d)$ be an Ahlfors $2$-regular geodesic metric space which is homeomorphic to $\R^2$. There are constant $C,M > 1$ such that $\badCD(C,\ve)$ satisfies a Carleson condition for $\ve > 0$ if and only if $\badLLC(M)$ satisfies a Carleson condition if and only if $\UR$
\end{thmx}

\begin{rem}\label{r:sqrt-metric}
As already mentioned, Theorem \ref{t:equivalence} cannot be true for general metric spaces. Consider, for example, the metric space $(\R, \sqrt{|\cdot|})$. This is a 2-uniform metric space (i.e., $\calH^2(B(x,r)) = r^2$ for all $x \in \R$ and $0 < r < \infty)$, so that $\badCD(C,\ve) = \emptyset$ for all $C,\ve$. However, it is purely $k$-unrectifiable for every $k \in \N$. 
A similar phenomenon happens in the Heisenberg group.
\end{rem}

\subsection{Broad outline of the argument (and where planar topology comes in)}
For brevity, we will say that we have $\WCD$ whenever we have a Carleson condition (with some implicit constants) on $\badCD$. Similarly, we will say that we have $\WLLC$ whenever we have a Carleson condition for $\badLLC$.  

The proof of  Theorem \ref{theorem-WCD}, i.e., that $\WCD$ implies $\WLLC$, is carried out in Section \ref{s:WCD-WLLC}.
The intuitive  description is as follows.  If one has a ball $B$ which violates the LLC condition, then consider the topological ball $B_T$, and for a moment assume that
$\partial B_T=\partial B$ (this is not necessarily the case, but Lemma \ref{l:circle-boundary-H} will say that
$\partial B_T\subset \partial B$ -- this  uses  the geodesic assumption).
Imagine $B_T$ as a bubble connected to a surface along a thin bottleneck (here, {\it thin} comes from the constant in the LLC violation).
Take a point $z$ at the peak of this bubble (i.e., maximum distance to the bottleneck) and a ball around it of radius the distance to the bottleneck. The geodesic assumption guarantees that the boundary of this ball is contained in a neighborhood of the boundary of $B_T$.
The, under a Constant Density condition, we would have a lower bound on the area of a neighborhood of the circle of that radius.  On the other hand, this same area is upper bounded as the neighborhood of  $\partial B$ (which is {\it thin} i.e., has  much smaller radius,  coming from the LLC violation.). This is a contradiction.  Of course, not all balls have Constant Density, but violations of that are assumed to be a Carleson set.

To show Theroem \ref{theorem-WLLC}, i.e.,  that $\WLLC$ implies UR, we prove the existence of a corona decomposition by LLC spaces (Proposition \ref{p:LLC-UR-2}), which in turn are UR by a result of Guy C. David \cite[Theorem 1.13]{david2016bi}. Then, by our work in \cite{bate2023uniformly}, we have that the space is uniformly rectifiable.
In order to produce the corona decomposition by LLC spaces (as in Proposition \ref{p:LLC-UR-2}) we start with a coronization, obtained in the usual way, so that each region is composed of cubes which have good LLC estimates. We then smooth the tree out (see Proposition \ref{P:extree}).  Loosely speaking, we then replace a family of well separated  stopped cubes (which corresponds to  {\it bubbles}, i.e., spheres which are not efficiently contractible) with  discs with an explicit metric (see Section \ref{s:contractible-metric}). This gives a new metric; a process which is then iterated.

Let us be a bit less vague about how the metric is modified.  In each family, one first envelopes the {\it bubbles} inside a number of chord-arc domains (Proposition \ref{l:chord-arc}) and then explicitly redefines the metric inside these domain (Lemma \ref{l:homeomorphic2}).
The reason we use chord-arc domains is that when one replaces the bounded topological disc with a metric disc it is easier to do this in a way that respects (up to a multiplicative constant) the exterior metric. 
One needs to be careful:  If you do the above modification inside a chord-arc domain $U$, and another chord-arc domain $U'$ intersects it, then under the new metric we do not have chord-arc control on $U'$. To resolve this,
we modify all the domains intersecting $U$ so that they are chord-arc with respect to the new metric (Lemma \ref{l:main-modification}).
One also needs to change the metric outside a ball containing the root of the tree.

Once all these modifications have been completed, we check in Section \ref{s:local-LLC-check} that on balls near/at the minimal cubes the resulting metric space is LLC, and in Section \ref{s:global-LLC-check} the same for balls far away (in size or space).

\subsection{Use of AI}
No AI tools were used in the development of ideas  or in the writing of this paper.

	\section{Preliminaries}\label{s:prelims}

    Throughout the paper, $C$ will denote some absolute constant which may change from line to line. If there exists $C \geq 1$ such that $a \leq Cb,$ then we will write $a \lesssim b.$ If $C$ depends on a parameter $t$, we will write $a \lesssim_t b.$ We will write $a \sim b$ if $a \lesssim b$ and $b\lesssim a.$ We define $a \sim_t b$ similarly. 
    All constants may implicitly  depend on the Ahlfors regularity constant of the spaces in question.
    
	Unless specified otherwise, a \emph{ball} in a metric space $(X,d)$ will refer to an \emph{open} ball.
	Implicitly, a ball $B$ refers to a pair $(x_B,r_B)$, the center and radius of $B$, with $x_B\in X$ and $r_B \geq 0$.

	Let $Q\geq 1$ and $(X,d)$ and $(Y,\rho)$ be two metric spaces.
	A map $f\colon X\to Y$ is $Q$-bi-Lipschitz if
	\[Q^{-1}d(x,x') \leq \rho(f(x),f(x')) \leq Qd(x,x')\]
	for all $x,x'\in X$.
	If there exists a surjective $Q$-bi-Lipschitz map from $X$ to $Y$ then the spaces are \emph{$Q$-bi-Lipschitz equivalent}.
    
\subsection{LLC spaces}\label{s:GCD-prelims}
We say that a metric space satisfies the $\LLC(M,r_0)$ condition if any ball $B$ of radius $r_B<r_0$ is contractible within a concentric ball of radius $Mr_B$.
We say that a metric space satisfies the $\LLC(M)$ condition if it is $\LLC(M,r_0)$ for all $r_0>0$.

We will need the following result of Guy C. David.

\begin{thm}{\cite[Theorem 1.13]{david2016bi}}\label{t:gcd}
An Ahlfors $d$-regular, $\LLC(M,r_0)$, complete, oriented topological
$d$-manifold is locally uniformly rectifiable. The local uniform rectifiability constants $\alpha$ and $\beta$ depend on the scale $r_0$ (below which balls are contractible) and otherwise only on the data of the space.
\end{thm}
Above, ``local uniform rectifiability" can be taken to mean
that there exists constant $\alpha,\beta$ such that, for any ball $B$ with $r_B < 1$, there is a set $E\subset B$ an 
$\alpha$-biLipschitz map $f:E\to \R^d$  and 
$\calH^d(  E)>\beta\calH^d(B)$.
(This is a minor deviation from how things were stated in \cite{david2016bi}.)

\begin{cor}\label{c:gcd}
Let $X$ be an Ahlfors $2$-regular metric plane, and suppose that there is an $M\geq 1$ such that $\badLLC(M)=\emptyset$.
Then $X$ is UR with constants that only depend on the Ahlfors regularity and $M$.
\end{cor}
\begin{proof}
    Let $B_r\subset X$ be a ball of radius $r>0$.
    By rescaling the metric, one may assume $r=1$. Note that this rescaling does not change the Ahlfors-regularity constants of $X$ or the contractibility properties of balls. Also note that $\badLLC(M)=\emptyset$ implies that $r_0$ may be taken to be $r_0=1$. Thus (by applying Theorem \ref{t:gcd} above to the rescaled metric space) $X$ is uniformly rectifiable (UR) with constants depending only on the the Ahlfors-regularity constant of $X$ as well as $M$.   
\end{proof}

	\subsection{Christ-David cubes, WCD, WLLC and Corona decompositions} \label{s:cubes}

	A metric space is \emph{doubling} if there exists $N\in\N$ such that each ball is covered by at most $N$ balls of half the radius. On doubling metric spaces one can construct a family of subsets which behave like dyadic cubes on $\R^n$. This was first demonstrated by \cite{david1988morceaux} and generalised by \cite{christ1990b}. The following formulation is due to Hyt\"onen and Martikainen \cite{hytonen2012non}.

	\begin{lem}[\cite{david1988morceaux} \cite{christ1990b}]\label{cubes}
		Let $X$ be a doubling metric space and $X_k$ be a sequence of maximal $\cuberatio^k$-separated nets, where $\cuberatio = 1/1000$ and let $c_0 = 1/500.$ Then, for each $k \in \Z$, there is a collection $\cubes_k$ of ``cubes'' such that the following conditions hold.
		\begin{enumerate}
			\item For each $k \in \Z, \ X = \bigcup_{Q \in \cubes_k}Q.$
			\item If $Q_1,Q_2 \in  \bigcup_{k}\cubes_k$ and $Q_1 \cap Q_2 \not= \emptyset,$ then $Q_1 \subseteq Q_2$ or $Q_2 \subseteq Q_1.$
			\item For $Q \in \cubes_k$ set $\ell(Q) = 5\cuberatio^k.$ Then there is $x_Q \in X_k$ such that
			\begin{align*}
				B_X(x_Q,c_0\ell(Q)) \subseteq Q \subseteq B_X(x_Q , \ell(Q)).
			\end{align*}
		\end{enumerate}
		We call $\cubes:=\cup_k \cubes_k $ a system of \emph{Christ-David cubes} of $X$, where $k$ ranges
        over all scales for which $\cuberatio^k\leq 10\diam X$.
        For each $Q\in\cubes$ define $B_Q=B(x_Q,3l(Q))$.
	\end{lem}

		For the remainder of this section, let us fix an Ahlfors $n$-regular metric space $X$ and a system of Christ-David cubes $\cubes$ on $X$. The following is a standard notion of a \emph{small} collection of cubes.

	\begin{defn}\label{d:packing}
		A collection of cubes $\calB \subseteq \cubes$ satisfies a \textit{Carleson packing condition} if there exists $C > 0$ such that
		\begin{align}
			\sum_{\substack{Q \in \calB \\ Q \subseteq Q_0}} \ell(Q)^n \leq C\ell(Q_0)^n
		\end{align}
		for all $Q_0 \in \cubes$
	\end{defn}

	We now define the two collections of cubes that appear in Proposition \ref{p:WCD-LLC}, the dyadic version of the statement of Theorem \ref{theorem-WCD}, as well as Proposition \ref{p:WLLC-UR}, the dyadic version of  \ref{theorem-WLLC}.

	\begin{defn}\label{d:WCD}
		For $C \geq 1$ and $\ve > 0$, let $\goodWCD(C,\ve)$ be the set of $Q \in \cubes$ for which there exists an Ahlfors $n$-regular measure $\mu_Q$ with regularity constant at most $C$ such that $\supp \mu_Q = X$ and
	\begin{align}\label{e:gWCD}
		| \mu_Q(B(x,r)) - r^n | < \ve (100\ell(Q))^n
	\end{align}
	for all $x \in 100B_Q \mbox{ and } 0 < r < 100\ell(Q)$. Let
	\begin{align}\label{e:bWCD}
		\badWCD(C,\ve) = \cubes \setminus \goodWCD(C,\ve).
	\end{align}
		We say $X$ satisfies the \textit{weak constant density condition} ($\WCD$) if there exists $C \geq 1$ such that $\badWCD(C,\ve)$ satisfies a Carleson packing condition for each $\ve > 0.$
	\end{defn}

	\begin{defn}\label{d:WLLC}
		For $M \geq 3,$ let $\goodLLC(M)$ be the set of $Q \in \cubes$ such that
	\begin{align}\label{e:gLLC}
		 \mbox{ $3B_Q$ is contractible in $MB_Q$ }
	\end{align}
	and
	\begin{align}\label{e:bLLC}
		\badLLC(M) = \cubes \setminus \goodLLC(M).
	\end{align}
		We say that $X$ satisfies the \textit{weak linearly locally contractible condition} (WLLC) if there exists $M \geq 3$ such that $\badLLC(M)$ satisfies a Carleson packing condition.
	\end{defn}
In the introduction we have $\badCD$ (resp. $\badLLC$) as a collection of balls, where as we have just defined $\badWCD$ (resp. $\badLLC$) as a collection of cubes. The respective collections of balls and cubes share the same notation, but we believe this abuse of notation to be helpful. In fact, the collection of balls will not be used from here on.\\

We also require the notion of a \emph{corona decomposition}.

\begin{defn}[Tree]\label{StoppingTime}
	A collection $\tree \subseteq \cubes$ is called a \textit{tree} if the following conditions hold.
	\begin{enumerate}
		\item There is a \textit{top cube} $Q(T) \in T$ such that $Q(T)$ contains all cubes in $T$.
		\item If $Q \in T$ and $Q \subseteq R \subseteq Q(T),$ then $R \in T$.
		\item If $Q \in T$, then all siblings of $Q$ are also in $T$.
	\end{enumerate}
	Let $\min(T)$ denote the \textit{minimal cubes} of $T$ i.e., those cubes in $T$ whose children are not in $T$.
\end{defn}

\begin{defn}[Coronization and Corona Decomposition by $\mathscr{Y}$]\label{d:corona-Y}
	Suppose $(X,d)$ is an Ahlfors $n$-regular metric space and $\calD$ a system of Christ-David cubes on $X$. A \textit{coronization} of $\calD$ is a triple $(\mathcal{G},\calB,\calF)$, where $\mathcal{G},\calB \subseteq \calD$ and $\calF$ is a collection of stopping-time regions, such that $\calD = \mathcal{G} \cup \mathcal{B}$ and such that the following conditions hold.
	\begin{enumerate}
		\item There exists a partition of $\mathcal{G}$ into disjoint trees $\{T\}_{T \in \calF}.$
		\item The families $\calB$ and $\{Q(T)\}_{T \in \calF}$ satisfy a Carleson packing condition. 
	\end{enumerate}
    Suppose further that  $\mathscr{Y}$ is a family of Ahlfors $n$-regular metric spaces with uniform regularity constant. We say $X$ admits a \textit{Corona Decomposition by $\mathscr{Y}$} (CD($\mathscr{Y}$)), with constants $\Corona_1,\Corona_2 \geq 1$, if for each $\theta > 0$ there exists a coronization
    $(\mathcal{G},\calB,\calF)$  such that 
	\begin{enumerate}
			\item[(3)] For each $T \in \calF$ there is $Y_T \in \mathscr{Y}$, a point $y_T \in Y_T$ and a map $\varphi_T \colon 3B_{Q(T)} \to B_Y(y_T,3\ell(Q(T)))$ such that if $Q \in T$ and $x,y \in 3B_Q$ satisfy $d(x,y) \geq \theta \ell(Q),$ then
		\begin{align}
			\frac{1}{\Corona_1}d(x,y) \leq d_{Y_T}(\varphi_{T}(x), \varphi_{T}(y) ) \leq \Corona_2 d(x,y).
		\end{align}
	\end{enumerate}
\end{defn}

\begin{thm}[\cite{bate2023uniformly}]\label{T:old-paper}
Suppose $(X,d)$ is an Ahlfors regular metric space that admits a corona decomposition by uniformly rectifiable metric spaces.
Then $X$ is uniformly rectifiable.
\end{thm}

\begin{proof}
    Let $\nspaces$ be the set of $n$-dimensional Banach spaces.
    By \cite[Theorem B]{bate2023uniformly}, each uniformly rectifiable metric space satisfies CD($\nspaces$).
    \cite[Prop 8.0.1]{bate2023uniformly} states that metric spaces satisfying CD(CD(($\nspaces$)) satisfy CD($\nspaces$).
    Finally, \cite[Theorem B]{bate2023uniformly} states that spaces satisfying CD($\nspaces$) are uniformly rectifiable.
\end{proof}

\subsection{Smoothing trees}\label{s:smooth}

In this subsection we give a general method to \emph{smooth} a tree inside a system of David-Christ cubes.
In  spirit, this is not far from what was done in 
Section 8 of \cite{david1991singular}; see also 
Section 5 of \cite{azzam2018analyst}; 
however we hope Proposition \ref{P:extree} will be a useful black box.

We fix the following notation for the section.
\begin{notation}
	Let $X$ be a metric space,
fix a system $\cubes$ of David-Christ cubes in $X$ and $T$ a tree in $\cubes$.
For $x\in X$ define
 \[ \DistTree_\tree(x) \coloneqq \inf_{R\in\tree}\{ d(x,R)+\diam(R) \}\]
and for $Q \in \cubes$ define
\begin{align}
	\DistTree_\tree(Q) \coloneqq  \inf_{x \in Q} \DistTree_\tree(x).
\end{align}

For $\Csmooth > 1$ and $\tau > 0$
let $\calS$ be the set of maximal cubes $Q \in \cubes$ such that $\tau \DistTree_T(Q) > \ell(Q)$ and let $\calM$ be the set of cubes $Q \in \calS$ such that $Q \cap \Csmooth B_{Q(T)} \neq\emptyset.$ Finally, let $\mathcal{U}$ be the set of cubes $Q \in \cubes$ such that $\ell(Q) \leq \ell(T)$ and $Q \supseteq R$ for some $R \in \mathcal{M}$.
\end{notation}

\begin{prop}\label{P:extree}
	For each cube $Q \in \mathcal{U}$ there exists $Q^* \in T$ such that $\Csmooth B_Q \subseteq C_1B_{Q^*}$ and $\ell(Q) \gtrsim_{C_0} \tau \ell(Q^*)$ for some $C_1 = C_1(\Csmooth)$. If
	\begin{align}\label{e:tau-choice-1}
		\tau < \tau_0(\Csmooth) \coloneqq \min\left\{  \frac{1}{8+4\cuberatio^{-1}}  ,   \frac{1}{2(C_0+1)}  \right\}
	\end{align}
    than $\ell(Q) \gtrsim \tau \ell(Q^*)$, i.e., the there is no dependence on $C_0$. Furthermore, for any $A \geq 1$, if
	\begin{align}
		\tau < \tau_1(A) \coloneqq  \frac{1}{8 + 2A},
	\end{align}
	then 
    for any $Q,R \in \calM$ such that $\dist(Q,R) \leq A \max \{ \ell(Q), \ell(R)\}$
    we have that
$\ell(Q) \sim \ell(R)$ with comparability constant bounded by $6\cuberatio^{-1}$
    \end{prop}

To prove Proposition \ref{P:extree} we require the following lemma from \cite[Lemma 5.6]{azzam2018analyst}.
\begin{lem}\label{l:comparing-distance-cube}
Let $Q_1,Q_2\in \cubes$. Then
\[\DistTree_\tree(Q_1)\leq 2\ell(Q_1)+\dist(Q_1,Q_2)+2\ell(Q_2)+\DistTree_\tree(Q_2).\]
\end{lem}

\begin{proof}[Proof of Proposition \ref{P:extree}]
We start by proving the second part of Proposition \ref{P:extree}. Let $T$ and $\calM$ be as above, and let $Q,P \in \calM$ be cubes such that $\dist(Q,P) \leq A\max\{\ell(Q),\ell(P)\}$. Assume without loss of generality that $\ell(P) \leq \ell(Q).$ It remains to show that $\ell(Q) \lesssim \ell(P).$ By definition of $Q$, we have 
	\begin{align}\label{e:upper-bound-ell(Q)}
		\ell(Q) < \tau \DistTree_T(Q).
	\end{align}

	On the other hand, by maximality, if $P'$ is the parent of $P$, then $\tau \DistTree_T(P') \leq \ell(P').$ Since $P \subseteq P'$, it follows from the definition of $\delta_T$ that 
	\begin{align}\label{e:lower-bound-ell(R)}
		\tau \DistTree_T(P) \leq \tau (\DistTree_T(P')+2\ell(P')) \leq (1+2\tau)\ell(P') \leq 3\cuberatio^{-1} \ell(P).
	\end{align}
	Recalling that $\dist(Q,P) \leq A\max\{\ell(Q),\ell(P)\} = A \ell(Q),$ Lemma \ref{l:comparing-distance-cube}, \eqref{e:upper-bound-ell(Q)} and \eqref{e:lower-bound-ell(R)} now give
	\begin{align}
		\ell(Q) \leq \tau \DistTree_T(Q) \leq \tau\left( 4 + A \right) \ell(Q) + 3\cuberatio^{-1}\ell(P).  \end{align}
	Choosing $\tau < \tfrac{1}{2(4+A)}$ then gives
	\begin{align}
		\ell(Q) \leq 6\cuberatio^{-1} \ell(P)
	\end{align}
	as required for the second part of Proposition \ref{P:extree}.
	
	We now prove the first part of Proposition \ref{P:extree}. Fix some $Q \in \mathcal{U}$ and let $R(Q) \in T$ such that
	\begin{align}\label{e:R(Q)}
		\ell(R(Q)) + \dist(Q,R(Q)) \leq 2\DistTree_T(Q).
	\end{align}
	Note that by \eqref{e:R(Q)} and \eqref{e:lower-bound-ell(R)} (which holds for an arbitrary cube in $\mathcal{U}$, we have
	\begin{align}\label{e:R(Q)'}
		\ell(R(Q)) + \dist(Q,R(Q)) \leq 6\tau^{-1} \rho^{-1} \ell(Q).
	\end{align}
	
	If 
    \begin{align}
        \ell(R(Q)) \geq \tfrac{\rho \ell(Q)}{2\tau(C_0+1)},
    \end{align}
    then we set $Q^* = R(Q) \in T$. The estimate $\ell(Q) \gtrsim \tau \ell(Q^*)$ (independent of $C_0$) follows directly from \eqref{e:R(Q)'}. Furthermore, by definition $\tau \ell(Q^*) \gtrsim_{C_0} \ell(Q)$. Using this and \eqref{e:R(Q)'}, for each $y \in C_0B_{Q}$ we have 
	\begin{align}
		d(y , x_{Q^*}) &\leq 2C_0\ell(Q) + \dist(Q,Q^*) + 2 \ell(Q^*) \\
		&\leq (2C_0 + 6\tau^{-1}\rho^{-1}) \ell(Q) + \ell(Q^*) \lesssim_{C_0} (2C_0\tau + 6\rho^{-1} +1) \ell(Q^*).
	\end{align}
	In particular, taking $C_1$ sufficiently large (depending only on $C_0$) we have $C_0B_Q \subseteq C_1B_{Q^*}$, as required. 
	
	Suppose instead that 
    \[\ell(R(Q)) < \tfrac{\rho \ell(Q)}{2\tau(C_0+1)}.\]
    In this case, let $Q^* \in \calD$ be the smallest ancestor of $R(Q)$ such that $\ell(Q^*) \geq \tfrac{\rho \ell(Q)}{2\tau(C_0+1)}.$ By minimality, 
    \begin{align}
        \ell(Q^*) \sim  \frac{\rho \ell(Q)}{2\tau(C_0+1)},
    \end{align}
    i.e., we have the conclusion $\ell(Q) \gtrsim_{C_0} \tau \ell(Q^*)$. Under the additional hypothesis \eqref{e:tau-choice-1}, we have $\ell(Q) \gtrsim \ell(Q^*) \geq \tau \ell(Q^*)$ (independent of $C_0$). Since every cube in $\mathcal{M}$ has non-empty intersection with $C_0B_T$, the same is true of $Q$ (which contains one of these cubes). Combining this with \eqref{e:upper-bound-ell(Q)} and the definition of $\delta_T$, we have 
	\begin{align}\label{e:upper-Q}
		\ell(Q) < 2\tau \DistTree_T(Q) \leq 2\tau (C_0+1)\ell(Q(T)).
	\end{align}
	By minimality, if $Q^{**}$ is the child of $Q^*$ which contains $R(Q)$, then $\ell(Q^{**}) < \tfrac{\rho \ell(Q)}{2\tau(C_0+1)}$. This and \eqref{e:upper-Q} gives  
	\begin{align}
		\ell(Q^*) = \rho^{-1}\ell(Q^{**}) \leq \ell(Q(T)). 
	\end{align}
	Thus, $Q^*$ is an ancestor of $R(Q)$ with $\ell(Q^*) \leq \ell(Q(T))$. Since $R(Q) \in T$, we conclude that $Q^* \in T$ by the properties of stopping-time regions. 
	Our choice of $Q^{*}$, \eqref{e:lower-bound-ell(R)} and \eqref{e:R(Q)} also imply
	\begin{align}
		\dist(Q,Q^{*}) \leq \dist(Q,R(Q)) \leq 2\DistTree_T(Q) \leq 6\tau^{-1} \cuberatio^{-1}\ell(Q) \lesssim_{C_0} \ell(Q^{*}).
	\end{align}
	Thus, if $y \in C_0B_Q,$
	\begin{align}
		d(y,x_{Q^{*}}) \leq  2C_0\ell(Q) + \dist(Q,Q^{*}) + \ell(Q^{*}) \lesssim_{C_0} \ell(Q^{*}),
	\end{align}
	i.e., $C_0B_Q \subseteq C_1 B_{Q^{*}}$ for some $C_1$ depending only on $C_0$.
\end{proof}

\section{Topological properties of metric planes} In this section we gather some topological results that will be useful throughout.

	\begin{lem}\label{l:circle-boundary-original}
		Suppose $(X,d)$ is a geodesic metric space which is homeomorphic to $\R^2$ and $B$ is a ball in $X$. Then the boundary of each connected component of $X \setminus \overline{B}$ is homeomorphic to the circle $S^1.$
	\end{lem}
    
	\begin{proof}
		The statement is proved in \cite[Lemma 2.1]{miller2021axiomatic} in the case that $(X,d)$ is homeomorphic to $S^2$. Lemma \ref{l:circle-boundary-original} follows from this case by modifying the space outside of $2B$ such that the resulting space is geodesic and homeomorphic to $S^2.$
	\end{proof}

	\begin{defn}
	Suppose $Y\subset Z$, a topological space. We say $Y$ is \textit{contractible in $Z$} if there exists a homotopy taking the identity on $Y$ to a constant map inside $Z$. We say $Y$ is \textit{contractible} if it is contractible in itself.
\end{defn}

The following is standard.

\begin{lem}\label{l:hom-interior}
	Let $(X,d)$ be a metric space homeomorphic to $\R^2$ and $\gamma$ be an injective parametrization of the boundary of a Jordan domain $\mathcal{O}$.
    Then, any homotopy taking $\gamma$ to a constant map contains $\mathcal{O}$ in its image.
\end{lem}

\begin{defn}
	A metric space $(Y,\rho)$ is \emph{$Q$-quasiconvex}, for $Q\geq 1$, if for every $y,z\in Y$ there exists a curve $\gamma\colon [0,1]\to Y$ with $\gamma(0)=y$, $\gamma(1)=z$ and $\calH^1(\gamma([0,1]))\leq Q\rho(y,z)$.
	A metric space is \emph{geodesic} if it is 1-quasiconvex.
\end{defn}
If $(Y,\rho)$ is a $Q$-quasiconvex metric space for which all balls are compact, then there exists a geodesic metric $\rho'$ on $Y$ which is $Q$-bi-Lipschitz equivalent to $\rho$ via the identity.
Indeed, one simply defines $\rho'$ as the infimum of the length of curves joining two points.
If $Q=1$ then we see that $\rho'=\rho$.

	\begin{lem}\label{l:circle-boundary-H}
		Suppose $(Y,\rho)$ is $Q$-quasiconvex and homeomorphic to $\R^2$
		and let $\rho'$ be the geodesic metric on $Y$ that is $Q$-bi-Lipschitz to $\rho$.
 		There exists a $C = C(Q) \geq 1$ such that the following holds.

		For each ball $B$ in $(Y,\rho)$ there is a Jordan domain $H_B$ with boundary $\Gamma_B$ such that
		\begin{align}\label{e:properties-H_B-Gamma_B} B \subseteq H_B \mbox{ and } \Gamma_B \subseteq C B.
	\end{align}
		Moreover, there is a ball $B'$ in $(Y,\rho')$ with $r_{B'} \lesssim_Q r_B$ such that
		\begin{align}\label{e:Gamma_B-boundary-geodesic}
			\Gamma_B \subseteq \partial B'.
		\end{align}
		Further, if $C B$ is contractible in $AB$ for some $A \geq C$, then
		\begin{align}\label{e:H_B-contained-AB}
			H_B \subseteq AB.
	\end{align}
	If $Q =1$ then we can take $C = 1$.
	\end{lem}

		\begin{proof}
		Fix some ball $B$ in $(Y,\rho)$, and let $B'$ be the ball in $(Y,\rho')$ such that $x_{B'} = x_B$ and $r_{B'} = Qr_B$. Let $U$ be the unbounded connected component of $X \setminus \overline{B'}$ and let $\Gamma_B = \partial U$. Since $(Y,\rho')$ is geodesic, it follows from Lemma \ref{l:circle-boundary-original} that $\Gamma_B$ is homeomorphic to $S^1$. Let $H_B$ be the Jordan domain with boundary $\Gamma_B.$

			By the Jordan Curve Theorem,
		\begin{align}\label{e:disjoint-union}
			Y \setminus \Gamma_B = H_B \cup U.
		\end{align}
		Then, since $\Gamma_B = \partial U$, and $U$ is a connected component of $X \setminus \overline{B'},$ it follows that
		\begin{align}\label{e:tilde-gamma}
			\Gamma \subseteq \partial (X \setminus \overline{B'}) = \partial \overline{B'} = \partial B'.
		\end{align}
		This proves \eqref{e:Gamma_B-boundary-geodesic}. Since the identity map is $Q$-bi-Lipschitz between $(Y,\rho)$ and $(Y,\rho')$, our choice of $r_{B'}$ implies $B \subseteq B' \subseteq Q^2B$. By \eqref{e:disjoint-union} and the definition of $U$ we have $B' \subseteq H_B$. Thus, we have the first part \eqref{e:properties-H_B-Gamma_B}. Since $\Gamma_B \subseteq \partial B'$, the second part of \eqref{e:properties-H_B-Gamma_B} follows with $C(Q)= Q^2.$

		We finish by checking \eqref{e:H_B-contained-AB}. Suppose $Q^2B$ is a ball in $(Y,\rho)$ which is contractible in $AB$ for some $A \geq Q^2.$ Under this assumption, if $\gamma \colon [0,1] \to \Gamma_B$ is an injective parametrisation of $\Gamma_B$, there exists a homotopy taking $\gamma$ to a constant map in $AB$. The inclusion \eqref{e:H_B-contained-AB} follows directly from Lemma \ref{l:hom-interior} since $H_B$ is the bounded connected component of $Y \setminus \Gamma_B.$
	\end{proof}

\begin{lem}\label{l:H-nested}
	Suppose $(Y,\rho)$ is geodesic and homeomorphic to $\R^2,$ and $B_1,B_2$ are balls in $Y$ with common radius $r > 0.$ Suppose $H_1,H_2$ are Jordan domains such that $H_1 \cap H_2 \neq\emptyset$ and
	\begin{align}
		\partial H_i \subseteq \partial B_i.
	\end{align}
	If $d(x_{B_1},x_{B_2}) \geq 5r$ then
	\begin{align}\label{e:H-nested}
		H_1 \subseteq H_2 \mbox{ or } H_2 \subseteq H_1
	\end{align}
	and
	\begin{align}\label{e:H-separated}
		\dist(\partial H_1 , \partial H_2) \geq 3r.
	\end{align}
\end{lem}

	\begin{proof}
		For \eqref{e:H-nested}, by the Jordan curve theorem, it suffices to show $\partial H_1 \cap \partial H_2 =\emptyset$.

		Suppose instead that there exists $z \in \partial H_1 \cap \partial H_2 \subseteq \partial B_1 \cap \partial B_2.$ By the triangle inequality,
		\begin{align}
			d(x_{B_1},x_{B_2}) \leq d(x_{B_1},z) + d(z, x_{B_2}) \leq 2r,
		\end{align}
		which is a contradiction. For \eqref{e:H-separated} we observe, by the triangle inequality, that
		\begin{align}
			5r \leq d(x_{B_1},x_{B_2}) \leq 2r + \dist(\partial H_1,\partial H_2) .
		\end{align}
		Rearranging the inequality above gives \eqref{e:H-separated}.
	\end{proof}

 \begin{lem}\label{l:jordan-domain}
	 Let $(Y,\rho)$ be a metric topological plane     
	and $K \subseteq Y$ be closed and bounded with $\calH^1(K) < \infty.$ Let $U$ be the unbounded connected component of $Y \setminus K$ and suppose $Y \setminus \overline{U}$ has non-empty interior. Then, every connected component of $Y \setminus \overline{U}$ is a Jordan domain.
\end{lem}

\begin{proof}
First note that since $K$ is bounded, the component of $\infty$ is unique, and so $U$ is well defined.
Fix now some  connected component $H$ of $Y \setminus \overline{U}$. First, we show that
	\begin{align}\label{e:property-D'}
		H \mbox{ is simply connected.}
	\end{align}
	Suppose instead that $H$ was not simply connected. Then, there exists a loop in $H$ whose interior contains a point in $\partial H \subseteq \partial \overline{U}$ 
    (that  $\partial H \subseteq \partial \overline{U}$ we leave to the reader). This point, which is seperated from $\infty$ by $\partial H$, is in a different connected component from $\infty,$ which implies that $\overline{U}$ is not connected, a contradiction.
	Now we show that
	\begin{align}\label{e:property-D'-2}
		\partial H \mbox{ is locally connected.}
	\end{align}
	Since $H$ is bounded and simply connected, its boundary $\partial H$ is connected. Furthermore, since $\partial H \subseteq K,$ it follows that $\calH^1(\partial H) < \infty$. Thus, $\partial H = g([0,1])$ for some continuous map $g \colon [0,1] \to Y.$ Since $[0,1]$ is compact and $(Y,\rho)$ is Hausdorff, $g$ is closed, which implies that $\partial H$ is locally connected (see \cite{willard1970general}) and finishes the proof of \eqref{e:property-D'}. Next, we show that
	\begin{align}\label{e:cut-points}
		\partial H  \mbox{ has no cut points,}
	\end{align}
	where a point $p \in \partial H$ is said to be a \textit{cut point} if $\partial H \setminus \{p\}$ is not connected. Suppose towards a contradiction that there does exist a cut point $p \in \partial H$. Then (see \cite{pommerenke1985continuity}) there exists a Jordan curve $\Gamma$ satisfying $\Gamma \cap \partial H = \{p\}$ and $\Gamma \setminus \{p\} \subseteq H$ which separates $\partial H \setminus \{p\}.$ Since $p \in \partial H \subseteq \partial U,$ there exists a point $z \in U$ which is contained in the Jordan domain bounded by $\Gamma$. However, $z \in U$ is now separated from $\infty$ by $\Gamma \subseteq \{p\} \cup H \subseteq Y \setminus U,$ which contradicts the assumption that $U$ is connected and establishes \eqref{e:cut-points}. By \cite{pommerenke1985continuity}, properties \eqref{e:property-D'} and \eqref{e:cut-points} imply that $\partial  H$ is a Jordan curve, and we are done.
\end{proof}

\begin{lem}\label{l:boundary-Jordan-domains}
	Suppose $(Y,\rho)$ is homeomorphic to $\R^2$ and $H \subseteq Y$ is a Jordan domain. Let $A \geq 1$ and suppose there is $x \in \partial H$ such that $B \coloneqq B(x,\diam(\partial H))$ is contractible in $AB.$ Then
	\begin{align}
		\diam(\partial H) \gtrsim \diam(H)/A.
	\end{align}
\end{lem}

\begin{proof}
	By Lemma \ref{l:hom-interior}, any homotopy $\mathbb{H} \colon B \times [0,1] \to AB$ taking $B$ to a point must satisfy $\mathbb{H}(B \times [0,1]) \supseteq U.$ Therefore,
	\begin{align}
		\diam(H) \leq \diam(AB) \leq 2A\diam(\partial H),
	\end{align}
	as required.
\end{proof}

\begin{lem}\label{l:LLC-LR}
	Suppose $(Y,\rho)$ is homeomorphic to $\R^2$ and $\LLC$ with constant $A \geq 1.$ Then, $Y$ is lower Ahlfors 2-regular with regularity constant depending only on $A$.
\end{lem}

\begin{proof}
	Let $B(x,r)$ be a ball in $Y$ with $0<r\leq\diam Y$. By the coarea inequality \cite[Lemma 2.10.25]{federer1969geometric}, it suffices to show that \[\calH^1(\partial B(x,t)) \gtrsim t \mbox{ for each } 0 < t < r.\]
	Let $0 < t < r$ and let $\Gamma \subseteq \partial B(x,t)$ be a continuum which separates $x$ from $\infty.$ Since $\Gamma$ is a continuum, is suffices to show that $\diam(\Gamma) \gtrsim t.$ Suppose, towards a contradiction, that $\diam(\Gamma) \leq \kappa r$ for some $\kappa > 0$ to be chosen sufficiently small. Let $z \in \Gamma$ and set $B = B(z,\kappa r),$ so that $\Gamma \subseteq B.$ Since $\Gamma$ separates $x$ from $\infty,$ Lemma \ref{l:hom-interior} implies that any homotopy taking the identity on $B$ to a constant map must contain $x$ in its image. Clearly, we also have that $z$ is in the image of such a homotopy. Since $d(x,z) = r = \kappa^{-1}r_{B},$ if $\kappa$ is sufficiently small it follows that $B$ is not contractible in $AB,$ which is a contradiction.
\end{proof}

\section{\texorpdfstring{$\WCD$ implies $\WLLC$}{WCD implies WLLC}}\label{s:WCD-WLLC}

 In this section we prove Theorem \ref{theorem-WCD}. After passing to a dyadic version it is equivalent to the following.
  \begin{prop}\label{p:WCD-LLC}
 	Let $(X,d)$ be an Ahlfors $2$-regular geodesic metric space which is homeomorphic to $\R^2$ and let $C_1>1$.
 	If $\badCD(C_1,\epsilon)$ satisfies a Carleson packing condition for some $\ve > 0$ sufficiently small (depending only on $C_1$), then $\badLLC(M)$ satisfies a Carleson packing condition for all $M$ sufficiently large (depending only on $C_1$). 
 \end{prop}

 This proposition is established, for the most part, on a cube-by-cube basis via a geometric argument given in Lemma \ref{l:bllc-to-bwcd}.
The few cubes that do not satisfy the hypotheses of this proposition satisfy a Carleson packing condition, which we show in the second subsection.

\subsection{Quantitatively relating density to LLC}
In this section we prove Lemma \ref{l:bllc-to-bwcd}. We start with preliminary lemmas.

	\begin{lem}
		\label{big-zeta}
		The set $\metricreg$ is contractible. If $M \geq 1$ and $B(x,r)$ is not contractible in $B(x,Mr)$ then
		\begin{align}\label{e:d_Q>M}
			\zd \geq (M-1)r.
		\end{align}
	\end{lem}

	\begin{proof}
		By the Jordan-Sch\"onflies Theorem, there exists a homeomorphism $g \colon \B \to \metricreg,$ where $\B$ denotes the closed unit ball in $\C.$ Since $\B$ is contractible and $g$ is a homeomorphism, we conclude that $\metricreg$ is also contractible.

		Since $B(x,r) \subseteq \metricreg$, it follows that $B(x,r)$ is contractible in $\metricreg$. If $B(x,r)$ is not contractible in $B(x,Mr)$ then $H\not\subset B(x,Mr)$ and so
		there exists $w \in \metricreg$ with \(d(w,x) \geq Mr.\) Since $z$ is a point in $\metricreg$ furthest from $\partial\metricreg$, and $\partial\metricreg\subset B(x,r)$, this gives \eqref{e:d_Q>M}.
	\end{proof}

		Let us fix $(X,d)$ and $C_1 > 1$ as in the statement of Proposition \ref{p:WCD-LLC}. 
	Let $C_0$ denote the Ahlfors regularity constant and let $\cubes$ be a system of Christ-David cubes for $X$. We fix the following notation.

		\begin{notation}
		For each $Q \in \cubes,$ let $\metricreg_Q$ be the Jordan domain in $X$ obtained by applying Lemma \ref{l:circle-boundary-H} with respect to the ball $B = B_Q$.
	Let $z_Q \in \metricreg_Q$ be a 
    point which is furthest from $B_Q$ and let
	\begin{align}\label{e:def-d_Q}
		\zd_Q \coloneqq \dist(z_Q,\partial B_Q).
	\end{align}
	We define $R(Q) \in \cubes$ to be such that $z_Q \in R(Q)$ and
\begin{align}\label{e:ell-R(Q)}
	10\ell(R(Q)) \leq \zd_Q \leq 20\ell(R(Q)).
\end{align}
	\end{notation}

\begin{lem}\label{l:geodesics-boundary-B}
    Let $\gamma$ be a geodesic from $w\in \metricreg_Q$ to $y\notin \metricreg_Q$.
    Then
    \[\dist(y,\partial \metricreg_Q)\leq d(w,y)-\calH^1(\gamma|_{[0,t]}),\] where $t\in[0,1]$ is least such that $\gamma(t)\in \partial \metricreg_Q$.
    \[\metricreg_Q\supset B(z_Q,\zd_Q)\]
\end{lem}
\begin{proof}
    Since $\calH^1(\gamma)=d(w,y)$ the first equation is simply the statement that 
    $\calH^1(\gamma|_{[t,1]})\geq \dist(y,\partial \metricreg_Q)$ which is clear.

    To see the containment $\metricreg_Q\supset B(z_Q,\zd_Q)$,
    let $y\in B(z_Q,\zd_Q)\setminus \metricreg_Q$.
    Since $\partial \metricreg_Q\subset B_Q$, we have 
    $\calH^1(\gamma|_{[0,t]})\geq \zd_Q\geq d(z_Q,y)$ and so $d(y,\partial \metricreg_Q)=0$, which is impossible.
\end{proof}  

	\begin{lem}\label{l:x_RinH_Q}
		If $M \geq 6$ and $Q \in \badLLC(M)$ then $x_{R(Q)} \in \metricreg_Q$ and $\metricreg_Q \subseteq 80B_{R(Q)}$.
	\end{lem}

	\begin{proof}
		For brevity, we will write $R = R(Q).$ For the first conclusion, suppose towards a contradiction that $x_R \not\in \metricreg_Q.$ Then, any path connecting $z_Q$ to $x_R$ must pass through $\partial \metricreg_Q.$ Recalling from \eqref{e:D_Q1.5} that $\partial \metricreg_Q \subseteq \partial B_Q$ and from \eqref{e:def-d_Q} that $\zd_Q = \dist(z_Q,3B_Q)$, it follows that any such path has length at least $\zd_Q \geq 10\ell(R)$. Hence, $d(z_R,x_Q) \geq 10\ell(R).$ This is a contradiction since, by construction, $z_Q \in R$.

		 For the second conclusion, if we assume $M \geq 6,$ it follows from \eqref{e:ell-R(Q)} and \eqref{e:d_Q>M}, that
		\begin{align}
			\zd_Q \leq 20\ell(R) \mbox{ and } \ell(Q) \leq 40\ell(R)/M.
		\end{align}
		Thus, if $w \in \metricreg_Q$, it follows from the definition of $\zd_Q$ and the fact that $x_R \in \metricreg_Q$, that
		\begin{align}\label{e:dxr}
			d(w,x_R) \leq 2\zd_Q + 6\ell(Q) \leq 80\ell(R).
		\end{align}
	That is, $w \in 80B_R$, as required.
	\end{proof}

	\begin{lem}\label{l:bllc-to-bwcd}
		Let $C_1 \geq 1.$ For $M$ large enough and $\ve$ small enough, if $Q \in \badLLC(M)$ then $R(Q) \in \badWCD(C_1,\ve).$ 
	\end{lem}

	\begin{proof}
		For brevity, we will write $R = R(Q).$ Suppose towards a contradiction that $R \in \goodWCD(C_1,\ve)$ and let $\mu$ be an Ahlfors $(C_1,n)$-regular measure with $\supp \mu = X$ which satisfies \eqref{e:gWCD}. Let $0 < \kappa < 1$ such that $\ell(Q) = \kappa \zd_Q$ and set 
		\begin{align}\label{e:eta}
			\eta =  \sqrt{7\kappa + 9\kappa^2 + 100\ve}.
		\end{align}
		Suppose initially that $M \geq 6,$ we have by \eqref{e:d_Q>M} that $0 < \kappa < 2/M$. Thus, 
		\begin{align}\label{e:eta-M}
			9\kappa^2 + 100\ve \leq \eta^2 \leq 14M^{-1} + 36M^{-2} + 100\ve. 
		\end{align}
		In particular, we can choose $\eta$ as small as we like by taking $M$ large enough and $\ve$ small enough. 
		
		We claim that
			\begin{align}\label{e:H-inside}
			\metricreg_Q \subseteq B(z_Q,\zd_Q(1 +\eta)).
		\end{align}
		Indeed, if \eqref{e:H-inside} is false then there exists $w \in \metricreg_Q$ such that 
		\begin{align}
			B(z_Q,\zd_Q) \cap B(w, \eta \zd_Q ) = \emptyset.
		\end{align}
		By definition, $\dist(w,3B_Q) \leq  \zd_Q.$
        By Lemma \ref{l:geodesics-boundary-B} and the definition of $\zd_Q$,
        \[B(x_Q,\zd_Q +3\ell(Q)) \supset \metricreg_Q \supseteq B(z_Q,\zd_Q).\]
        Moreover, by Lemma \ref{l:geodesics-boundary-B} again,
        \[B(x_Q,\zd_Q +3\ell(Q)) \supseteq B(w,\zd_Q).\]
        Indeed, if $y\in B(w,\zd_Q)\setminus \metricreg_Q$ then $d(y,\partial \metricreg_Q)\leq \zd_Q$ and hence $d(x_Q,y)\leq \zd_Q +3\ell(Q)$.
        Combining gives
		\begin{align}\label{e:containement}
			B(x_Q,\zd_Q +3\ell(Q)) \supseteq B(z_Q,\zd_Q) \cup B(w, \eta \zd_Q).
		\end{align}
		By Lemma \ref{l:x_RinH_Q} and \eqref{e:dxr} we know that $x_Q \in 80B_{R}$ and $\zd_Q + 3\ell(Q) \leq 80\ell(R).$ In particular,
		since $R \in \goodWCD(C_1,\ve)$, we can apply \eqref{e:gWCD} to the ball $B(x_Q,\zd_Q + 3\ell(Q)).$ In doing so, after further applying \eqref{e:ell-R(Q)}, we obtain
		\begin{align}
			\mu(B(x_Q,\zd_Q +3\ell(Q))) &\leq (\zd_Q + \ell(Q))^2 + \ve \left(100\ell(R(Q)) \right)^2 \\
			&= \zd_Q^2 + 6\ell(Q)\zd_Q + 9\ell(Q)^2 + \left(100\ell(R(Q)) \right)^2 \\
			&\leq \zd_Q^2 + 6\kappa \zd_Q^2 + 9\kappa^2\zd_Q^2 + 100\ve \zd_Q^2. 
		\end{align}
		Similarly, by Lemma \ref{l:x_RinH_Q}, we have $z_Q,w \in 80B_R$ so that 
		\begin{align}
			\mu(B(z_Q,\zd_Q)) + \mu(B(w,\eta \zd_Q)) &\geq \zd_Q^2 + \eta^2\zd_Q^2 - 2\ve \left(100\ell(R(Q))\right)^2. \\
			& \geq \zd_Q^2 + (7\kappa + 9\kappa^2 + 300\ve)\zd_Q^2 - 200\ve \zd_Q^2.
		\end{align}
	 	Combining the above two estimates with \eqref{e:containement}, we get, after rearranging, that
	 	\begin{align}
	 		\zd_Q^2 + (7\kappa + 9\kappa^2 + 100\ve)\zd_Q^2 \leq \zd_Q^2 + 6\kappa \zd_Q^2 + 9\kappa^2\zd_Q^2 + 100\ve \zd_Q^2,
	 	\end{align} 
 		which is a contradiction. 
		
		Next, we show that 
		\begin{align}\label{e:annulus}
			A(z_Q,(1+\eta)\zd_Q,(1+2\eta)\zd_Q) \subseteq B(x_Q,3\eta \zd_Q). 
		\end{align}
		Fix $y \in A(z_Q,(1+\eta)\zd_Q,(1+2\eta)\zd_Q)$.
        By \eqref{e:H-inside}, we have $y \notin \metricreg_Q$ so
        by Lemma \ref{l:geodesics-boundary-B}, $\dist(y,\partial\metricreg_Q)\leq 2\eta\zd_Q$.
        Thus
		\begin{align}
			d(y,x_Q) \leq \leq 2\eta \zd_Q + 3\ell(Q) = (2\eta + 3\kappa)\zd_Q \leq 3\eta \zd_Q,
		\end{align}
		which completes the proof of \eqref{e:annulus}. 
			
		Now, we recall from \eqref{e:eta-M} that $100\ve < \eta^2$. Using this, with \eqref{e:gWCD} for the balls $B(z_Q,(1+\eta)\zd_Q)$ and $B(z_Q,(1+2\eta))$, we have  
		\begin{align}
			\mu\left(A(z_Q,(1+\eta)\zd_Q,(1+2\eta)\zd_Q) \right) &\geq (2\eta + 3\eta^2)\zd_Q^2 - \ve(100\ell(R(Q)))^2 \\
			&\geq (2\eta + 3\eta^2)\zd_Q^2 - 100\ve \zd_Q^2 \geq 2\eta \zd_Q^2 . 
		\end{align}
		By Ahlfors regularity of $\mu$, we also have 
		\begin{align}
			\mu(B(x_Q,3\eta \zd_Q)) \leq 9C_1\eta^2\zd_Q^2.
		\end{align}
		Combing these two estimates with \eqref{e:annulus}, it follows that 
		\begin{align}
			2\eta \zd_Q^2 \leq 9C_1\eta^2\zd_Q^2.
		\end{align}
		If $M$ is chosen large enough and $\ve$ is chosen small enough, so that $\eta$ is sufficiently small, this is a contradiction.  
	\end{proof}

\subsection{Proving Carleson estimates for $\badLLC(M)$ }

Now that the main geometric argument is out the way, we can start putting the pieces together for the Carleson estimates for $\badLLC(M)$. In Lemma \ref{l:bllc-to-bwcd}, we found for each bad LLC cube, a corresponding bad cube for the WCD. To make this useful, we need some control over this correspondence. Lemmas \ref{l:cube-H} and \ref{l:nested-bounded} are preliminaries to the ultimate goal in this direction, which is Lemma \ref{l:BLLC-Carleson}. \\

The following is a simple consequence of the above definitions, Lemma \ref{l:circle-boundary-H} and Lemma \ref{l:H-nested}. Recall that $(X,d)$ is geodesic so we can take $C(Q) = 1$ in those statements. 

		\begin{lem}\label{l:cube-H}
		  Let $Q \in \cubes$. Then, if $A \geq 3$ and $B_Q$ is contractible in $AB_Q$ then
        \begin{align}\label{e:D_Q1.5}
        \metricreg_Q \subseteq AB_Q
		\end{align}
		Finally, if $Q' \in \cubes$ is such that $\ell(Q) = \ell(Q')$,  $d(x_{Q},x_{Q'}) \geq 15\ell(Q)$ and $\metricreg_{Q} \cap \metricreg_{Q'} \neq\emptyset$, then
		\begin{align}\label{e:D_Q2}
			\metricreg_{Q} \subseteq \metricreg_{Q'} \mbox{ or } \metricreg_{Q'} \subseteq \metricreg_Q
		\end{align}
	and
	\begin{align}\label{e:D_Q3}
		\dist(\partial \metricreg_Q , \partial \metricreg_{Q'}) \geq 9\ell(Q).
	\end{align}
	\end{lem}

    	The next lemma tells us that the domains $H_Q$ coming from the same generation have quantifiable overlap in a fixed ball. 
	
	\begin{lem}\label{l:nested-bounded}
		Let $B$ be a ball in $X$ and suppose $\calQ \subseteq \cubes_k$ is a collection of cubes such that $\metricreg_Q \cap \metricreg_{Q'} \neq\emptyset$ and $\partial \metricreg_Q \subseteq B$ for all $Q,Q' \in \calQ$. Then, $|\calQ| \lesssim_{C_0} \cuberatio^{-k} r_B$. 
	\end{lem}
	
	\begin{proof}
		Let $\mathscr{A}$ be a maximal collection of cubes in $\calQ$ such that $d(x_{Q},x_{Q'}) \geq 75\cdot \cuberatio^k$ for all $Q,Q' \in \mathscr{A}$. By maximality, for each $Q' \in \calQ$ there exists $Q \in \mathscr{A}$ such that $d(x_Q,x_{Q'}) < 75 \cdot \cuberatio^k$. Ahlfors regularity implies $|\{Q' \in \calQ \colon d(x_Q,x_{Q'}) < 75 \cdot \cuberatio^k \}| \lesssim_{C_0} 1$ for all $Q \in \mathscr{A}$. Thus, it suffices to bound the size of $\mathscr{A}$. This done below. 
		
		Since $\metricreg_{Q} \cap \metricreg_{Q'} \neq\emptyset$ for all $Q ,Q' \in \mathscr{A}$, it follows from Lemma \ref{l:cube-H} that we can enumerate $\mathscr{A}$ as $\{Q_i\}_{i =1}^N$, ordered such that $\metricreg_{Q_{i+1}} \subseteq \metricreg_{Q_{i}}$. Lemma \ref{l:cube-H} also implies that $\dist(\partial \metricreg_{Q_i},\partial \metricreg_{Q_{i+1}}) \gtrsim \cuberatio^k$. Since $(X,d)$ is geodesic, these two facts imply   
		\begin{align}
			\dist(\partial \metricreg_{Q_1}, \partial \metricreg_{Q_N}) \gtrsim N \cuberatio^{k}.
		\end{align}
		However, since $\partial \metricreg_Q,\partial \metricreg_{Q_N} \subseteq B,$ we must have 
		\begin{align}\label{e:N-bound}
			N \lesssim \cuberatio^{-k} r_B.
		\end{align}
		 This finishes the proof. 
	\end{proof}

	\begin{lem}\label{l:BLLC-Carleson}
		For $M \geq 6$ and $R \in \cubes$ we have
		\begin{align}\label{e:BLLC-Carleson}
			\sum_{\substack{Q \in \badLLC(M) \\ R(Q) = R}} \ell(Q)^2 \lesssim_{C_0} \ell(R)^2.
		\end{align}
	\end{lem}

\begin{proof}
	Fix $R \in \cubes$ and let $\calB_k$ be the set of cubes $Q \in \badLLC(M) \cap \cubes_k$ such that $R(Q) =R$. By Lemma \ref{l:x_RinH_Q}, we know that $H_Q \cap H_{Q'} \neq\emptyset$ and $H_Q \subseteq 80B_{R}$ for all $Q,Q \in \calB$. This means that $\{H_Q\}_{Q \in \calB}$ satisfies the hypotheses of Lemma \ref{l:nested-bounded} from which we conclude $|\calB| \lesssim_{C_0} \cuberatio^{-k} \ell(R)$. Let $k^* \in \Z$ such that $R \in \cubes_{k^*}$. The left-hand side of \eqref{e:BLLC-Carleson} is bounded from above by 
	\begin{align}
		\sum_{k=k^*}^\infty \sum_{Q \in \calB_k} \ell(Q)^2 \lesssim_{C_0} \sum_{k=k^*}^\infty \cuberatio^{-k} \cdot \cuberatio^{k^*} \cdot \cuberatio^{2k} \lesssim \cuberatio^{2k^*} \sim  \ell(R)^2, 
	\end{align}
	which finishes the proof. 
	\end{proof}

For $Q_0 \in \calD$, let
\begin{align}\label{e:def-large}
	\badlarge(Q_0) = \{ Q \subseteq Q_0 : x_{R(Q)} \not\in 4B_{Q_0} \}.
\end{align}

\begin{lem}\label{l:Large-Carleson}
For each $Q_0 \in \cubes$ we have
\begin{align}
	\sum_{Q \in \badlarge(Q_0)} \ell(Q)^2 \lesssim \ell(Q_0)^2.
\end{align}
\end{lem}

\begin{proof}
	Fix $Q_0 \in \cubes$. Let us denote $\calB \coloneqq \badlarge(Q_0)$ and $\calB_k \coloneqq \calB \cap \cubes_k$. By Lemma \ref{l:cube-H}, if $Q,Q' \in \calB$ then $\metricreg_Q \subseteq \metricreg_{Q'}$ or $\metricreg_{Q'} \subseteq \metricreg_Q.$ We let $\calM_k$ be set of \textit{minimal cubes} defined by
	\begin{align}\label{e:M-def}
		\calM_k \coloneqq \{ Q \in \calB_k \colon \mbox{if } Q' \in \calB_k \mbox{ and } \metricreg_Q \cap \metricreg_{Q'} \neq \emptyset \mbox{ then } \metricreg_Q \subseteq \metricreg_{Q'}\}.
	\end{align}
	
	We claim that
	\begin{align}\label{e:M-bound}
		\#\calM_k \lesssim_{C_0} 1.
	\end{align}
	Indeed, let us fix some $Q \in \calM_k$ for the moment. Since $Q \in \calB_k$, we know by definition that $x_{R(Q)} \not\in 4B_{Q_0}$. Since $\partial H_Q \subseteq \partial B_Q \subseteq B_{Q_0}$, this implies that $\dist(x_{R(Q)},\partial H_Q) \geq \ell(Q_0)$. Recalling from Lemma \ref{l:x_RinH_Q} that $x_{R(Q)} \in H_Q$, by considering a curve connecting $x_{R(Q)}$ to $\partial H_Q$, there must exist a a point $w_Q \in \metricreg_Q$ such that 
	\[\ell(Q_0) \leq \dist(w_Q,\partial \metricreg_Q) \leq 2\ell(Q_0).\] 
	By the triangle inequality, $B(w_Q,\ell(Q_0)) \subseteq \metricreg_Q \cap 4B_{Q_0}$. Thus, since $\{\metricreg_Q\}_{Q  \in \calM_k}$ is disjoint by construction, we conclude that $\{B(w_Q,\ell(Q_0))\}_{Q \in \calM_k}$ is a disjoint collection of balls in $4B_{Q_0}$. Inequality \eqref{e:M-bound} now follows from Ahlfors regularity. \\

	Let $k_0 \in \Z$ such that $Q_0 \in \cubes_{k_0}$ and consider $k \geq k_0$. Since there are only finitely many cubes in $\calB_k$ and each of the corresponding domains are nested, for each $Q' \in \calB_k$ there must exist $Q \in \calM_k$ satisfying $\metricreg_Q \subseteq \metricreg_{Q'}$. Then, since all the cubes in $Q \in \calB_k$ satisfy $\partial H_Q \subseteq 3B_{Q_0}$, Lemma \ref{l:nested-bounded} implies 
	\begin{align}\label{e:Blarge-bound}
		\#\{Q' \in \calB_k : \metricreg_{Q} \subseteq \metricreg_{Q'} \} \lesssim_{C_0} \cuberatio^{-k}\ell(Q_0) \mbox{ for all } Q \in \calM_k.
	\end{align}
	 Combining this with \eqref{e:M-bound}, we have
	\begin{align}
	\sum_{Q \in \calB} \ell(Q)^2 &= \sum_{k=k_0}^\infty \sum_{Q \in \calB_k} \ell(Q)^2 \leq\sum_{k=k_0}^\infty \sum_{Q \in \calM_k} 	\sum_{\substack{Q' \in \calB_k \\ \metricreg_Q \subseteq \metricreg_{Q'}}} \ell(Q')^2 \\
	&\lesssim_{C_0} \sum_{k=k_0}^\infty \cuberatio^{-k}\ell(Q_0)\cuberatio^{2k} \lesssim \ell(Q_0)^2.
	\end{align}
\end{proof}

\begin{lem}\label{l:not-large}
	Let $Q_0 \in \cubes.$ If $Q \subseteq Q_0$ and $Q \not\in \badlarge(Q_0),$ then $R(Q) \subseteq 5B_{Q_0}.$
\end{lem}

\begin{proof}
	Fix some $Q_0,Q \in \cubes$ as above. We know from \eqref{e:def-large} that $x_{R(Q)} \in 4B_{Q_0}$. Thus, recalling the definition of $\zd_Q$ and using \eqref{e:ell-R(Q)}, we have
	\begin{align}
		10\ell(R(Q)) &\leq \zd_Q \coloneqq \dist(z_Q,3B_Q) \leq d(z_Q,x_{R(Q)}) + \dist(x_{R(Q)},3B_Q) \\
		&\leq \ell(R(Q)) + 6\ell(Q_0).
	\end{align}
	After rearranging, this implies $\ell(R(Q)) \leq \ell(Q_0),$ which, since $x_{R(Q)} \in 4B_{Q_0},$ gives $R(Q) \subseteq 5B_{Q_0},$ as required.
\end{proof}

\begin{proof}[Proof of Proposition \ref{p:WCD-LLC}]
	Choose $M\geq 6$ large and $\ve>0$ small such that the hypotheses of Lemma \ref{l:bllc-to-bwcd} are satisfied.
	For any $Q_0 \in \cubes$, by applying Lemma \ref{l:bllc-to-bwcd}, Lemma \ref{l:BLLC-Carleson}, Lemma \ref{l:Large-Carleson}, Lemma \ref{l:not-large}, and using the fact that $\badWCD(C_1,\ve)$ satisfies a Carleson packing condition, we have
	\begin{align}
		\sum_{\substack{Q \in \badLLC(M) \\ Q \subseteq Q_0}} \ell(Q)^2 &\leq \sum_{Q \in \badlarge(Q_0)} \ell(Q)^2 + \sum_{\substack{Q \in \badLLC(M) \\ R(Q) \subseteq 5B_{Q_0}}} \ell(Q)^2 \\
		&\leq \sum_{Q \in \badlarge(Q_0)} \ell(Q)^2 + \sum_{\substack{R \in \badWCD(C_1,\ve) \\ R \subseteq 5B_{Q_0}}} \sum_{\substack{Q \in \badLLC(M) \\ R(Q) = R}} \ell(Q)^2 \\
		&\lesssim_{C_0} \sum_{Q \in \badlarge(Q_0)} \ell(Q)^2  + \sum_{\substack{R \in \badWCD(C_1,\ve) \\ R \subseteq 5B_{Q_0}}} \ell(R)^2 \lesssim_{C_0} \ell(Q_0)^2.
	\end{align}
\end{proof}

\section{Removing cubes that violate LLC}\label{s:metric-without-bad-LLC}

With the proof of Theorem \ref{theorem-WCD} completed, we can now prove on to Theorem \ref{theorem-WLLC}. We refer the reader back to the Section \ref{s:intro} of the paper for an outline of the proof of this theorem.

In this section, we give a method to modify a metric that will be used in later sections to obtain the approximating LLC space in the corona decomposition.
As discussed in Section \ref{s:intro}, we will be making use of chord-arc domains which envelope the Jordan domains found in Lemma \ref{l:circle-boundary-H}.
In this section we identify these chord-arc domains in Proposition \ref{l:chord-arc}.
Further, given a collection of disjoint chord-arc domains, we describe in Lemma \ref{l:homeomorphic2} of Section \ref{s:contractible-metric} how to modify the metric explicitly so that one gets an LLC metric inside them.

The requirement that the chord-arc domains be disjoint in Lemma \ref{l:homeomorphic2} poses a
problem in our iteration scheme - if you perform the above modification inside a chord-arc domain $U$, and another chord-arc domain $U'$ intersects it, then under the new metric we do not have control over the chord-arc constant of $U'$. This forces
us to modify the domains at each step. These modifications will be addressed in
Section \ref{s:CA-domains-in-modified} with the tools that are develop in Section \ref{s:tent-domains}.

In the sections below, we will always assume that cubes $Q\in \cubes$ and balls have radii at most $r<10\diam(X)$.
\subsection{Chord-arc domains containing the Jordan domains}\label{s:chord-arc-domains}

\begin{defn}[Chord-arc domains]
Let $(Y,\rho)$ be a metric space homeomorphic to $\R^2$ and $L\geq 1$.
A Jordan curve $\Gamma\subset Y$ is $\emph{$L$-chord-arc}$ if the following holds.
For any $x\neq y\in \Gamma$, if $\Gamma'$ is a shortest subcurve of $\Gamma$ with endpoints $x,y$, then $\calH^1(\Gamma')\leq L \rho(x,y)$.
\end{defn}

Our main goal of this subsection is to prove the following. It constructs for each
bubble a chord-arc domain which envelopes it.

\begin{prop}\label{l:chord-arc}
	Suppose that $(Y,\rho)$ is Ahlfors 2-regular with constant $C_{\rm AR}$ and is a $Q$-quasiconvex metric space which is homeomorphic to $\R^2$.
	For $B\subset Y$ a ball, let $\metricreg_{B}$ be as in Lemma \ref{l:circle-boundary-H}.
	There exist $C=C(Q, \Cregularity)$ and $L=L(Q, \Cregularity)$ such that the following holds.
	There is a Jordan curve $\hat{\Gamma}_B \subseteq C B$ which is $L$-chord-arc and surrounds $\metricreg_{B}$.
	If $\metrichatreg_B$ denotes the Jordan domain whose boundary is $\boundaryhatreg_B$ and $C B$ is contractible in $AB$ for some $A \geq C$, then
	\begin{align}\label{e:hat-H-contract}
		\metrichatreg_B \subseteq AB.
	\end{align}
\end{prop}

To prove Proposition \ref{l:chord-arc}, without loss of generality, we can assume $(Y,\rho)$ is geodesic. Note that the Ahlfors regularity of the equivalent geodesic space depends on $Q$, which is the reason that  the constants in the statement of Proposition \ref{l:chord-arc} also depend on $Q$. 
We fix a ball $B$ in $(Y,\rho)$ and denote $\metricreg \coloneqq \metricreg_B$ for the remainder of the subsection.

To prove Proposition \ref{l:chord-arc}, we will need the following topological result. The proof is easy (but messy) and we will omit it.

\begin{lem}\label{l:new-domain}
	Let $Y$ be homeomorphic to $\R^2$ and $\Gamma \subseteq Y$ a Jordan curve, $x,y \in \Gamma$ and write $\Gamma = \Gamma_1 \cup \Gamma_2$, where each $\Gamma_i$ is a Jordan arc with end points $x$ and $y$.
	Let $H_\Gamma$ denote the region bounded by $\Gamma$, suppose that $\Omega \subset H_\Gamma$ is connected and that $\tau\subset H_\Gamma$ is a simple curve connecting $x$ to $y$ such that $\tau \cap \Omega = \emptyset$.
    Then there is $i\in \{1,2\}$ such that $\Omega$ is contained in a bounded connected component of $X\setminus (\Gamma_i \cup \tau).$
\end{lem}

The chord-arc curve will be found by considering the following quantity.

\begin{defn}
	\label{d:H-hat}
	For $K\subset Y$ define
	\[ F(K) = \calH^1(K) + \sup_{y \in K}\dist(y,H) \]
	and let
		\[\calL \coloneqq \inf_K F(K)\]
		where the infimum is taken over all
        closed, bounded and connected 
        subsets $K$ of $Y$ for which $\metricreg$ is contained in a bounded connected component of $Y \setminus K$. 
        \end{defn}

\begin{lem}
	\label{l:find-Gamma}
	There exists a connected set $\Gamma\subset C_0 B$ such that $H$ is contained in a connected component of $X\setminus \Gamma$ and $F(\Gamma)=\calL$.
	If $CB$ is contractible in $AB$ for some $A\geq C$ then
	\begin{equation}
	\label{e:hat-H-contract2}
	H_B\subset A B
	\end{equation}
\end{lem}
  
\begin{proof}
        It follows from the coarea inequality that there exists $t \in [r_B,2r_B]$ such that $\calH^1(\partial B(x_B,t)) \lesssim \Cregularity \ r_B.$ Letting $K \coloneqq \partial \metricreg_{B(x_B,t)}$ (as in Lemma \ref{l:circle-boundary-H}), 
        we have $\calL \leq F(K) \lesssim \Cregularity\  r_B$,
        and note that $K$ is admissible as a competitor for Definition \ref{d:H-hat}.
        Thus, any infimising sequence $\{K_i\}$ must eventually satisfy $K_i \subseteq C_0B$ and $\calH^1(K_i) \lesssim_{\Cregularity} r_B$, where $C_0 \geq 1$ depends only on $\Cregularity$. 
        Then, by a theorem of Wa{\.z}ewski \cite{wazewski1927kontinua}  we may parametrize the $K_i$ and use Arzel\`a-Ascoli to get a limiting  connected set $\Gamma$. We have that  that $\metricreg$ is contained in a connected component of $X \setminus \Gamma$; indeed, we may assume WLOG that $\metricreg$ is the upper half plane, and that the sets $K_i$ are in the closed lower half plane giving that $\Gamma$ is in the closed lower half plane.
        We also have  $F(\Gamma) = \calL \lesssim \Cregularity \ r_B$.
		Thus, $\Gamma$ surrounds $\metricreg$ and $\Gamma \subseteq \Cchord B$ for some $\Cchord \geq  1$ independent of $B$.
	
	The inclusion \eqref{e:hat-H-contract2} follows from Lemma \ref{l:hom-interior} and the proof is similar to the proof of \eqref{e:H_B-contained-AB}. We will not repeat the details.
\end{proof}
	
	To prove Proposition \ref{l:chord-arc}, it remains to show that $\Gamma$ is a chord-arc Jordan curve. We start by showing it is a Jordan curve.

	\begin{lem}\label{l:Jordan}
	    The set $\Gamma$ is a Jordan curve.
	\end{lem}

	\begin{proof}
	Suppose the statement is false. Let $G$ be the connected component of $X \setminus \Gamma$ such that $\metricreg\subseteq G$. Then $\partial G$ is a Jordan curve by Lemma \ref{l:jordan-domain} and $\calH^1(\partial G) < \calH^1(\Gamma).$ Furthermore, since $d$ is a path metric it follows that $\dist(\partial G, \metricreg) \leq \dist(\Gamma, \metricreg)$. Thus, $F(\partial G) < F(\Gamma)$. This is a contradiction and completes the proof.
	\end{proof}

     We will prove that $\Gamma$ is $L$-chord arc for some $L$ large by contradiction. Before we get to this, we prove the following lemma which, if $L$ is much larger than the $C$ in \eqref{e:Lambda-Gamma}, gives us a way to find a \textit{more optimal} path (for the functional $F$) between points on $\Gamma$.
    
	\begin{lem}
	\label{claim-3}
	Let $x_0,y_0 \in \Gamma$ and write $\Gamma = \Gamma_1 \cup \Gamma_2$, where each $\Gamma_i$ is a Jordan arc with endpoints $x_0,y_0$. There exists a constant $C$, depending only on $\Cregularity$, and a closed and bounded set $\Lambda \subseteq Y$ with $x_0,y_0 \in \Lambda,$
	\begin{align}\label{e:Lambda-Gamma}
		\calH^1(\Lambda) \leq Cd(x_0,y_0), \quad \sup_{y \in \Lambda} \dist(y,H) \leq Cd(x_0,y_0) +  \sup_{y \in \Gamma} \dist(y,H),
	\end{align}
	and such that $\metricreg$ is contained in a bounded connected component of  $X \setminus (\Gamma_i \cup \Lambda)$ for some $i \in \{1,2\}.$
	\end{lem}

	\begin{figure}
		\centering
		\def\svgwidth{\columnwidth}
		\resizebox{\textwidth}{!}{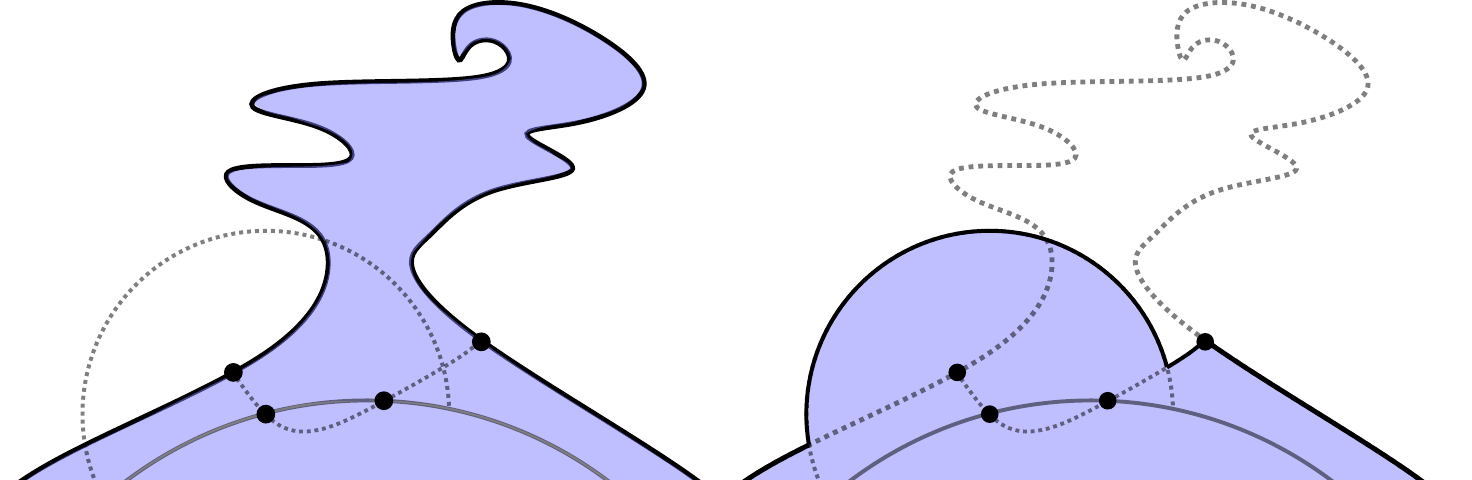}
		\caption{This figure shows how we modify a curve $\Gamma$ whose length between two points $x_0$ and $y_0$ is much bigger than $d(x_0,y_0).$ We replace the long arc $\Gamma$ by part of the geodesic connecting $x_0$ to $y_0$ and part of the exterior boundary of some suitable ball. This can be done in such a way that the new Jordan curve still surrounds the region $\metricreg$.}
		\label{fig:modifying}
	\end{figure}

	\begin{proof} Let $\tau$ be a geodesic from $x_0$ to $y_0$. If $\tau \cap \metricreg = \emptyset$, it follows directly from Lemma \ref{l:new-domain} that the conclusion is satisfied with $\Lambda = \tau$. 	Let us suppose instead that $\tau \cap \metricreg \neq\emptyset.$

	We define $\Lambda$ as follows. Let $\tau_{x_0}$ be the part of $\tau$ which connects $x_0$ to $\partial \metricreg$ and let $x_1$ be the end point of $\tau_{x_0}$ in $\partial \metricreg.$ Define $\tau_{y_0}$ and $y_1$ similarly. By the coarea inequality, there is $r \in [2d(x_1,y_1),3d(x_1,y_1)]$ such that $\calH^1(\partial B(x_1,r)) \lesssim \Cregularity \,  d(x_0,y_0)$. Define
	\[\eta = \partial \metricreg_{x_1,r} \setminus \metricreg.\]
	Then, set
	\begin{align}
		\Lambda = \tau_{x_0} \cup \tau_{y_0} \cup \eta.
	\end{align}

	The set $\Lambda$ is closed and bounded and it is clear that $x_0,y_0 \in \Lambda$ and that $\Lambda$ satisfies \eqref{e:Lambda-Gamma}. Thus, it only remains to find $i \in \{1,2\}$ such that $\Gamma_i \cup \Lambda$ separates $\metricreg$ from $\infty.$ For this, we proceed as follows. First, by Lemma \ref{l:new-domain}, there is $i \in \{1,2\}$ and bounded connected component $\Omega$ of $X \setminus (\Gamma_i \cup \tau)$ such that $x_B \in \Omega.$ Assume without loss of generality that $i =2.$ Before continuing with the proof, we make the following observation.
	\begin{equation}
	\label{claim-3i}z \in \partial \metricreg\setminus \overline{\Omega} \Rightarrow d(x_1,z) \leq 2d(x_1,y_1).
	\end{equation}

	Indeed, let $z \in \partial \metricreg \setminus \overline{\Omega}$ and suppose towards a contradiction that $d(x_1,z) > 2d(x_1,y_1).$ Let $\kappa \colon [0,1] \to X$ be a geodesic from $z$ to $x_B.$ Since $d(y,x_B) = r_B$ for each $y \in \partial \metricreg,$ this geodesic satisfies $\kappa(0) \in z$ and $\kappa(t) \in \metricreg$ for each $t \in (0,1].$ Since $\partial \Omega$ separates $z$ from $x_B,$ there exists $t_1 \in (0,1]$ such that $\kappa(t_1) \in \metricreg \cap \partial \Omega.$ The only part of $\partial \Omega$ contained in $\metricreg$ belongs to $\tau_{x_1,y_1}$ -- the part of $\tau$ between $x_1$ and $y_1$. Thus, $\kappa(t_1) \in \tau_{x_1,y_1}.$ However, then
	\begin{align}
		r_B = d(x_B,z)  &= d(x_B,\kappa(t_1)) + d(\kappa(t_1),z) \\
		&\geq d(x_B,x_1) - d(\kappa(t_1),x_1) + d(x_1,z) - d(x_1,\kappa(t_1)) \\
		&\geq r_B + d(x_1,z) - 2d(x_1,y_1) > r_B,
	\end{align}
	which is a contradiction.
	Thus \eqref{claim-3i} holds.

	Now let $\gamma$ be a curve connecting $x_B$ to $\infty$ and suppose that $\gamma$ does not intersect $\Gamma_2 \cup \tau_{x_0} \cup \tau_{y_0}$ (otherwise there is nothing to show). Let
	\begin{align}
		t_1 &\coloneqq \sup\{t \in \R \colon \gamma(t) \in \overline{\Omega}\}; \\
		t_2 &\coloneqq \sup \{ t \in \R \colon \gamma(t) \in H\}; \\
		t_3 &= \max\{t_1,t_2\}.
	\end{align}

	We have
	\begin{align}\label{e:property-gamma}
		\gamma(t_3) \in B(x_1,r) \mbox{ and } \gamma(t) \in X \setminus \metricreg \mbox{ for all } t \geq t_3.
	\end{align}
	The second condition in \eqref{e:property-gamma} is immediate from the definition. To check the first condition, suppose to begin with that $t_1 < t_2.$ Then $\gamma(t_3) \in \partial \metricreg \setminus \overline{\Omega}$ which implies $\gamma(t_3) \in B(x_1,r)$ by \eqref{claim-3i}. If instead $t_1 \geq t_2$ (so that $t_3 = t_1$), since $\gamma$ does not intersect $\Gamma_2 \cup \tau_{x_0} \cup \tau_{y_0},$ it must be that $\gamma(t_3) \in \tau_{x_1,y_1}.$ The first part of \eqref{e:property-gamma} follows from the fact that $\tau_{x_1,y_1}$ is a geodesic from $x_1$ to $y_1.$

	Since $\partial \metricreg_{x_1,r}$ separates $B(x_1,r)$ from $\infty,$ there then exists $t \geq t_3$ such that $\gamma(t) \in \partial \metricreg_{x_1,r}.$ Moreover, the second part of \eqref{e:property-gamma} implies $\gamma(t) \in \partial \metricreg_{x_1,r} \setminus \metricreg\in \eta.$ Thus, we have show that any curve $\gamma$ which connected $x_B$ to $\infty$ must intersect $\Gamma_2 \cup \Lambda.$ In particular, $x_B$ must be in a bounded connected component of $X \setminus (\Gamma_2\cup \Lambda).$ Moreover, since $\metricreg$ is connected and $\metricreg \cap (\Gamma_2 \cup \Lambda) = \emptyset,$ it must be that $\metricreg$ is contained in the same connected component as $x_B.$
\end{proof}

\begin{proof}[Proof of Proposition \ref{l:chord-arc}]
        Recalling Lemmas \ref{l:find-Gamma} and \ref{l:Jordan}, all that is left to show is that $\Gamma$ is chord-arc. Take two points $x_0 ,y_0 \in \Gamma$ and assume without loss of generality that $d(x_0,y_0) \leq r_B/10.$ Suppose towards a contradiction that 
		\begin{align}\label{e:fail-chord-arc}
			Cd(x_0,y_0) <  \calH^1(\Gamma_i), \quad i \in \{1,2\},
		\end{align}
        where $C$ is the constant from Lemma \ref{claim-3}, and $\Gamma_i \subseteq \Gamma$ are the two Jordan arcs with endpoint $x_0,y_0$ such that $\Gamma = \Gamma_1 \cup \Gamma_2$. 

	Assume, without loss of generality, that Lemma \ref{claim-3} holds for $i =2.$ By applying that lemma, there is a bounded connected component $D$ of $X \setminus (\Gamma_2 \cup \Lambda)$ such that $H \subseteq D$. Since $\calH^1(\Gamma_2 \cup \Lambda) < \infty$, Lemma \ref{l:jordan-domain} implies that $D$ is a Jordan domain with boundary $K \subseteq \Gamma_2 \cup \Lambda$. Since $K$ is closed, connected and bounded (it is a Jordan curve), it is a competitor for the functional $F$. Thus, by \eqref{e:Lambda-Gamma} and \eqref{e:fail-chord-arc}, 
	\begin{align}
		F(K)  &\leq  \calH^1(\Gamma_2) + \calH^1(\Lambda) + \sup_{y \in \Gamma_2 \cup \Lambda} \dist(y,\metricreg) \\
		&\leq  \calH^1(\Gamma_2)  + Cd(x_0,y_0) + \sup_{y \in \Gamma} \dist(y,\metricreg) \\
		&< \calH^1(\Gamma_2) +  \calH^1(\Gamma_1) + \sup_{y \in \Gamma} \dist(y,\metricreg) = F(\Gamma),
	\end{align}
	which is a contradiction.
\end{proof}

\subsection{Contractible metrics on the chord-arc domains} \label{s:contractible-metric}
Given a metric space $(Y,\rho)$ which is homeomorphic to $\R^2$ and collection of disjoint chord-arc regions in $Y$ (like those constructed in the previous section), we describe how to assign a new metric which is LLC on each of these regions. Before starting, it will be convenient to introduce some notation.

\begin{defn}\label{d:jordan-domains}
	Given $L \geq 1$ and a metric space $(Y,\rho)$ which is homeomorphic to $\R^2$, let $\jordan(Y,\rho)$ denote the set of Jordan domains $H \subseteq Y$ with $\calH^1(\partial H) < \infty$ and let $\jordan(L,Y,\rho)$ denote the subset of $\jordan(Y,\rho)$ whose boundary chord-arc with constant at most $L$. Let $\unionjordan(Y,\rho)$ be the set of $U \subseteq Y$ such that
	\begin{align}
		U = \bigcup_{i=1}^N H_i,
	\end{align}
	with $H_i \in \jordan(Y,\rho)$, $H_i \cap H_j = \emptyset$ for each distinct pair $i,j \in \{1,\dots,N\}$, and $\calH^1(\partial U) < \infty.$ The set $\unionjordan(L,Y,\rho)$ is defined similarly, requiring instead $H_i \in \jordan(L,Y,\rho).$ When it is clear, we will drop the dependency on $Y$ from our notation.
\end{defn}

	We will need the next result to identify \textit{corkscrew balls}.

\begin{lem}\label{l:find-corkscrew}
	Let $(Y,\rho)$ be $Q$-quasiconvex metric space which is homeomorphic to $\R^2$ and let $H \in \jordan(L,\rho)$ with boundary $\Gamma.$ For each $x \in \Gamma$ and $0 < r < \diam(\Gamma)$ there exists a point $z \in H \cap B(x,r)$ such that $B(z,cr) \subseteq H$ for some absolute constant $c = c(L,Q)$.
\end{lem}

\begin{proof}	
	Without loss of generality, we may assume that $(Y,\rho)$ is geodesic. Fix $x_1 \in \Gamma$ and let $0 < r < \eta\diam(\Gamma)$ for some $\eta \in (0,1/10)$ to be chosen sufficiently small. Let $x_2 \in \Gamma$ be a point in $\Gamma$ which is furthest from $x_1$. Since $\eta \in (0,1/10)$, we have $x_2 \in \Gamma \setminus B(x_1,5r)$. Then, since $\partial B(x_1,r)$ separates $x_1$ from $x_2$, there exists an arc $\tau \colon [0,1] \to \partial B(x_1,r)$ with $\tau((0,1)) \subseteq H$ and whose endpoints split $\Gamma$ into two Jordan sub-arcs $\Gamma_1 \cup \Gamma_2$ with $x_i \in \Gamma_i$. We note, in  particular, that 
    since $\Gamma$ is a Jordan curve, and $\Gamma_i$ are connected,
	\begin{align}
		\calH^1(\Gamma_i) \geq 2 r. 
	\end{align}
	
	Let $\gamma \colon [-r,r] \to \Gamma$ be a bi-Lipschitz parametrization (with constant depending on $L$) of the smallest arc in $\Gamma$ which contains $\Gamma \cap B(x_1,2r)$ with $\gamma(0) = x.$ Let
	\[\Gamma_L = \gamma([-r,0]) \mbox{ and } \Gamma_R = \gamma([0,r]).\]
	We cannot have $\tau(0),\tau(1) \in \Gamma_L$ (resp. $\Gamma_R)$ -- otherwise there is $i \in \{1,2\}$ such that $\Gamma_i \subseteq \Gamma_L$ (resp. $\Gamma_R$) which means that $x_i \not\in \Gamma_i$. Thus, we will assume without loss of generality that 
	\[\tau(0) \in \Gamma_L \mbox{ and } \tau(1) \in \Gamma_R.\]
	
	Let $\alpha \in (0,1/4)$ to be chosen sufficiently small. We have  
	\begin{align}\label{e:Gamma-L}
		\Gamma_L \cap B(\tau(1) , 2\alpha r) = \emptyset. 
	\end{align}
	Indeed, if \eqref{e:Gamma-L} fails there exists $r_0 \in [-r,0]$ such that $\gamma(r_0) \in B(\gamma(r),2\alpha r)$. Since $\gamma$ is bi-Lipschitz, this implies that 
	\begin{align}
		r \lesssim_L \ell(\gamma_{[0,r]}) \leq \ell(\gamma_{[r_0,r]}) \lesssim_L \alpha r,
	\end{align}
	which is contradiction for $\alpha$ small enough depending on $L$. Thus, we can define 
	\begin{align}
		t_0 = \inf\{ t \in [0,1] \colon \Gamma_L \cap B(\tau(t),2\alpha r ) =\emptyset\} \subseteq (0,1]. 
	\end{align}
	
	We claim that
	\begin{align}
		\Gamma \cap B(\tau(t_0),\alpha r) = \emptyset.
	\end{align}
	Suppose towards a contradiction that there exists $z_2 \in \Gamma \cap B(\tau(t_0),\alpha r) \neq\emptyset.$ By definition of $t_0$, we have $\Gamma_L \cap B(\tau(t_0),\alpha r) = \emptyset$. Using this, and the fact that $\tau(t_0) \in \partial B(x,r)$, it follows that $z_2 \in (\Gamma_R \cap B(\tau(t_0),\alpha r)) \setminus B(x,r/2).$ By a similar argument, we find a corresponding point $z_1 \in (\Gamma_L \cap B(\tau(t_0),3\alpha r)) \setminus B(x,r/2).$ Let $t_1 < 0 < t_2$ such that $z_i = \gamma(t_i)$. Since $z_1 \in \Gamma_L \setminus B(x,r/2)$, $z_2 \in \Gamma_R \setminus B(x,r/2)$, and $\gamma$ is bi-Lipschitz (with constant depending on $L$), we have 
	\[\ell(\gamma|_{[t_1,t_2]}) = \ell(\gamma|_{[t_1,0]}) + \ell(\gamma|_{[0,t_2]}) \gtrsim_L r.\]
	But then, by the triangle inequality,
	\begin{align}
		d(z_1,z_2) \lesssim \alpha r \lesssim \alpha \ell(\gamma|_{[t_1,t_2]}),
	\end{align}
	which contradicts the fact that $\Gamma$ is chord-arc for $\alpha$ sufficiently small depending on $L$. 
\end{proof}

	It will be useful to consider a class of domains which give large mass to the corkscrew balls constructed above. The relevant definition is found below.

	\begin{defn}
		A domain $H \in \jordan(L,\rho)$ satisfies the \textit{lower mass property} (LMP) with constant $\alpha > 0$ if, for each ball $B \subseteq H$ with $r_B\leq 10\diam X$ we have $\calH^2_\rho(B) \geq \alpha r_B^2.$ We say $U = \bigcup_{i \in I} H_i \in \unionjordan(L,\rho)$ satisfies the LMP with constant $\alpha$ if each $H_i$ satisfies the LMP with constant $\alpha$.
	\end{defn}

    \begin{rem}
		This is closely related but weaker than being lower Ahlfors 2-regular. The main difference here is that we are only asking for lower mass bounds on the balls that are strictly contained in one of the Jordan domains. 
	\end{rem}

	This property prevents the accumulation of domains with large boundary, as we show below.
	
		\begin{lem}\label{l:accumulation}
		Suppose $(Y,\rho)$ is homeomorphic to $\R^2$, upper Ahlfors 2-regular, $Q$-quasiconvex and $U = \bigcup_{i \in I} H_i \in \unionjordan(L,\rho)$ has the LMP with constant $\alpha > 0$. Let $x \in Y \setminus U$, $r > 0$ and let $I_{x,r}$ denote the set of indices $i \in I$ such that $H_i \cap B(x,r) \neq\emptyset$. For each $i \in I_{x,r}$ there is a ball $B_i$ such that 
		\begin{align}\label{e:ball}
			B_i \subseteq B(x,2Qr) \quad \mbox{ and } \quad \calH^2_\rho(H_i \cap B_i) \gtrsim_{\alpha,Q,L} \min\{r , \diam(\Gamma_i)\}^2.  
		\end{align} 
		In particular, if $I_{x,r}' \subseteq I_{x,r}$ is the set of indices such that $\diam(\Gamma_i) > r$, then $|I_{x,r}'| \lesssim_{C_0,\alpha, Q, L} 1$. 
	\end{lem}

	\begin{proof}
		Fix $x \in Y \setminus U$ and $r > 0$. Since $(Y, \rho)$ is $Q$-quasiconvex and for each $i \in I_{x,r}$ we have $H_i \cap B(x,r) \neq\emptyset$ and $x \not\in H_i$, there must exist a point $z_i \in \partial H_i \cap B(x,Qr)$. Let $r' = \min\{r,\diam(\Gamma)\}$ and let $B_i = B(z_i,r') \subseteq B(x,2Qr)$. To show the lower bound in \eqref{e:ball}, consider the associated corkscrew ball $B_i' \subseteq H_i \cap B_i$ obtained by applying Lemma \ref{l:find-corkscrew}. It follows from the LMP that $\calH^2(B_i') \gtrsim_{\alpha,Q,L} (r')^2$, which gives us the desired lower bound. The claim regarding the set $I_{x,r}'$ follows from the fact that $B_i' \subseteq H_{i}$ and $\{H_{i}\}_{i \in I_{x,r}}$ are disjoint, since then 
		\begin{align}
			|I_{x,r}'| r^2 \lesssim_{\alpha,Q,L} \sum_{i \in I_{x,r}'} \calH^2(B_i') \leq \calH^2(B(x,2Qr)) \lesssim_{C_0,Q} r^2. 
		\end{align}
		This finishes the proof. 
	\end{proof}
	
	\begin{cor}\label{c:accumulation}
		Let $(Y,\rho)$ and $U$ satisfy the hypotheses of Lemma \ref{l:accumulation}. If $\{x_j\}_{j \in \N}$ is a sequence of points converging to some $x \in Y \setminus U$ with $x_{j} \in H_{i(j)}$, then there exists $z_j \in \partial H_{i(j)}$ such that $z_j \to x$ and $\diam_\rho(\Gamma_{i(j)}) \to 0$. 
	\end{cor}

Fix a metric space $(Y,\rho)$ which $Q$-quasiconvex, homeomorphic to $\R^2$ and upper Ahlfors 2-regular for the remainder of the subsection. We start by describing the metric we impose on each domain.

\begin{lem}\label{l:metric-H}
	Let $H \in \jordan(L,\rho)$ with boundary $\Gamma$ and identify $\overline{H}$ (via the Riemann mapping theorem) with $ \Gamma  \times [0,1]/ \sim$, where $\sim$ identifies all points of the form $(x,0)$. Define a metric $\rho_H$ on $\overline{H}$ by
	\begin{align}\label{e:metric-H}
		\rho_H\left((x,t), (y,s)\right) = \diam(\Gamma)|t-s| + \min\{s,t\}\rho(x,y).
	\end{align}
	Then, $\rho_H$ agrees with $\rho$ on $\Gamma \times \Gamma$, the identity map $(H,\rho)\to (H,\rho')$ is a homeomorphism, $(\overline{H},\rho_H)$ is Ahlfors 2-regular with regularity constant depending only on $L$, there exists $A \geq 1$ depending only on $L$ such that every ball $B \subseteq (\overline{H},\rho_H)$ is contractible in $AB$, and
	\begin{align}\label{e:metric-distortion-cone}
		|\rho(w,z) - \rho_H(w,z) | \lesssim \diam(H)
	\end{align}
	for all $w,z \in H.$
\end{lem}

\begin{proof}
	Assume without loss of generality that $\diam(\Gamma) = 1.$ The first two properties, that $\rho_H$ agrees with $\rho$ on $\Gamma \times \Gamma$ and the identity map is a homeomorphism, are immediate from the definitions. Since $\Gamma$ is chord-arc, $(\overline{H},\rho_H)$ is bi-Lipschitz equivalent to the unit disc in $\R^2$. Since bi-Lipschitz maps preserve Ahlfors regularity and the contractibility of balls (up to a constant determined by the bi-Lipschitz constant), it follows that $(\overline{H},\rho_H)$ is Ahlfors 2-regular and any ball $B$ in $(\overline{H},\rho_H)$ is contractible in $AB$ for some $A$ depending only on $L$. Equation \eqref{e:metric-distortion-cone} follows from that fact that $\rho(w,z) \leq \diam(H)$ and $\rho_H(w,z) \lesssim 1 \leq \diam(H)$ for each $w,z \in H.$
\end{proof}

We now describe how to assign a metric on $Y$ which is LLC on a collection of given Jordan domains with chord-arc boundaries and agrees with the original metric outside of these regions.

\begin{lem}\label{l:homeomorphic2}
	Let $U = \bigcup_{i \in I} H_i \in \unionjordan(L,\rho)$ satisfy the LMP with constant $\alpha > 0.$ Define the quantity $\rho'$ on $Y \times Y$ by
	\begin{align}
		\rho'(x,y) =
		\begin{cases}
			\rho_{H_i}(x,y) & \mbox{ if } x,y \in H_i; \\
			\rho(x,y) & \mbox{ if  } x,y \in Y \setminus U; \\
			\inf_{b \in \Gamma_j} [ \rho(x,b) + \rho_{H_j}(b,y) ] & \mbox{ if } x \in Y \setminus U, \  y \in H_j;\\
			\inf_{a \in \Gamma_i, b\in\Gamma_j} [ \rho_{H_i}(x,a) + \rho(a,b) + \rho_{H_j}(b,y)   ] & \mbox{ if } x \in H_i, \ y \in H_j,
		\end{cases}
	\end{align}
	where $\rho_{H_i}$ is the metric defined in \eqref{e:metric-H}. Then, $\rho'$ is a metric, the identity map  $ (Y,\rho) \to (Y,\rho')$ is a homeomorphism, $(Y,\rho')$ is $Q'$-quasiconvex with constant depending only on $L$ and $Q$ and is upper Ahlfors 2-regular with regularity constant depending only on $\alpha,L, Q$ and the regularity constant of $(Y,\rho)$. Furthermore, there exists $A \geq 1$ depending only on $L$ such that every ball $B \subseteq \overline{H_i}$ for some $i \in I$ is contractible in $AB$, and
	\begin{align}\label{eq:distortion-estimate}
		|\rho'(x,y) - \rho(x,y)| \leq \max\{\diam(H_i):H_i \ni x \mbox{ or } H_i \ni y\}.
	\end{align}
	for each $x,y \in Y.$
\end{lem}

\begin{proof}
	Since the $H_i$ are disjoint, it is straightforward to check that $\rho'$ is a metric. Equation \eqref{eq:distortion-estimate} and the statement concerning contractibility both follows immediately from Lemma \ref{l:metric-H}.

	We start by checking the identity map $\iota$ is a homeomorphism. Since $\rho'$ agrees with $\rho$ on $Y \setminus U,$ we only need to check that $\iota$ defines a homeomorphism from $(K,\rho)$ to $(K,\rho')$, where $K \subseteq Y$ is some compact set which contains an open neighbourhood of $U$. Since $\iota$ is injective, it then suffices to check that it is continuous on $K$. By Lemma \ref{l:metric-H} (and the fact that $\rho'$ agrees with $\rho$ on $Y \setminus U$) it is only necessary to check continuity at a point $x \in \partial H_i.$ Let $\{x_j\}$ be sequence of point converging monotonically to $x$ in $(Y,\rho)$. Since $\rho'$ agrees with $\rho$ on $Y \setminus U$, we can assume that for each $j$ there is $i(j) \in I$ such that $x_j \in H_{i(j)}$. Let $z_{j} \in \partial H_{i(j)}$ be the sequence of points obtained by applying Corollary \ref{c:accumulation}. By definition of the metrics $\rho'$ and $\rho_{H_i}$, we have 
	\begin{align}
		\rho'(x,x_j) \leq \rho(x,z_j) + \rho_{H_{i(j)}}(x_j,z_j)  \leq \rho(x,z_j) + C{\diam}_\rho(\Gamma_{i(j)}) \to 0.
	\end{align}

	Next, we check that $(Y,\rho')$ is $Q'$-quasiconvex. It suffices to check that any pair of points $x,y \in Y \setminus U$ can be connected by a curve $\gamma$ such that $\ell_{\rho'}(\gamma) \lesssim \rho'(x,y).$ Indeed, if $x$ and $y$ are in the same connected component of $U$ then it is easy to construct such a curve using the quasiconvexity of $U$. If $x,y$ are in different connected components $U$ or if only one of the points is contained in $U$, one first connects $x$ or $y$ (or both) to the boundary of $U$ using quasiconvexity, then joins these curves using the curve which we will now construct for points in $Y \setminus U.$ So, let us fix some $x,y \in Y \setminus U.$ By assumption, there exists a curve $\gamma \colon [0,1] \to Y$ connecting $x$ to $y$ such that
	\begin{align}
	\ell_\rho(\gamma) \leq Q\rho(x,y) = Q\rho'(x,y).
	\end{align}
	Let $V \coloneqq \gamma^{-1}(U)$. We can write $V \coloneqq \bigcup_{j \in J} V_j$, where each $V_j = (a_j,b_j)$ is an open interval in $[0,1]$ and for each $j \in J$ there exists $i(j) \in I$ such that
	\begin{align}\label{e:properties-V_j}
		\gamma(V_j) \subseteq H_{i(j)}, \ \gamma(a_j) \in \partial H_{i(j)} \mbox{ and } \gamma(b_j) \in H_{i(j)}.
	\end{align}
	For each $j \in J,$ let $\tau_j \colon \overline{V_j} \to \overline{H_{i(j)}}$ be a curve connecting $\gamma(a_j)$ to $\gamma(b_j)$ with
	\[\ell_{\rho'}(\tau_j) \lesssim_L \rho'(\gamma(a_j),\gamma(b_j)) = \rho(\gamma(a_j),\gamma(b_j)).\] Then, define $\tau \colon [0,1] \to Y$ by
	\begin{align}
		\tau(t) \coloneqq
		\begin{cases}
			\gamma(t) & \mbox{ if } t \in [0,1] \setminus V; \\
			\tau_j(t) & \mbox{ if } t \in V_j.
		\end{cases}
	\end{align}
	Computing the length of $\tau$ (making use of the fact that $\rho' = \rho$ on the complement of $U$), we get
	\begin{align}
		\ell_{\rho'}(\tau) &\leq  \ell_{\rho}(\gamma|_{[0,1]  \setminus V}) + \sum_{j \in J} \ell_{\rho'}(\tau_j) \leq  \ell_{\rho}(\gamma|_{[0,1]  \setminus V}) + C_L\sum_{j \in J} \rho(\gamma(a_j),\gamma(b_j)) \\
		&\leq \ell_{\rho}(\gamma|_{[0,1]  \setminus V}) + C_L \sum_{j \in J} \ell_{\rho}(\gamma|_{V_j}) \lesssim_{L,Q} \rho'(x,y),
	\end{align}
	as required.

	Finally, we check upper regularity. Fix a ball $B = B_{\rho'}(x,r).$ If $B \subseteq Y \setminus U$ (resp. $B \subseteq H_i$) then upper regularity is immediate from the fact that $(Y,\rho)$ is upper Ahlfors 2-regular (resp. $(H_i,\rho_{H_i})$ is Ahlfors 2-regular). Assume instead that $B \cap U \neq\emptyset$ and $B \cap (Y \setminus U) \neq\emptyset.$ By dilating the radius slightly, we can assume that $x \in Y \setminus U.$ Let
	\begin{align}
		\calI_{1} &\coloneqq  \{ i \colon H_i \cap B \neq\emptyset \mbox{ and } \diam(\Gamma_i) > r\}; \\
		\calI_{2} &\coloneqq \{ i \colon H_i \cap B \neq\emptyset \mbox{ and } \diam(\Gamma_i) \leq r\}.
	\end{align}
	By Lemma \ref{l:accumulation}, we have $|\calI_{1}| \leq C_1$ for some $C_1$ depending on $C_0,\alpha,L,Q$, and $\calH_\rho^2(H_i \cap 2QB) \gtrsim \diam(\Gamma_i)^2$ for each $i \in \calI_2$. By Ahlfors regularity we have $\calH_{\rho'}^2(H_i \cap B) \lesssim r^2$ for each $i \in \calI_{1}$, and $\calH_{\rho'}^2(H_i \cap B) \lesssim \diam_{\rho'}(H_i)^2 \lesssim \diam_{\rho'}(\Gamma_i)^2$ for each $i \in \calI_2$. Putting this together, we get
	\begin{align}
		\calH^2_{\rho'}(B) &= \calH^2_{\rho'}(B \setminus U) + \sum_{i \in \calI_{1}} \calH^2_{\rho'}(H_i \cap B) + \sum_{i \in \calI_{2}} \calH^2_{\rho'}(H_i \cap B) \\
		&\lesssim_{C_0,C_1}  r^2 +   \sum_{i \in \calI_{2} } \calH^2_{\rho}(H_i \cap 2QB)^2 \lesssim_{C_0,Q} r^2,
	\end{align}
	as required.
\end{proof}

In practice, we will also need to assign a metric which is LLC on the exterior of a given chord-arc domains and agrees with the original metric on the boundary of that domain.
To this end, we need a definition of $\rho_{Y\setminus H}$
similar to the one defined in \eqref{e:metric-H}, but conjugated with a map taking the inside of a disc to its complement (As one may consider a domain and its complement as having their union be a sphere rather than a plane).  We omit the details of this definition.

The following lemma is proved analogously to the previous one.
\begin{lem}\label{l:outside-is-concrete}
	Let $H \in \jordan(L,\rho)$ and define a metric $\rho'$ on $Y$ by
	\begin{align}
		\rho'(x,y) =
		\begin{cases}
			\rho_{Y\setminus H}(x,y) & \mbox{ if } x,y \in Y \setminus H; \\
			\rho(x,y) & \mbox{ if  } x,y \in H; \\
			\inf_{a \in \Gamma} [ \rho(x,a) + \rho_{Y \setminus H}(a,y) ] & \mbox{ if } x \in H \mbox{ and } y \in Y \setminus H,
		\end{cases}
	\end{align}

Then, $\rho'$ is a metric, the identity map $(Y,\rho) \to (Y,\rho')$ is a homeomorphism, $(Y,\rho')$ is $Q'$-quasiconvex with constant depending only on $L$ and $Q$ and is upper Ahlfors 2-regular with regularity constant depending only on $L$ and the regularity constant of $(Y,\rho)$. Furthermore, there exists $A \geq 1$ depending only on $L$ such that every ball $B \subseteq Y \setminus H$ is contractible in $AB$.
\end{lem}

\subsection{Tent domains in the chord-arc domains}\label{s:tent-domains} In this section, we define certain \textit{tent domains} in the metric space $(H,\rho_H)$ from Lemma \ref{l:metric-H}. They will be used in Section \ref{s:CA-domains-in-modified} to construct new chord-arc domains after applying the metric modification described above. If $U$ is a domain where we modify the metric, and $U'$ is another domain which intersects it, one should think that we replace each segment of $\partial U'$ which a tent-like object, which is chord-arc and makes a large angle with $\partial U$.

\begin{figure}
	\centering
	\def\svgwidth{\columnwidth}
	\resizebox{\textwidth}{!}{
\begingroup%
  \makeatletter%
  \providecommand\color[2][]{%
    \errmessage{(Inkscape) Color is used for the text in Inkscape, but the package 'color.sty' is not loaded}%
    \renewcommand\color[2][]{}%
  }%
  \providecommand\transparent[1]{%
    \errmessage{(Inkscape) Transparency is used (non-zero) for the text in Inkscape, but the package 'transparent.sty' is not loaded}%
    \renewcommand\transparent[1]{}%
  }%
  \providecommand\rotatebox[2]{#2}%
  \newcommand*\fsize{\dimexpr\f@size pt\relax}%
  \newcommand*\lineheight[1]{\fontsize{\fsize}{#1\fsize}\selectfont}%
  \ifx\svgwidth\undefined%
    \setlength{\unitlength}{455.30427707bp}%
    \ifx\svgscale\undefined%
      \relax%
    \else%
      \setlength{\unitlength}{\unitlength * \real{\svgscale}}%
    \fi%
  \else%
    \setlength{\unitlength}{\svgwidth}%
  \fi%
  \global\let\svgwidth\undefined%
  \global\let\svgscale\undefined%
  \makeatother%
  \begin{picture}(1,0.37003638)%
    \lineheight{1}%
    \setlength\tabcolsep{0pt}%
    \put(0,0){\includegraphics[width=\unitlength,page=1]{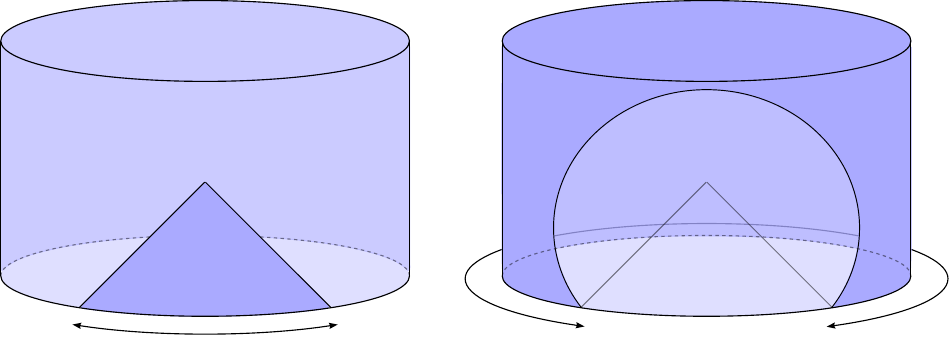}}%
    \put(0.33145186,-0.00310469){\color[rgb]{0,0,0}\makebox(0,0)[lt]{\lineheight{1.25}\smash{\begin{tabular}[t]{l}$I$\end{tabular}}}}%
    \put(0.88146809,-0.00310469){\color[rgb]{0,0,0}\makebox(0,0)[lt]{\lineheight{1.25}\smash{\begin{tabular}[t]{l}$I$\end{tabular}}}}%
    \put(0.25847299,0.14679729){\color[rgb]{0,0,0}\makebox(0,0)[lt]{\lineheight{1.25}\smash{\begin{tabular}[t]{l}$T_I$\end{tabular}}}}%
    \put(0.62544554,0.20583951){\color[rgb]{0,0,0}\makebox(0,0)[lt]{\lineheight{1.25}\smash{\begin{tabular}[t]{l}$T_I$\end{tabular}}}}%
    \put(0.13212843,0.06852802){\color[rgb]{0,0,0}\makebox(0,0)[lt]{\lineheight{1.25}\smash{\begin{tabular}[t]{l}$\Omega_I$\end{tabular}}}}%
    \put(0.85883905,0.2523674){\color[rgb]{0,0,0}\makebox(0,0)[lt]{\lineheight{1.25}\smash{\begin{tabular}[t]{l}$\Omega_I$\end{tabular}}}}%
  \end{picture}%
\endgroup%
}
	\caption{The domains $\Omega_I$ constructed in Lemma \ref{l:tent-domains} when the length of $I$ is relatively small compared to $\partial H$ (left-hand side) and when the length of $I$ is relatively large comparable compared to $\partial H$ (right-hand side). On the right-hand side, one should image that $\Omega_I$ fills the whole of $H$ outside of the circular region bounded $T_I$.}
	\label{fig:tents}
\end{figure}

The main result is stated below, see also Figure \ref{fig:tents}.

\begin{lem}\label{l:tent-domains}
	Let $H \in \jordan(L,\rho)$ and let $\Delta$ denote the set of closed intervals in $\partial H.$ There is a collection of domains $\{\Omega_I\}_{I \in \Delta}$ in $H$ such that each $\Omega_I$ is a chord-arc Jordan domain, with constant comparable to $L$, whose boundary can be written as $\partial \Omega_I = I \cup T_I$ for some arc $T_I \subseteq H$ satisfying
	\begin{align}\label{e:length-T_I}
		\calH^1_{\rho_H}(T_I) \lesssim_L \rho(a_I,b_I)
	\end{align}
	and
	\begin{align}\label{e:large-angle-main-result}
		\min\{ \rho_H(x,a_I) , \rho_H(x,b_I)\} \lesssim {\dist}_{\rho_H}(x, \partial H)
	\end{align}
	for each $x \in T_I$, where $a_I,b_I$ are the endpoints of $I$. Moreover, if $I,I' \in \Delta$ have disjoint interiors, then $\Omega_I \cap \Omega_{I'} = \emptyset$ and, for each $x \in T_I$ and $x' \in T_{I'}$, there exist points $z(x) \in \partial I$ and $z(x') \in \partial I'$ such that
	\begin{align}\label{e:path-metric}
		\rho_H(x,z(x)) + \rho_H(x',z(x')) \lesssim_L \rho_H(x,x').
	\end{align}
\end{lem}

\begin{proof}
	Assume without loss of generality that $\diam(\partial H) = 1.$ The properties of the domains we wish to construct are invariant under $CL$-bi-Lipschitz homeomorphisms of $\overline{H},$ thus, we will assume that $\overline{H}$ is the boundary of a cylinder in $\R^3$ (base radius equal to 1 and height equal to 10) with the bottom open disc removed equipped with Euclidean metric $|\cdot|$ i.e.,
	\begin{align}
		\overline{H} \coloneqq (S^1 \times [0,10] ) \cup ( B(0,1) \times \{10\}) \subseteq (\R^2 \times \R,|\cdot|).
	\end{align}

	We let $\Omega_I$ be the Jordan domain bounded by the Jordan curve $I \cup T_I$ for some $T_I$ which we now define. Abusing notation slightly, we define $T_I$ as the image of some Lipschitz curve $T_I(t)$. \\

	Suppose first that $\ell(I) \leq 3\calH^1(S^1)/4.$ Let $\gamma_I \colon [0,\ell(I)] \to I$ be an arc length parametrisation of $I$ and let $g_I \colon [0,\ell(I)] \to [0,\ell(I)/2)]$ be the function which is linear on $[0,\ell(I)/2]$ and $[\ell(I)/2]$ and takes values $g_I(0) = g_I(\ell(I)) = 0$ and $g_I(\ell(I)/2) = \ell(I)/2.$ Let $T_I \colon [0,\ell(I)] \to I \times [0,1]$ be the Lipschitz curve defined by
	\begin{align}
		T_I(t) \coloneqq (\gamma_I(t) , g_I ( \gamma_I(t))).
	\end{align}
	Note for later that
	\begin{align}\label{e:large-angle-1}
		\dist(T_I(t) , \partial H) \gtrsim \min \{t , \ell(I) - t\}
	\end{align}
	for each $t \in [0,\ell(I)].$ \\

	Suppose instead that $\calH^1(I) > 3\calH^1(S^1)/4$. Let $J_I \coloneqq S^1 \setminus I$ which satisfies $\ell(J_I) \leq \calH^1(S^1)/4.$ Let $T_I \colon [0,\ell(J_I)] \to S^1 \times [0,1]$ be a Lipschitz curve such that
	\begin{align}\label{e:large-angle-2}
		\dist(T_I(t) , T_{J_I} \cup \partial H) \gtrsim \min \{ t , \ell(J_I) - t\}
	\end{align}
	for each $t \in [0,\ell(J_I)].$ The existence of such a curve is clear but the details are tedious and we will omit them. \\

	We now check that $\{\Omega_I\}_{I \in \Delta}$ satisfies the desired properties. Fix some $I \in \Delta$. Since $I$ and $T_I$ are chord-arc and $T_I$ satisfies either \eqref{e:large-angle-1} or \eqref{e:large-angle-2}, it follows that $\partial \Omega_I$ is chord-arc. If $a_I,b_I$ are the endpoints of $I$, then $\ell(I) \lesssim \rho(a_I,b_I)$ in Case 1 and $\ell(J_I) \lesssim \rho(a_I,b_I)$ in Case 2. Inequality \eqref{e:length-T_I} follows from this and the fact that $T_I$ is a Lipschitz of $[0,\ell(I)]$ in Case 1, and a Lipschitz image of $[0,\ell(J_I)]$ in Case 2. Inequality \eqref{e:large-angle-main-result} follows from \eqref{e:large-angle-1} in Case 1 and \eqref{e:large-angle-2} in Case 2.

	We finish by checking that domains corresponding to disjoint interval are disjoint and satisfy \eqref{e:path-metric}. Let $I,I' \in \Delta$ have disjoint interior and let $x \in T_I$ and $x' \in T_{I'}.$ \\

	\noindent\textit{Case 1.} Suppose that \[\ell(I),\ell(I') \leq 3\calH^1(S^1)/4.\]
	Since $\Omega_I \subseteq I \times [0,1]$ and $\Omega_{I'} \subseteq I' \times [0,1],$ the domains are disjoint. Write $x = (x_1,x_2)$ and $x' = (x_1',x_2')$ where $x_1,x_1' \in S^1$ and $x_2,x_2' \in [0,1].$ Let $R$ be the shortest arc in $S^1$ which connects $x_1'$ to $x_2'$. Let $z(x)$ be the endpoint of $I$ contained in $R$ and let $z(x')$ be the endpoint of $I'$ contained in $R.$ The projection of $T_I$ (resp. $T_{I'}$) onto $I$ (resp. $I'$) is bi-Lipschitz. Thus,
	\begin{align}
		| x -z(x) | + | x' - z(x') | &\lesssim | x_1 - z(x) | + | x_1' - z(x') |  \leq \ell(R)  \\
		&\lesssim |x_1' - x_1'| \leq |x-x'|.
	\end{align}

	\noindent\textit{Case 2.} Suppose that
	\[ \ell(I) > 3\calH^1(S^1)/4 \quad \mbox{ and } \quad \ell(I') \leq  \calH^1(S^1)/4. \]
	The domain $\Omega_I$ avoids $\Omega_{J_I}$ which contains $\Omega_{I'}$, hence, the domains are disjoint. Let $z(x)$ be the point in $\partial I$ such that the arc connecting $x$ to $z(x)$ in $T_I$ has minimal length. Let $t \in [0,\ell(S_I)]$ su that $x = T_I(t)$ and suppose without loss of generality that $z(x) = T_I(0).$ Let $z(x')$ be the end point of $\partial I'$ between $x'$ and $z(x').$ If $|x'-z(x')| \leq 10|x-z(x)|$, by \eqref{e:large-angle-2} and the fact that $\Omega_{I'} \subseteq \Omega_{J_I}$, we have
	\begin{align}
		| x - x' | \gtrsim t \geq | x - z(x) | \gtrsim  |x - z(x) | +	| x' - z(x') |.
	\end{align}
	Suppose instead $|x'-z(x')| > 10 |x-z(x)|$. Since $\ell(I') \leq \calH^1(S^1)/4,$ we also  have $|x'-z(x)| > 10 |x-z(x)|$. So, by the triangle inequality,
	\begin{align}
		| x - x' | &\geq | x' - z(x) | - | x - z(x) | \gtrsim |x' - z(x) | \\
		&\geq |x - z(x) | + |x' - z(x') |,
	\end{align}
	which completes the proof of \eqref{e:path-metric} in Case 2. \\

	Since $I$ and $I'$ are disjoint subsets of $S^1$, at most one of these interval can have length larger than $3\calH^1(S^1)/4.$ If this holds for one of the intervals, then the other must have length at most $\calH^1(S^1)/4.$ Thus, by symmetry, Case 1 and Case 2 cover all possibilities.
\end{proof}

We take this opportunity to define, for an interval $J\subset \partial H$, the domain $R_J\subset Y\setminus H$, using the notation of \eqref{e:metric-H}, as
\begin{align}\label{e:RJ-def}
	R_J(r):=\{(x,t):x\in J, t\in  (0,r)\}\,.
\end{align}
Note that $R_J$ is connected,  and, using the notation of Lemma \ref{l:outside-is-concrete},
has
\begin{align}\label{e:RJ-def-2}
	{\diam}_{\rho'}(R_J(r))\leq r+{\diam}_\rho(J).
\end{align}

\section{Chord-arc domains in the modified metric space}\label{s:CA-domains-in-modified}
Proposition \ref{l:chord-arc} provides us with a chord-arc region for each minimal cube in the original metric space $(X,d)$. It is easy to split the minimal cubes in $X$ into finitely many families wherein each family these chord-arc regions are disjoint. One may hope then to iterate the modification procedure of the previous section over each family to remove the non-LLC parts of $X$ after finitely many steps. Unfortunately, after each modification of the metric, it may be that the regions from later families are no longer chord-arc with respect to the new metric. In this section we show how to modify the regions at each stage so that they are chord-arc with respect to the new metric and agree with the old regions outside of where the metric was modified. The main result is the following.

\begin{prop}\label{l:main-modification}
	Suppose $(Y,\rho)$ is homeomorphic to $\R^2$, $Q$-quasiconvex and upper Ahlfors 2-regular. Let $U,U' \in \unionjordan(L,\rho)$ satisfy the LMP with constant $\alpha > 0$. If $\rho'$ is the metric obtained by applying Lemma \ref{l:homeomorphic2} with the set $U$, then there exists a modification $G' \in \unionjordan(L',\rho')$ of $U'$ which satisfies the LMP with constant $\beta >0$ such that
	\[ G' \setminus U = U' \setminus U \quad \mbox{ and } \quad {\diam}_{\rho'}(G') \lesssim_L {\diam}_\rho(U'). \]
	Here, $L' = L'(L)$ and $\beta = \beta(\alpha,L,Q).$ Moreover, if $U_1' , U_2' \in \unionjordan(L,\rho)$ are disjoint, then the corresponding sets $G_1',G_2' \in \unionjordan(L',\rho')$ are also disjoint.
\end{prop}

Fix a metric space $(Y,\rho)$ as in Proposition \ref{l:main-modification} and $U \in \unionjordan(L,\rho)$ which satisfies the LMP with constant $\alpha > 0$ for the rest of the section. We denote by $\rho'$ the metric obtained by applying Lemma \ref{l:homeomorphic2} with the set $U$. 

\begin{figure}
	\centering
	\def\svgwidth{\columnwidth}
	\resizebox{\textwidth}{!}{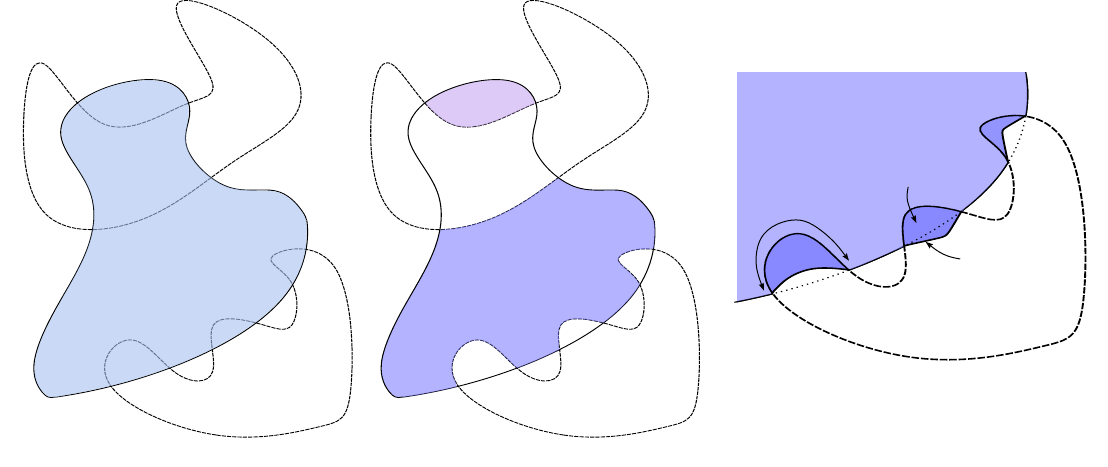}
	\caption{The above picture gives the gist of the argument. One first removes the parts of $H$ which lie inside $U$ -- although these parts of $\partial H$ look nice in this picture (with respect to Euclidean metric), it is possible that they are not even rectifiable with respect to the new metric on each $H_i$. This leaves (in the example above) two connected components $F_1$ and $F_2$ which can certainly fail to be chord-arc. One redefines the boundary of $H$ inside each $H_i,$ ensuring that it is chord-arc with respect to the new metric and meets the boundary of $H_i$ at a ``large angle". This guarantees the parts that we are adding on the inside do not interact badly with the original boundary on the outside. In this example, the domain $G_2$ will be the union of the light and dark purple regions, together with another dark purple region (not pictured) which lies inside $H_j$. }
	\label{fig:illustration}
\end{figure}

We start by constructing a modification of $U'$ assuming there is only a single component $H \in \jordan(L,\rho)$ which satisfies 
\begin{align}
    H_i \setminus H \neq \emptyset \quad \mbox{ for each } i \in I. 
\end{align}
We do this initially without worrying about the chord-arc condition or the LMP (we will call this set $F$). We will deal with the chord-arc conditions later in Lemma \ref{l:cut-domains-2} and the LMP condition later in Lemma \ref{l:cut-domains-4}. Figure \ref{fig:illustration} above gives a flavor of the argument, and is hopefully useful in decoding notation.

\begin{lem}\label{l:cut-domains-1}
	We have
	\begin{align}\label{e:union-F-j}
		F \coloneqq H \setminus \overline{U}  \in \unionjordan(\rho'),
	\end{align}
	i.e., it is the union of disjoint Jordan domain $\{F_j\}_{j \in J}$ satisfying the conditions of Definition \ref{d:jordan-domains}.
\end{lem}

\begin{proof}
	Let
	\begin{align}
		K = \left(\partial H \setminus U \right) \cup \left( \overline{H} \cap \partial U \right)
	\end{align}
	and let $V$ be the unbounded component of $X \setminus K.$ The set $K$ is closed, bounded and satisfies $\calH^1(K) < \infty.$ Thus, Lemma \ref{l:cut-domains-1} follows from Lemma \ref{l:jordan-domain} once we show that
	\begin{align}\label{e:unbounded-comp}
		H \setminus \overline{U} = X \setminus \overline{V}.
	\end{align}

To prove one direction of \eqref{e:unbounded-comp}, let $x \in H \setminus \overline{U}$. It suffices to show that any curve $\gamma$ from $x$ to $\infty$ must intersect $K$. Fix such a $\gamma$, and let us assume that $\gamma$ does not intersect $\partial H \setminus U$ (otherwise there is nothing to show). Since $H$ is a Jordan domain, $\gamma$ must intersect $\partial H.$ Let $t_0$ be the first time such that $\gamma(t_0) \in \partial H$, so that $\gamma(t) \in H$ for all $t \in [0,t_0)$. By assumption, $\gamma(t_0) \in \partial H \cap U$. Since $\gamma(t_0) \in U$ and $x \not \in \overline{U}$, there must exist some $t_1 \in [0,t_0)$ such that $\gamma(t_1) \in \partial U$. This now satisfies $\gamma(t_1) \in H \cap \partial U \subseteq K$, as required.

	For the converse direction, let $z \in X \setminus \overline{V}$. First we see that $z \in H.$ Indeed, if $z \not\in H$, then since $K \subseteq \overline{H}$ and $H$ is a Jordan domain, it is easy to construct a curve connecting $z$ to $\infty$ which avoids $K$. This is a contradiction. Suppose now (towards another contradiction) that $z \in H \cap \overline{U}.$ Let $\mathcal{N}$ be a connected neighborhood of $X \setminus \overline{V} \subseteq H$ containing $z$ and let $i \in I$ such that $\partial H_i \cap \mathcal{N} \neq\emptyset.$ Construct a curve connecting $z$ to $\infty$ by first traveling through $\mathcal{N}$ to reach $H_i,$ then traveling through $H_i$ to reach $X  \setminus \overline{H}$ (recall that $H_i \setminus H \neq\emptyset$), and then traveling to $\infty$ by avoiding $\overline{H}.$ Such a curve connects $z$ to $\infty$ while avoiding $\partial V$ which is a contradiction since $V$ is unbounded and $z \in X \setminus \overline{V}.$
\end{proof}

Now we can construct the chord-arc domains.

\begin{lem}\label{l:cut-domains-2}
	If $\{F_j\}_{j \in J}$ are the sets obtained from Lemma \ref{l:cut-domains-1}, then there exist disjoint domains $\{G_j\}_{j \in J}$ in $\jordan(L',\rho')$ such that
	\begin{align}\label{e:cut-domains-2-1}
		G \coloneqq \bigcup_{j \in J} G_j \in \unionjordan(L',\rho'), \quad \diam_{\rho'}(G) \lesssim_L \diam_\rho(H)
	\end{align}
	and
	\begin{align}\label{e:cut-domains-2-2}
		 F_j = G_j \setminus \overline{U}
	\end{align}
	for each $j \in J.$ Here, $L' = L'(L).$
\end{lem}

\begin{proof}
	Fix some $j \in J$ and let $I'$ be the set of indices $i \in I$ such that $\partial F_j \cap \partial H_i \neq\emptyset.$ For each $i \in I'$, let
	\begin{align}
		V_i = \left( \partial F_j \cap \partial H_i  \right)^o,
	\end{align}
	where the interior is taken with respect to the subspace topology on $\partial H_i.$ Since $V_i$ is open in $\partial H_i$ it can be written as
	\begin{align}
		V_i = \bigcup_{k \in K_i} L_{i,k},
	\end{align}
	where each $L_{i,k}$ is an open interval in $\partial H_i.$ Let $\Omega_{i,k}$ and $T_{i,k}$ be the domain and arc, respectively, obtained by applying Lemma \ref{l:tent-domains} with $H_i$ and $I = \overline{L_{i,k}}.$ Then, let
	\begin{align}
		\Lambda_j \coloneqq \left(\partial F_j \setminus \bigcup_{i \in I'}  V_i \right) \cup  \bigcup_{i \in I'} \bigcup_{k \in K_i} T_{i,k} .
	\end{align}

	\noindent\textbf{Claim 1.} The set $\Lambda_j$ is a chord-arc Jordan curve with constant $L' = L'(L).$ \\[-0.5em]

	It is easy to see that $\Lambda_j$ is a Jordan curve since the $T_{i,k}$ are mutually disjoint curves contain in $\overline{H_i}$ with the same end points a $L_{i,k}$. We now check that $\Lambda_j$ is chord-arc. For this, we fix $x,y \in \Lambda_j$ and check the following three cases (which are sufficient by symmetry). \\

	\noindent\textit{Case 1.} Suppose that
	\[x,y \in \Lambda_j \setminus \bigcup_{i \in I'} H_i \subseteq \partial H.\]
	Since $\partial H$ is chord-arc with constant $L$, there exists a curve $\tau \colon [0,1] \to \partial H$ from $x$ to $y$ such that $\ell_\rho(\tau) \leq L \rho(x,y) = L \rho'(x,y).$ Let
	\begin{align}
		V \coloneqq \tau^{-1}\left( \partial F_j \right).
	\end{align}
	Then, $V$ is closed in $[0,1]$ and we can write
	\begin{align}
		W \coloneqq [0,1] \setminus V \coloneqq  \bigcup_{m \in M} W_m,
	\end{align}
	where $\{W_m\}_{m \in M}$ is a disjoint collection of open intervals in $[0,1]$ with endpoints in $V.$ Let $R_m$ be the arc in $\partial F_j$ with the same end points as $\tau(W_m)$ (this exists since $\partial F_j$ is a Jordan curve). If $m,m' \in M$ are distinct, it is easy to see that $R_m \cap R_{m'} = \emptyset$. Moreover, there exists $i \in I'$ and $k \in K_i$ such that
	\begin{align}
		R_m = L_{i,k} \subseteq \partial H_i.
	\end{align}
	By \eqref{e:length-T_I}, since $L_{i,k},$ shares the same endpoints as $\tau(W_m)$, and since $\rho$ and $\rho'$ agree on the boundary of $H_i,$ we have
	\begin{align}
		\calH^1_{\rho'}(T_{i,k}) \lesssim_L \ell_\rho(\tau|_{W_m}).
	\end{align}

	Define $\gamma \colon [0,1] \to \partial G_j$ from $x$ to $y$ by letting $\gamma|_V = \tau|_V$ and letting $\gamma|_{W_m}$ be a parametrisation of the corresponding tent $T_{i,k}$ which agrees with $\tau$ at the endpoints of $W_m.$ Computing the length of $\gamma,$ we have
	\begin{align}
		\ell_{\rho'}(\gamma) =  \ell_{\rho}(\tau|_V) + \sum_{m \in M} \ell_{\rho'}(\gamma|_{W_m}) \lesssim_L  \ell_{\rho}(\tau|_V) + \sum_{m \in M} \ell_{\rho}(\tau|_{W_m}) = \ell_\rho(\tau).
	\end{align}
	Since $\ell_\rho(\tau) \lesssim_L \rho'(x,y),$ this finishes the proof in Case 1.\\

	\noindent\textit{Case 2.} Suppose that
	\begin{align}
		x \in \Lambda_j \setminus \bigcup_{i \in I} H_i \quad \mbox{ and } \quad  y \in H_m.
	\end{align}
	Let $k \in K_m$ be such that $y \in T_{i,m}$ and let $z \in \partial H_m$ be the end point of $T_{m,k}$ which is closest to $y.$ By \eqref{e:large-angle-main-result} and the definition of $\rho'$, we have
	\begin{align}\label{e:big-angle-1} \rho'(y,z) \lesssim \dist(y,\partial H_m) \leq  \rho'(x,y).
\end{align}
	Since $T_{m,k}$ is chord-arc with constant comparable to $L$, there exists a sub-arc $R_1$ of $T_{m,k}$ with $\ell_{\rho'}(y,z) \lesssim_L \rho'(y,z).$
	By Case 1, there exists an arc $R_2$ in $\Lambda_j$ from $x$ to $z$ with $\ell_{\rho'}(R_2) \lesssim_L \rho'(x,z).$  It follows that $R  \coloneqq R_1 \cup R_2$ is an arc in $\Lambda_j$ with
	\begin{align}
		\ell_{\rho'}(R) \lesssim_L \rho'(y,z) + \rho'(x,z) \lesssim \rho'(x,y),
	\end{align}
	where the final inequality follows from the triangle inequality a \eqref{e:big-angle-1}. This completes the proof of Case 2. \\

	\noindent\textit{Case 3.} Suppose that
	\begin{align}
		x \in H_i \quad \mbox{ and } \quad y \in H_m.
	\end{align}
	If $x \in H_i$ and $y \in H_m$ for some $i \neq m$ then the proof is very similar to Case 2 and we shall omit the details. We will suppose instead that $x,y \in H_i$. Furthermore, we will suppose that $x \in T_{i,k}$ and $y \in T_{i,k'}$ for some $k \neq k'$ since the other case is easy using that each $T_{i,k}$ is chord-arc. By \eqref{e:path-metric}, there exist points $z(x) \in \partial L_{i,k}$ and $z(y) \in \partial L_{i,k'}$ such that
	\begin{align}
		\rho'(x,z(x)) + \rho'(y,z(y)) \lesssim_L \rho'(x,y).
	\end{align}
	Let $R_1$ be the arc in $T_{i,k}$ connecting $x$ to $z(x)$, $R_2$ be the arc in $\Lambda_j$ connecting $z(x)$ to $z(y)$ guaranteed by Case 1, and let $R_3$ be the arc in $T_{i,k'}$ connecting $z(y)$ to $y.$ Defining $R \coloneq R_1 \cup R_2 \cup R_3,$ it follows that $R$ is an arc in $\Lambda_j$ with endpoints $x$ and $y$ such that
	\begin{align}
		\ell_{\rho'}(R) &\lesssim_L \rho'(x,z(x)) + \rho'(z(x),z(y)) + \rho'(z(y),y) \\
		&\lesssim \rho'(x,z(x)) +  \rho'(x,y) +  \rho'(y,z(y)) \lesssim_L  \rho'(x,y),
	\end{align}
	and we are done with the proof of Claim 1. \\

	For each $j \in J$, let $G_j$ be the Jordan domain whose boundary is $\Lambda_j.$ \\

	\noindent\textbf{Claim 2.} The domains $\{G_j\}$ are mutually disjoint and $\diam_{\rho'}(G_j) \lesssim_L \diam_\rho(F_j)$ for each $j \in J.$ \\

	By Lemma \ref{l:cut-domains-1}, the domains $\{F_j\}_{j \in J}$ are mutually disjoint. Thus, $G_j \cap G_{j'} \neq\emptyset$ if and only if they share a common point in some $H_i.$ By definition, $G_j \cap H_i$ is the union of domains $\{\Omega_{I}\}_{I \in \calI(j)}$, for some collection of intervals $\calI(j)$ in $\partial H_i$, with $\Omega_I$ as in Lemma \ref{l:tent-domains}. Similarly, $G_{j'} \cap H_i$ is the union of domains $\{\Omega_{I}\}_{I \in \calI(j')}$. The interiors of any two intervals $I \in \calI(j)$ and $I' \in \calI(j')$ have non-empty intersection, otherwise $F_j \cap F_{j'} \neq\emptyset.$ Lemma \ref{l:tent-domains} then implies that $\Omega_I \cap \Omega_{I'} = \emptyset.$ Thus, $G_j$ and and $G_{j'}$ have non-empty intersection in $H_i$, and this finishes the proof of the first part of Claim 2.

	For the second part of Claim 2, if $I$ is an interval in $\partial H_i$ such that $T_I \subseteq \Lambda_j$, since every ball $B$ in $(H,\rho')$ is contractible in $AB$ for some $A = A(L)$ (see Lemma \ref{l:homeomorphic2}) and $\diam_{\rho'}(\partial \Omega_I) \lesssim \diam_\rho(I),$ we have
	\begin{align}
		\diam_{\rho'}(\Omega_I) \lesssim_L \diam_\rho(I) \lesssim \diam_\rho(F_j).
	\end{align}
	Since $\overline{\Omega_I} \cap \overline{F_j} \neq\emptyset$ for any such domain, the estimate follows. \\

	The first part of \eqref{e:cut-domains-2-1} follows from Claim 1 and the first part of Claim 2. The second part of \eqref{e:cut-domains-2-1} follows from the second part of Claim 2 and the fact that each the closure of each $G_j$ has non-empty intersection with the closure of $H$ in the complement of $\overline{U}.$ Equation \eqref{e:cut-domains-2-2} follows from the definition of the $\Lambda_j$.
	\end{proof}

We now check the lower regularity condition for corkscrew balls. \\

\begin{lem}\label{l:cut-domains-4}
	Let $G$ be the modification of $H$ obtained from Lemma \ref{l:cut-domains-2}.
	If $H$ satisfies the LMP with constant $\alpha$ (with respect to $\rho$), then $G$ satisfies LMP with constant $\beta = \beta(\alpha,L,Q)$ (with respect to $\rho'$). 
\end{lem}

\begin{proof}
	Fix $j \in J$ and let $B = B_{\rho'}(x,r)$ be a ball such that $B \subseteq G_j.$ Suppose first that there exists $i \in I'$ and $k \in K_i$ such that $\dist_{\rho'}(x,L_{i,k}) \leq r/2.$ Since $B \subseteq G_j$ we know that $\dist_{\rho'}(x,\partial G_j) \geq r$, which, since
	\begin{align}
		r \leq {\dist}_{\rho'}(x,\partial G_j) \leq {\dist}_{\rho'}(x,L_{i,k}) + {\diam}_{\rho'}(L_{i,k}),
	\end{align}
	implies $\diam_{\rho'}(\partial \Omega_{i,k}) \geq r/2$ (recall that $\Omega_{i,k}$ is a domain as in Lemma \ref{l:tent-domains} for the interval $L_{i,k}$). Since $\Omega_{i,k}$ is $L$-chord-arc, Lemma \ref{l:find-corkscrew} implies the existence of $z \in \Omega_{i,k}$ such that $B(z,cr) \subseteq \Omega_{i,k} \cap B \subseteq H_i \cap B$ for some $c = c(L,Q).$ Since $H_i$ is lower regular with regularity constant depending only on $L$, this gives $\calH^2_{\rho'}(B) \gtrsim_{L,Q} r^2.$ Suppose instead that $\dist_{\rho'}(x,L_{i,k}) > r/2$ for each $i \in I'$ and $k \in K_i.$ It follows that $(1/2)B \subseteq F_j \subseteq H$ (with $F_j$ as in Lemma \ref{l:cut-domains-1}) and we have $\calH^2_{\rho'}(B) \gtrsim_\alpha r^2$ using the fact that $\rho' = \rho$ on $F_j$ and the fact that $H$ satisfies the LMP property (with constant $\alpha$) with respect to $\rho.$
\end{proof}

To deal with the more general case where $U'$ is not just a single component, it will be important to know that whenever we have two domains chord-arc domains (with respect to the old metric) which are disjoint, the newly constructed domains will also be disjoint. This is shown below.

\begin{lem}\label{l:cut-domains-3}
	Suppose $H_1,H_2 \in \jordan(L,\rho)$ are disjoint. Let $U_1 \in  \unionjordan(L,\rho)$ be the subset of $U$ obtained by removing each connected component of $U$ contained in $H_1$ so that 
    \begin{align}
        H_i \setminus H_1 \neq \emptyset 
    \end{align}
    for each connected component $H_i$ of $U_1$. Define $U_2$ similarly. Let $G_1,G_2 \in \unionjordan(L',\rho')$ are the domains produced by applying Lemma \ref{l:cut-domains-2} with $H_1,U_1$ and $H_2,U_2$, respectively, then $G_1$ and $G_2$ are also disjoint.
\end{lem}

\begin{proof}
	Let $\{F_{1,j}\}_{j \in J_1}$ and $\{F_{2,j}\}_{j \in J_2}$ be the sets obtained by applying Lemma \ref{l:cut-domains-1} with $H_1,U_1$ and $H_2,U_2$, respectively, and let $j \in J_1$ and $k \in J_2.$ Since $H_1$ and $H_2$ are disjoint, it follows from \eqref{e:union-F-j} that $F_{1,j}$ and $F_{2,k}$ are also disjoint. Thus, $G_{1,j} \cap G_{2,k} \neq\emptyset$ only if the intersection occurs in $U.$ Our construction (the structure of the tents) prevents this.
\end{proof}

\begin{proof}[Proof of Proposition \ref{l:main-modification}]
	Write
	\[U' = \bigcup_{i \in I} H_i',\]
	where $H_i' \in \jordan(L,\rho).$ Let $U_i \in \unionjordan(L,\rho)$ be the subset of $U$ obtained by removing each connected component of $U$ contained in $H_i'.$ Applying Lemma \ref{l:cut-domains-2} and Lemma \ref{l:cut-domains-4} with the sets $H_i'$ and $U_i$, we obtain a modification $\tilde{H}_i \in \unionjordan(L',\rho')$ of $H_i'$ which satisfies the LMP with some constant $\beta >0$, $\diam_{\rho'}(\tilde{H}_i) \lesssim \diam_\rho(H_i')$ and $\tilde{H}_i \setminus \overline{U_i} = H_i' \setminus \overline{U_i}$ Since $U_i \subseteq U,$ this last fact implies $\tilde{H}_i \setminus \overline{U} = H_i' \setminus \overline{U}.$ Moreover, we have the dependencies $L' =L'(L)$ and $\beta = \beta(\alpha,L,Q).$ By Lemma \ref{l:cut-domains-3}, the collection of new domains $\{\tilde{H}_i\}$ are mutually disjoint. It is then easy to see that
	\begin{align}
		G' \coloneqq \bigcup_{i \in I} \tilde{H}_i
	\end{align}
	satisfies the conclusion of Proposition \ref{l:main-modification}.
\end{proof}

\subsection{Properties of the modification}
Fix a metric space $(Y,\rho)$ which is homeomorphic to $\R^2$, $Q$-quasiconvex and upper Ahlfors 2-regular. Let $U_1,U_2 \in \unionjordan(L,\rho)$ satisfy the LMP with constant $\alpha > 0$, let $\rho'$ be the metric obtained by pplying Lemma \ref{l:homeomorphic2} with the set $U_2$ and let $G_1$ be the modification of $U_1$ obtained from Lemma \ref{l:cut-domains-2}. 

We show now that the modification procedure preserves certain desirable properties of the domain $U_2$. The first property (Lemma \ref{l:upper-regular}) says that a sort of upper regularity condition of the boundary is preserved. This condition ask that the boundary is upper regular with respect to certain Jordan domains associated to each ball, rather than just the balls themselves (see \eqref{e:sort-of-regularity}). Before stating the result, we observe the following.

\begin{lem}\label{l:G-locally-UR}
	The set $G_1$ is upper Ahlfors 1-regular in each connected component of $U_2,$ with regularity constant depending only on $L$.
\end{lem}

\begin{proof}
	Fix a connected component $H_i$ of $U_2.$ It is easy to check that $G_1 \cap H_i$ is bi-Lipschitz equivalent to a subset of $\partial H_i$. The result follows since $\partial H_i$ is chord-arc, hence, upper regular.
\end{proof}

\begin{lem}\label{l:upper-regular}
	Suppose that
	\begin{align}\label{e:sort-of-regularity-assumption}
		\calH^1_\rho(\partial U_i \cap \metricreg_B) \leq C_1 r_B
	\end{align}
    for each $i \in \{1,2\}$ and each ball $B$ in $(Y,\rho),$ with $H_B$ as in Lemma \ref{l:circle-boundary-H}. Then 
	\begin{align}\label{e:sort-of-regularity}
		\calH^1_{\rho'}(\partial G_1 \cap \metricreg_{B'}) \lesssim_{C_1,L,Q} r_{B'}
	\end{align}
	for each ball $B'$ in $(Y,\rho').$
\end{lem}

\begin{proof}
	Let $B' = B_{\rho'}(y,s)$ be a ball in $(Y,\rho')$. If $\metricreg_{B'}$ is contained in $U_2$, the upper regularity of $G_1$ in each connected component of $U_2$ (Lemma \ref{l:G-locally-UR}) implies \eqref{e:sort-of-regularity}. Thus, we may suppose $\metricreg_{B'} \setminus U_2 \neq\emptyset.$ At the cost of multiplying $s$ by some fixed constant, we may also suppose that $y \in Y \setminus U_2$.

	Recall from Lemma \ref{l:homeomorphic2} that $(Y,\rho')$ is $Q'$-quasiconvex for some $Q' = Q'(L,Q).$ Lemma \ref{l:circle-boundary-H} then implies that $\partial \metricreg_{B'} \subseteq C_2B'$ for some $C_2 = C_2(L,Q).$ Consider the ball $B = B_{\rho}(y,C_3s)$ for some $C_3 > C_2$ to be chosen sufficiently large. Since $\rho'$ agrees with $\rho$ on the complement of $U_2,$ this ball satisfies
	\begin{align}\label{e:contains-lambda}
		B \supseteq B_\rho(y,C_2s) \supseteq C_2B' \setminus U_2 \supseteq \partial \metricreg_{B'} \setminus U_2.
	\end{align}
	We prove two more important claims. \\

	\noindent\textbf{Claim 1:} We have
	\begin{align}
		\partial U_2 \cap \metricreg_{B'} \subseteq \partial U_2 \cap \metricreg_{B}.
	\end{align}
	Indeed, suppose towards a contradiction that there exists $w \in \partial U_2 \cap (\metricreg_{B'} \setminus  \metricreg_{B}).$ Since $w$ is in the complement of $\metricreg_{B}$, there exists a curve $\gamma$ connecting $w$ to $\infty$ which avoids $\partial \metricreg_{B}.$ Since $w \in \metricreg_{B'},$ $\gamma$ must intersect $\partial \metricreg_{B'}$ and any such intersection must occur in $U_2$ by \eqref{e:contains-lambda} and the fact that $B \subseteq \metricreg_{B}$. Let
	\begin{align}
		t_0 &\coloneqq \sup\{ t \in [0,1] \colon \gamma(t) \in \partial U_2 \cap \overline{\metricreg_{B'}}\}; \\
			t_1 &\coloneqq \inf\{ t \in [0,1] \colon t > t_0 \mbox{ and } \gamma(t) \in \partial U_2 \setminus \metricreg_{B'}\}.
	\end{align}
	Clearly, $\gamma(t_0) \in \partial U_2 \cap \overline{\metricreg_{B'}}$. In fact, it must be that $\gamma(t_0) \in \partial U_2 \cap \metricreg_{B'}$ since otherwise $\gamma$ intersects $\partial \metricreg_{B}$ by \eqref{e:contains-lambda}. Furthermore, $\gamma(t_0),\gamma(t_1) \in \partial V$ for some $L$-chord-arc domain $V$ which comprises the definition of $U_2$ (as a union of Jordan domains). Split $\partial V$ into two arcs $S,T$ with common endpoints $w_1,w_2 \in \partial \metricreg_{B'} \cap \partial V$ such that \begin{align}\label{e:S-T}
	\gamma(t_0) \in S \quad \mbox{ and } \quad \gamma(t_1) \in T.    
	\end{align}
    (this is possible otherwise $\gamma$ would not intersect $\partial \metricreg_{B'}$ in $V$ and we would have $\gamma(t_1) \in \partial U_2 \cap \overline{\metricreg_{B'}}$). Since $\partial H_{B'} \cap \partial V \subseteq \partial H_{B'} \setminus U_2$, it follows from \eqref{e:contains-lambda} that 
    \begin{align}\label{e:w-1-2}
        w_1,w_2 \in B_\rho(y,C_2s).
    \end{align}
    Since $\partial V$ is $L$-chord-arc, we have
	\begin{align}\label{e:length-S-T}
		\ell_\rho(S) \lesssim_L \rho(w_1,w_2) \mbox{ or } \ell_\rho(T) \lesssim_L \rho(w_1,w_2).
	\end{align}
	It follows from easily from \eqref{e:S-T}, \eqref{e:w-1-2} and \eqref{e:length-S-T} that $\gamma(t_0) \in B$ or $\gamma(t_1) \in B$ so long as $C_3 = C_3(C_2,L)$ is sufficiently large. In either case, since $B \subseteq \metricreg_{B},$ it follows that $\gamma(t) \in \partial \metricreg_{B}$ for some $t \geq t_0,$ which is a contradiction. \\

	\noindent\textbf{Claim 2:} We have
	\begin{align}
		(\partial U_1 \setminus \overline{U_2}) \cap \metricreg_{B'}  \subseteq (\partial U_1 \setminus \overline{U_2}) \cap \metricreg_{B}.
	\end{align}
	Indeed, suppose towards a contradiction that there exists $w \in (\partial U_1 \setminus \overline{U_2}) \cap (\metricreg_{B'} \setminus \metricreg_{B}).$ Since $w$ is in the complement of $\metricreg_{B}$, there exists a curve $\gamma$ connecting $w$ to $\infty$ which avoids $\partial \metricreg_{B}.$ Since $w \in \metricreg_{B'},$ $\gamma$ must intersect $\partial \metricreg_{B'}$ and (as in Claim 1) any such intersection must occur in $U_2.$ By considering the first time when $\gamma$ intersects $\partial H_{B'}$ (which actually occurs in $\partial H_{B'} \cap U_2$), it is easy to see that $\gamma$ must intersect $\partial U_2 \cap \metricreg_{B'}$ at some earlier time ($w \in H_{B'} \setminus \overline{U_2}$). By Claim 1, it follows that $\gamma$ intersects $\partial U_2 \cap \metricreg_{B}$. Since $\gamma$ connected to $\infty$, we must have that $\gamma$ intersects $\partial \metricreg_{B}$. This is a contradiction.\\

	Claim 1 and \eqref{e:sort-of-regularity-assumption} imply
	\begin{align}\label{e:B-U2_UR}
		\calH^1_{\rho'}(\partial U_2 \cap \metricreg_{B'}) \leq \calH^1_\rho(\partial U_2 \cap \metricreg_{B}) \lesssim_{C_1} r.
	\end{align}
	Claim 2, \eqref{e:sort-of-regularity-assumption} and \eqref{e:B-U2_UR} imply
	\begin{align}\label{e:sort-of-regularity-U_1}
		\calH^1_{\rho'} \left(  \left( \partial U_1 \setminus U_2\right) \cap \metricreg_{B'}  \right) &\leq \calH_\rho^1\left(  \left( \partial U_1 \setminus \overline{U_2} \right) \cap \metricreg_{B}\right) + \calH^1_{\rho'}\left( \partial U_2 \cap \metricreg_{B'} \right) \\
		&\lesssim_{C_1} r.
	\end{align}
	Recalling that $G_1$ agrees with $U_1$ outside of $U_2,$ the proof of \eqref{e:sort-of-regularity} will be complete once we prove the Claim 3 below. \\

	\noindent\textbf{Claim 3:} We have
	\begin{align}
		\calH^1_{\rho'}(\partial G_1 \cap U_2 \cap \metricreg_{B'}) \lesssim_{C_1,L,Q} r.
	\end{align}

	In the proof that follows, we will only need to make use of properties of $G_1$ and $\metricreg_{B'}$ that are invariant (up to constants) under bi-Lipschitz homeomorphisms of the $(Y,\rho')$. By Lemma \ref{l:circle-boundary-H}, there exists a bi-Lipschitz homeomorphism of $(Y,\rho')$ onto to some geodesic space such that image of $\partial \metricreg_{B'}$ is contained in the boundary of some ball in that space with comparable radius. Since Claim 3 is invariant under such homeomorphisms, we can assume without loss of generality that $(Y,\rho')$ is geodesic and $\partial \metricreg_{B'} \subseteq \partial {B'}.$

	Let $\{W_{i}\}_{i \in I}$ be the connected components of $U_2$ and $\{K_{i,j}\}_{j \in J_i}$ be the connected components of $W_{i} \cap \metricreg_{B'}.$ By Lemma \ref{l:G-locally-UR}, $\partial G_1$ is upper Ahlfors 1-regular in each $W_{i}$ with regularity constant depending only on $L$. This implies
	\begin{align}\label{e:key-estimate}
		\hspace{2em} \calH^1_{\rho'}(\partial G_1 \cap U_2 \cap \metricreg_{B'}) &\leq  \sum_{i \in I} \sum_{j \in J_i} \calH^1_{\rho'}(\partial G_1 \cap K_{i,j} ) \lesssim_L \sum_{i \in I } \sum_{j \in J_i} \diam(K_{i,j}).
	\end{align}
	\begin{figure}
		\centering
		\def\svgwidth{\columnwidth}
		\resizebox{\textwidth}{!}{
\begingroup%
  \makeatletter%
  \providecommand\color[2][]{%
    \errmessage{(Inkscape) Color is used for the text in Inkscape, but the package 'color.sty' is not loaded}%
    \renewcommand\color[2][]{}%
  }%
  \providecommand\transparent[1]{%
    \errmessage{(Inkscape) Transparency is used (non-zero) for the text in Inkscape, but the package 'transparent.sty' is not loaded}%
    \renewcommand\transparent[1]{}%
  }%
  \providecommand\rotatebox[2]{#2}%
  \newcommand*\fsize{\dimexpr\f@size pt\relax}%
  \newcommand*\lineheight[1]{\fontsize{\fsize}{#1\fsize}\selectfont}%
  \ifx\svgwidth\undefined%
    \setlength{\unitlength}{310.36606195bp}%
    \ifx\svgscale\undefined%
      \relax%
    \else%
      \setlength{\unitlength}{\unitlength * \real{\svgscale}}%
    \fi%
  \else%
    \setlength{\unitlength}{\svgwidth}%
  \fi%
  \global\let\svgwidth\undefined%
  \global\let\svgscale\undefined%
  \makeatother%
  \begin{picture}(1,0.56985897)%
    \lineheight{1}%
    \setlength\tabcolsep{0pt}%
    \put(0,0){\includegraphics[width=\unitlength,page=1]{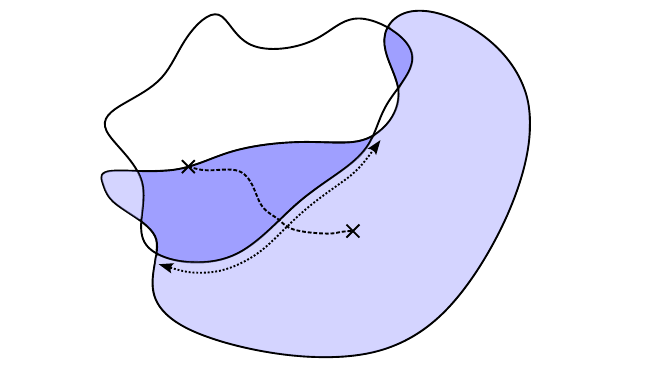}}%
    \put(0.52639104,0.25478307){\color[rgb]{0,0,0}\makebox(0,0)[lt]{\lineheight{1.25}\smash{\begin{tabular}[t]{l}$R$\end{tabular}}}}%
    \put(0.4083784,0.30341414){\color[rgb]{0,0,0}\makebox(0,0)[lt]{\lineheight{1.25}\smash{\begin{tabular}[t]{l}$K_{i,j}$\end{tabular}}}}%
    \put(0.36446554,0.24966119){\color[rgb]{0,0,0}\makebox(0,0)[lt]{\lineheight{1.25}\smash{\begin{tabular}[t]{l}$\tau$\end{tabular}}}}%
    \put(0.25867713,0.31632201){\color[rgb]{0,0,0}\makebox(0,0)[lt]{\lineheight{1.25}\smash{\begin{tabular}[t]{l}$z$\end{tabular}}}}%
    \put(0.21156233,0.47817433){\color[rgb]{0,0,0}\makebox(0,0)[lt]{\lineheight{1.25}\smash{\begin{tabular}[t]{l}$W_i$\end{tabular}}}}%
    \put(0.77394696,0.50917634){\color[rgb]{0,0,0}\makebox(0,0)[lt]{\lineheight{1.25}\smash{\begin{tabular}[t]{l}$H_{B'}$\end{tabular}}}}%
    \put(0.54504003,0.1766107){\color[rgb]{0,0,0}\makebox(0,0)[lt]{\lineheight{1.25}\smash{\begin{tabular}[t]{l}$x_{B'}$\end{tabular}}}}%
  \end{picture}%
\endgroup%
}
		\caption{Figure for proof of equation \eqref{e:lower-reg-V}}
		\label{fig:illustratio-3}
	\end{figure}

	We will show that
	\begin{align}\label{e:lower-reg-V}
		\diam(K_{i,j}) \lesssim_L \calH^1_{\rho'}(\partial K_{i,j} \cap \metricreg_{B'})
	\end{align}
	for each $i \in I$ and $j \in J_i.$ Since \{$\partial K_{i,j} \cap H_B\}$ are disjoint subsets of $\partial U_2 \cap H_{B'}$, Claim 3 follows immediately from \eqref{e:B-U2_UR}, \eqref{e:key-estimate} and \eqref{e:lower-reg-V}. To see \eqref{e:lower-reg-V}, we proceed as follows (see Figure \ref{fig:illustratio-3}). Fix some $i \in I$ and $j \in J_i.$ By the definition of $\rho'$ on each $W_i$, we have
	\begin{align}
		\diam(K_{i,j}) \lesssim \diam(\partial K_{i,j}).
	\end{align}
	Let $F$ be the connected component of $\metricreg_{B'} \setminus \partial W_i$ which contains $x_{B'}$ and let $R \subseteq \partial K_{i,j} \cap \metricreg_{B'}$ be the arc through which every curve in $\metricreg_{B'}$ starting in $F$ and ending in $K_{i,j}$ must pass through. If $z \in \partial K_{i,j}$ then
	\begin{align}\label{e:dist-length}
		\dist(z,R) \lesssim \calH^1_{\rho'}(\partial K_{i,j} \cap \metricreg_{B'}).
	\end{align}
	Indeed, suppose to begin with that $z \in \partial K_{i,j} \cap \partial \metricreg_{B'} \subseteq \partial {B'}.$ Let $\tau$ be a geodesic from $x_{B'}$ to $z$ and let $z' \in \tau \cap R.$ Since the endpoints of $R$ lie in $\partial {B'},$ it must be at $\rho'(z',x_{B'}) \geq r_{B'} - \calH^1_{\rho'}(R).$ Thus, if $\dist(z,R) \geq 2\calH^1_{\rho'}(R)$, then
	\begin{align}
		\rho'(z,x_{B'}) = \rho'(z,z') + \rho'(z',x_{B'}) \geq \dist(z,R) + r_{B'} - C\calH^1_{\rho'}(R) > r_{B'},
	\end{align}
	which is a contradiction since $z \in \partial B.$ Hence, we must have $\dist(z,R) < 2\calH^1_{\rho'}(R)$. The inequality \eqref{e:dist-length} now follows from the fact that $R \subseteq \partial K_{i,j} \cap \metricreg_{B'}.$ Suppose instead $z \in \partial K_{i,j} \cap \metricreg_{B'}$ and let $R' \subseteq \partial K_{i,j} \cap \metricreg_{B'}$ be the arc which contains $z.$ Then, by the triangle inequality, the fact that the endpoints of $R'$ lie in $\partial K_{i,j} \cap \partial H_B$ and the first case, we have
	\begin{align}
		\dist(z,R) &\leq \dist(z,\partial K_{i,j} \cap \partial\metricreg_{B'}) + \sup_{w \in \partial K_{i,j} \cap \partial \metricreg_{B'}} \dist(w,R)\\
		&\lesssim \calH^1_{\rho'}(R') + \calH^1(\partial K_{i,j} \cap \metricreg_{B'}) \lesssim \calH^1_{\rho'}(\partial K_{i,j} \cap \metricreg_{B'}).
	\end{align}
    
	It now follows from \eqref{e:dist-length} and the fact that $\diam(R) \leq \calH^1_{\rho'}(R)$ that 
	\begin{align}
		\diam(\partial K_{i,j}) \lesssim \calH^1_{\rho'}(\partial K_{i,j} \cap \metricreg_{B'}) + \calH^1_{\rho'}(R) \lesssim \calH^1_{\rho'}(\partial K_{i,j} \cap \metricreg_{B'}),
	\end{align}
	which finishes the proof of Claim 3.
\end{proof}

The next property says that we preserve good diameter estimates for any Jordan domain which is a subset of the modified domain.

\begin{lem}\label{l:controlled-diam}
	 Suppose that
	\begin{align}\label{e:assump-diam}
		{\diam}_{\rho}(H_\Gamma) \leq C {\diam}_\rho(\Gamma)
	\end{align}
	for each Jordan curve $\Gamma \subseteq \overline{U}_1$, then also
	\begin{align}
			{\diam}_{\rho'}(H_\Gamma) \leq C'{\diam}_{\rho'}(\Gamma)
	\end{align}
	for each Jordan curve $\Gamma \subseteq \overline{G_1},$ where $C'$ depends only on $C$ and $L$.
\end{lem}

\begin{proof}
	Let $\Gamma \subseteq \overline{G_1}$ be a Jordan curve, and let $G_{1,i}$ be the connected component of $G_1$ such that $\Gamma \subseteq \overline{G_{1,i}}.$ Recalling the construction of the set $G_1$ from Lemma \ref{l:cut-domains-2}, we can write
	\begin{align}
		\overline{G_{1,i}} = \overline{F_{1,i}} \cup \bigcup_{j \in J} \overline{\Omega_j},
	\end{align}
	where $F_{1,i}$ is Jordan domain which is disjoint from $U_2$, and each $\Omega_j$ is a Jordan domain completely contained in a component of $U_2$. Since the boundary of each component of $U_2$ is chord-arc with respect to $\rho'$, we can write
	\begin{align}
		H_\Gamma = \bigcup_{k \in K} P_k
	\end{align}
	where each $P_k$ is a Jordan domain with $\diam_{\rho'}(\partial P_k) \lesssim_L \diam_{\rho'}(\Gamma)$ such that $P_k\subseteq \overline{F_{1,i}}$ or $P_k \subseteq \overline{\Omega_j}$ for some $j \in J.$ Using \eqref{e:assump-diam} in the case that $P_k \subseteq \overline{F_{1,i}}$ and the structure of $\rho'$ on $\Omega_j$ (which is contained in a single component of $U_2$) in the case that $P_k \subseteq \overline{\Omega_j},$ we have
	\begin{align}
		{\diam}_{\rho'}(P_k) \lesssim {\diam}_{\rho'}(\Gamma).
	\end{align}
	Moreover, since the boundary of each $P_k$ must intersect $\Gamma \cap \overline{F_{1,i}}$, it follows that
	\begin{align}
		{\diam}_{\rho'}(H_\Gamma) \lesssim {\diam}_{\rho'}(\Gamma),
	\end{align}
	as required.
\end{proof}

Finally, we show that a certain local connectedness of the boundaries in any Jordan domain is preserved.

\begin{lem}\label{l:stays-path-connected}
	Suppose $\{U_i\}_{i=3}^N$ is collection of sets in $\unionjordan(L,\rho)$ satisfying the LMP with constant $\alpha > 0.$ Suppose $\Gamma \subseteq Y$ is a Jordan curve and that, for each
	\begin{align}
		x \in \bigcup_{i=3}^N \partial U_i \cap H_{\Gamma} ,
	\end{align}
	there is a curve
	\begin{align}
		\gamma \coloneqq \gamma_x \colon [0,1] \to \Gamma \cup \left( \bigcup_{i=3}^N \partial U_i \cap H_{\Gamma} \right)
	\end{align}
	connecting $x$ to $\Gamma.$ If $\{G_i\}_{i=3}^N$ are the modifications of $\{U_i\}_{i=3}^N$ obtained from Lemma \ref{l:main-modification}, the above property holds with $\{G_i\}$ in place of $\{U_i\}.$
\end{lem}

\begin{proof}
	Fix some $x \in \partial G_i \cap H_\Gamma$, where $i \in \{3,\dots,N\}.$ If $x$ is contained in some $T_I$ (as in Lemma \ref{l:tent-domains}) with an endpoint in the complement of $H_\Gamma$, we let $\gamma$ be any curve in $T_I$ connecting $x$ to $\partial H_\Gamma.$ Suppose otherwise, and assume without loss of generality that $x \in \partial U_i \cap H_\Gamma$. Let
	\begin{align}
		\tilde{\gamma} \coloneqq \tilde{\gamma}_x \colon  [0,1] \to \Gamma \cup \left( \bigcup_{i=0}^N \partial U_i \cap H_{\Gamma} \right)
	\end{align}
	be the curve connecting $x$ to $\partial H_\Gamma$ guaranteed by assumption. Assume without loss of generality that $\tilde{\gamma}(t) \in H_\Gamma$ for each $t \in [0,1).$

	By Proposition \ref{l:main-modification}, it can only happen that $\tilde{\gamma}(t) \not\in \bigcup_{i=1}^N \partial G_i$ if $\tilde{\gamma}(t) \in U_2.$ We modify $\tilde{\gamma}$ as follows. Let
	\begin{align}
		V = \tilde{\gamma}^{-1}\left(U_2 \right)
	\end{align}
	and write $V$ as a union of interval $\{(a_j,b_j)\}_{j \in J}$ with endpoints $\tilde{\gamma}(a_j),\tilde{\gamma}(b_j) \in \partial U_2^{k(j)}$ for Jordan domain $U_2^{k(j)}$ in the union which makes up $U_2.$ For each $j \in J$, let $\gamma_j \colon [a_j,b_j] \to \partial U_2^{k(j)}$ be any curve with $\gamma_j(a_j) = \tilde{\gamma}(a_j)$ and $\gamma_j(b_j) = \tilde{\gamma}(b_j)$. Then, $\gamma$ defined by
	\begin{align}
		\gamma(t) \coloneqq
		\begin{cases}
			\gamma_j(t) & \mbox{ if } t \in [a_j,b_j]; \\
			\tilde{\gamma}(t) & \mbox{ otherwise, }
		\end{cases}
	\end{align}
	satisfies the conclusion of Lemma \ref{l:stays-path-connected}.
\end{proof}

\section{\texorpdfstring{$\WLLC$ implies $\UR$}{WLCC implies UR}}\label{s:proof-of-main-prop}

	In this section we prove Theorem \ref{theorem-WLLC}.
	After passing to a dyadic version it is equivalent to the following.

	\begin{prop}\label{p:WLLC-UR}
	Suppose $(X,d)$ is an Ahlfors $2$-regular geodesic metric space which is homeomorphic to $\R^2$. If $X$ satisfies the $\WLLC$ then $X$ is $\UR.$
	\end{prop}

	By Theorem \ref{T:old-paper}, it suffices to show that any $X$ as in the statement of Proposition \ref{p:WLLC-UR} admits a corona decomposition by uniformly rectifiable metric spaces. We will show that such an $X$ admits a corona decomposition by Ahlfors 2-regular LLC topological planes. These spaces are uniformly rectifiable by a corollary of a result of G. C. David, see Corollary \ref{c:gcd}.

	\begin{prop}\label{p:LLC-UR-2}
		Let $\eta >0$. Let $(X,d)$ be an Ahlfors 2-regular geodesic metric space which is homeomorphic to $\R^2$ and satisfies the WLLC with constant $M \geq 3$ and $\cubes$ be a system of Christ-David cubes on $X$. There exists a coronization $(\mathcal{G},\calB,\calF)$ of $\cubes$ such that, for each $S \in \calF,$ there is a metric $d_S$ on $X$ such that $(X,d_S)$ is an Ahlfors 2-regular LLC topological plane and
		\begin{align}
			| d_S(x,y) - d(x,y) | \leq \eta \ell(Q)
		\end{align}
		for each $Q \in S$ and $x,y \in 3B_Q$.
        The LLC constants depend on the Ahlfors regularity constant of $(X,d)$ and $M$ of definition \ref{d:WLLC}.
	\end{prop}

	We begin the proof of Proposition \ref{p:LLC-UR-2} in earnest.
	Fix $\eta >0$ and let $(X,d)$, $M \geq 3$ and $\cubes$ be as in the statement.
	Furthermore, let $\Cregularity \geq 1$ denote the regularity constant of $X$. 

Let $\Cneighbours > 1$ to be chosen sufficiently large and $\kappa \in \cuberatio^\Z$ to be chosen sufficiently small. Initially, we require that
\begin{align}\label{e:kappa-control-1}
	2M \leq \kappa^{-1}.
\end{align}
For $Q \in \cubes,$ let $\mathcal{N}(Q)$ be the set of $R \in \cubes$ such that
\begin{align}\label{e:neighbours}\dist(Q,R) \leq \Cneighbours \ell(Q) \quad \mbox{ and } \quad \kappa\ell(Q) \leq \ell(R) \leq \kappa^{-1} \ell(Q).
\end{align}
By \cite[Lemma I.3.27]{david1993analysis} there exists a coronization $(\mathcal{G},\calB,\calF)$ of $\calD$ such that, for each $S \in \calF$ and $Q \in S$, we have
\begin{align}\label{e:former-lgood-nbr}
		R \in \goodLLC(M) \mbox{ for every } R \in \mathcal{N}(Q).
	\end{align}

We fix a stopping-time region $S \in \calF$ for the remainder of the section. Our goal is to construct a metric $d_S$ on $X$ satisfying the conclusions of Proposition \ref{p:LLC-UR-2}.

\subsection{\texorpdfstring{The $d^N$ metric}{The metric dN}}
We begin by constructing a sequence of metrics $\{d^i\}_{i=1}^N$ on $X$. This will be done by iteratively applying Lemma \ref{l:homeomorphic2} and Proposition \ref{l:main-modification}. First, we need a finitely many families of disjoint chord-arc regions in $(X,d)$ which will form the base of our iteration procedure.

\begin{notation}
\label{preceeding-6.4}
Let $\Ctopball , \Cseparation >1$ and $\tau > 0$. Let $\calM$ be the collection of cubes constructed in Section \ref{s:smooth} with respect to these parameters $``(C_0,\tau)" = (\Ctopball,\tau)$. Assume from here on that
\begin{align}\label{c:tau-1}
	\tau < \max\{\tau_0(\Ctopball),\tau_1(\Cseparation)\} \quad \mbox{ and } \quad \Cneighbours > C_1(\Ctopball)
\end{align}
with $\tau_0(\cdot),\tau_1(\cdot)$ and $C_1(\cdot)$ as in Proposition \ref{P:extree}.
\end{notation}

We will partition the cubes in $\calM$ into finitely many families of well-separated balls.
\begin{lem}\label{l:sep-M}
	There is $N = N(\Cregularity,\Cseparation)$ and a partition $\calM = \bigcup_{i=1}^N \calM_i$ such that, for each $i \in \{1,\dots,N\}$ and $Q,R \in \calM_i$, we have
	\begin{align}\label{e:sep-M}
		\Cseparation B_Q \cap \Cseparation B_R = \emptyset.
	\end{align}
\end{lem}

\begin{proof}
	Recalling the choice of $\tau$ in \eqref{c:tau-1}, it follows from Proposition \ref{P:extree} (1) and a volume argument that there exists $N\in \N$ depending on the $\Cseparation$ and $\Cregularity$ such that
	\begin{align}
		\label{e:frontier-doubling}
		\#\{Q \in \calM \colon x \in \Cseparation B_Q\} \leq N.
	\end{align}
	Given \eqref{e:frontier-doubling}, it is easy to construct a partition $\calM = \bigcup_{i=1}^N \calM_i$ satisfying \eqref{e:sep-M}.
\end{proof}

\begin{lem}\label{l:Hdomain}
	If $\kappa = \kappa(\tau)$ is small enough and $\Cseparation = \Cseparation(M)$ is large enough, then $\metrichatreg_{3B_R} \subseteq \Cseparation B_R$ for each $R \in \calM$ (recall that $\metrichatreg_{B}$ is the chord-arc Jordan domain from Proposition \ref{l:chord-arc}). 
\end{lem}

\begin{proof}
	By Proposition \ref{P:extree} (2), recalling our choice of $\Cneighbours$ in \eqref{c:tau-1}, for each $R \in \calM$ there exists $Q \in S$ such that
	\begin{align}\label{e:good-cube-in-tree}
		3B_R \subseteq \Ctopball B_R\subseteq \Cneighbours B_Q \quad \mbox{ and } \quad \tau \ell(Q) \lesssim \ell(R) \lesssim_{\Cneighbours} \ell(Q).
	\end{align}
	Let $C > 1$ be the constant from Proposition \ref{l:chord-arc} and let $R' \in \cubes$ be the smallest ancestor of $R$ such that $3CB_R \subseteq 3B_{R'}$. By maximality, $\ell(R) \sim \ell(R').$ If $\kappa = \kappa(\tau,\Cneighbours)$ is sufficiently small, \eqref{e:good-cube-in-tree} implies
	\begin{align}
		\dist(Q,R') \leq \Cneighbours \ell(Q) \mbox{ and } \kappa \ell(Q) \leq \ell(R') \leq \kappa^{-1}\ell(Q).
	\end{align}
	Thus, $R' \in \mathcal{N}(Q).$ Recalling \eqref{e:former-lgood-nbr}  and the definition of $\goodLLC(M),$ it follows that $3B_{R'}$ is contractible in $MB_{R'}.$ Since $3CB_R \subseteq 3B_{R'}$ and $\ell(R) \sim \ell(R'),$ this implies $3CB_R$ is contractible in $\Cseparation B_R$ so long as $\Cseparation = \Cseparation(M)$ is sufficiently large.
\end{proof}

        Our plan is as follows. Each of the domains
        \[\unionreg_i^0 \coloneqq \bigcup_{Q \in \calM_i} \metrichatreg_{3B_Q}\]
        (with $\metrichatreg_{3B_Q}$ as in Proposition \ref{l:chord-arc}) satisfy the hypotheses of Lemma \ref{l:homeomorphic2} in $(X,d)$. We define a metric $d^1$ on $X$ by applying Lemma \ref{l:homeomorphic2} with the domain $\unionreg_1^0.$ By Lemma \ref{l:main-modification}, we can modify each of the domains $\unionreg_j^0$ to obtain a new domain $\unionreg_j^1$ which satisfy the hypotheses of Lemma \ref{l:homeomorphic2} in the space $(X,d^1).$ We obtain $d^2$ by applying Lemma \ref{l:homeomorphic2} with $\unionreg_2^1$ and modify each of the domains $\unionreg_j^1$ with Propostiton \ref{l:main-modification} to obtain the domains $\unionreg_j^2$ satisfying the hypotheses of Lemma \ref{l:homeomorphic2}. Iterating this procedure $N$ times gives us the metric $d^N.$ The goal of the next few lemmas is to make this outline precise and to record properties of the metric we construct.

		\begin{lem}\label{l:main-iteration}
			For each $i \in \{0,\dots,N\}$ there is a metric $d^i$ on $X$, a collection of sets $\{\unionreg_Q^i\}_{Q \in \calM}$, and constants
			\begin{align}
				C^i = C^i(\Cregularity,i), \ L^i= L^i(i), \ Q^i = Q^i(i) \geq 1 \mbox{ and } \alpha^i = \alpha^i(\Cregularity, i)> 0
			\end{align}
			such that the following conditions hold.
			\begin{enumerate}
				\item \label{b:homeomorphic} Each space $(X,d^i)$ is $Q^i$-quasiconvex, upper Ahlfors 2-regular with constant $C^i,$ and homeomorphic to $\R^2.$ \\
				\item \label{b:hypotheses} For each $Q \in \calM$ we have $\unionreg_Q^i = \emptyset$ or $\unionreg_Q^i \in \unionjordan(L^i,d^i)$, $\diam_i(\unionreg_Q^i) \lesssim_{M,i} \ell(Q)$ and
					\begin{align}\label{e:main-interation-UR}
					\calH^1_{d^i}(\partial \unionreg_Q^i \cap \metricreg_{B}) \lesssim_{i} r_B
				\end{align}
				for any ball $B$ in $(X,d^i),$ with $H_B$ as in Lemma \ref{l:circle-boundary-H}.\\
					\item \label{b:diam} For each $Q \in \calM_j$ with $1 \leq j \leq i$ we have
				\begin{align}
					{\diam}_i(\unionreg_Q^i \cap H_{\Gamma}) \lesssim_{i} {\diam}_i(\Gamma)
				\end{align}
				for any Jordan curve $\Gamma \subseteq \overline{\unionreg_Q^i}$. \\
				\item \label{b:union-domains} For each $1 \leq j \leq N$, the set
				\[\bigcup_{Q \in \calM_j} \unionreg_Q^i \]
				is an element of $\unionjordan(L^i,d^i)$ and satisfies the LMP with constant $\alpha^i$. \\
                \item \label{b:doesnt-change} For each $Q\in \calM$, 
    \begin{align}\label{e:U-doesnt-change}
        U_Q^{i+1} \setminus \bigcup U_{Q'}^i = U_Q^i \setminus \bigcup U_{Q'}^i
    \end{align}
    where $Q'$ ranges over all cubes in $\calM_{i+1}$. \\
                \item \label{b:remain-disjoint} For each $Q,Q' \in \calM$, if $\unionreg_Q^i \cap \unionreg_{Q'}^i = \emptyset$ then $\unionreg_Q^{i+1} \cap \unionreg_{Q'}^{i+1} = \emptyset$.   
			\end{enumerate}
		\end{lem}

		\begin{proof}
			We shall construct the objects as above by induction. \\[-0.5em]

			\noindent \textbf{Base case:} Let $d^0 \coloneqq d,$ so that property \eqref{b:homeomorphic} holds with $Q^0 = 1$ and $C^0 = \Cregularity$ by assumption. Since the diameter of cubes in $S$ is bounded above, any ${\metrichatreg_{3B_Q}}$ is contained within some maximal ${\metrichatreg_{3B_{Q'}}}$. Let $\calM'\subset \calM$ be maximal so that
            \begin{align}\label{e:M'}
            \text{for every } Q,Q' \in \calM',\ \metrichatreg_{3B_Q}\subset\metrichatreg_{3B_{Q'}} \text{ implies } Q=Q'.
            \end{align}
            (Note that we are not claiming that $\metrichatreg_{3B_Q}$ for $Q\in \calM'$ are disjoint.) 
            Let
			\begin{align}
				\unionreg_Q^0 \coloneqq
				\begin{cases}
					\metrichatreg_{3B_Q} & \mbox{ if } Q \in \calM'; \\
					\emptyset  &\mbox{ if } Q \in \calM \setminus \calM'.
				\end{cases}
			\end{align}
			Proposition \ref{l:chord-arc} implies $\unionreg_Q^0 \in \unionjordan(L^0,d^0)$ for some absolute constant $L^0  \geq 1$ and Lemma \ref{l:Hdomain} implies
			\begin{align}\label{e:base-diam}
				\unionreg_Q^0 \subseteq \Cseparation B_Q \quad \mbox{ and } \quad {\diam}_0(\unionreg_Q^0) \lesssim_M \ell(Q).
			\end{align}
			To check \eqref{e:main-interation-UR}, fix a cube $Q \in \calM'$ and ball $B$ in $(X,d^0).$ We will suppose that $r_B \leq \delta \ell(Q)$ for some $\delta > 0$ to be determined (the other case follows from upper regularity). Let $\{\tau_k\}_{k \in K}$ denote the maximal arcs of $\partial \unionreg_Q^0$ such that $\tau_k \subseteq \metricreg_B$. If $\ell(\tau_k) < 10L^0r_B$ for each $k \in K,$ then $\partial \unionreg_Q^0 \cap \metricreg_B \subseteq \partial \unionreg_Q^0 \cap 20L^0B$ and \eqref{e:main-interation-UR} follows by upper regularity of $\partial \unionreg_Q^0.$ Suppose instead that there exists $k \in K$ with $\ell(\tau_k) \geq 10L^0r_B.$ In this case, we have $\ell(\partial \unionreg_Q^0 \setminus \tau_k) \leq L^0r_B$ (otherwise $\partial \unionreg_Q^0$ fails to be $L^0$-chord arc), which implies that
			\[\partial \unionreg_Q^0 \subseteq \metricreg_{2L^0B} \subseteq \metricreg_{B(x_B,2L^0\delta \ell(Q))}.\]
			If $\delta$ is chosen small enough, there exists $Q' \in \calM$ such that $\partial B(x_B,2L^0\delta \ell(Q)) \subseteq 3B_{Q'}$. This implies that $\unionreg_Q^0 \subseteq \unionreg_{Q'}^0$ i.e., $Q \in \calM \setminus \calM',$ which is a contradiction. This completes the proof of \eqref{b:hypotheses}. 

			Properties \eqref{b:diam} and \eqref{b:remain-disjoint} are vacuous in the base case, so we end by checking \eqref{b:union-domains}. First, by \eqref{e:sep-M} and the first property in \eqref{e:base-diam} imply
			\begin{align}
				\dist(\unionreg_Q^0,\unionreg_R^0) \gtrsim \max \{ \diam (\unionreg_Q^0), \diam (\unionreg_R^0)\} > 0
			\end{align}
			for each $j \in \{1,\dots,N\}$ and $Q,R \in \calM_j'$. This gives that $\bigcup_{Q \in \calM_j} U_Q^0 \in \unionjordan(L^0,d^0).$ Ahlfors regularity of $(X,d^0)$ implies the LMP for $\bigcup_{Q \in \calM_j} U_Q^0$ with constant $\alpha^0$ depending only on the regularity constant for $(X,d^0).$ The final statement in \eqref{b:union-domains} is vacuous.   \\[-0.5em]

			\noindent\textbf{Inductive step:} Let $i \in \{0,1,\dots,N-1\}$ and assume that we have identified a metric, sets and constants satisfying the conclusions of Lemma \ref{l:main-iteration}. Let $d^{i+1}$ be the metric obtained by applying Lemma \ref{l:homeomorphic2} with the data $(X,d^i)$ and $\bigcup_{Q \in \calM_{i+1}} U_Q^i$ (which is possible by \eqref{b:hypotheses}). The resulting space $(X,d^{i+1})$ is quasiconvex, upper Ahlfors 2-regular and homeomorphic to $\R^2$ with the correct dependencies, completing the proof of \eqref{b:homeomorphic}.

			For $Q \in \calM_{i+1}$, let
			\begin{align}\label{e:keep-same}
				\unionreg_Q^{i+1} = \unionreg_Q^i.
			\end{align}
			For $Q\in \calM\setminus \calM_{i+1}$, let
                        $\unionreg_Q^{i+1}$ be the set $G'$ obtained by applying Proposition \ref{l:main-modification} with data
			\begin{align}
				(Y,\rho) = (X,d^i), \ U' = \unionreg_Q^i, \ \mbox{ and } \  U = \bigcup_{Q' \in \calM_{i+1}} \unionreg_{Q'}^i.
			\end{align}
            Property \eqref{b:doesnt-change} follows from \eqref{e:keep-same} and the conclusion of Proposition \ref{l:main-modification}.
			Properties \eqref{b:union-domains} and \eqref{b:remain-disjoint} follow from Lemma \ref{l:main-modification} and property \eqref{b:hypotheses} follows from Lemma \ref{l:upper-regular}. Property \eqref{b:diam} for $Q \in \calM_j$ with $1 \leq j \leq i$ follows from the induction hypothesis and Lemma \ref{l:controlled-diam}. Property \eqref{b:diam} for $Q \in \calM_{i+1}$ follows from the structure of the metric $d^{i+1}$ on each $\unionreg_Q^{i+1}.$
		\end{proof}

		We now prove some further properties of the metric and domains constructed in Lemma \ref{l:main-iteration}. We show first that the union of these domains and the parts of $Q(S)$ where we never stop cover a large ball centred at $x_{Q(S)}.$

		\begin{lem}\label{l:covers-CB_Q}
			For each $i \in \{0,1,\dots,N\},$
			\begin{align}
				\Ctopball B_{Q(S)} \subseteq z(S) \cup \bigcup_{Q \in \calM'} \unionreg_Q^i,
			\end{align}
			where $z(S) = Q(S) \setminus \bigcup_{Q \in \calM'} Q$, i.e., the places in $Q(S)$ where we never stop.
		\end{lem}

		\begin{proof}
			It is easy to check that $\Ctopball B_{Q(S)} \subseteq z(S) \cup \bigcup_{Q \in \calM} 3B_Q.$ Recalling that
            \begin{align}
                \bigcup_{Q \in \calM} 3B_Q \subseteq \bigcup_{Q \in \calM} \metrichatreg_{3B_Q} \subseteq \bigcup_{Q \in \calM'} \metrichatreg_{3B_Q} =\bigcup_{Q \in \calM'} \unionreg_Q^0
            \end{align}
            by the definition of $\calM'$ and $\unionreg_Q^0$ for any $Q\in\calM$.
            The lemma follows from this and Lemma \ref{l:main-iteration} \eqref{b:doesnt-change}. 
		\end{proof}

		We show next that any pair of domains $\unionreg_Q^i, \unionreg_{Q'}^i$ with non-empty intersection arise from cubes in $\calM$ with comparable sizes.

		\begin{lem}\label{l:comp-size-H_R}
			If $i \in \{0,1,\dots,N\}$ and $Q,Q' \in \calM$ are such that $\unionreg_Q^i \cap \unionreg_{Q'}^i \neq\emptyset$ then $\ell(Q) \sim \ell(Q')$.
		\end{lem}

		\begin{proof}
            Let $i \in \{0,1\dots,N\}$ and let $Q,Q' \in \calM$ such that $\unionreg_Q^i \cap \unionreg_{Q'}^i \neq\emptyset$. By Lemma \ref{l:main-iteration} \eqref{b:remain-disjoint} we have that $\unionreg_Q^0 \cap \unionreg_{Q'}^0 \neq\emptyset$. Recall from Lemma \ref{l:Hdomain} that $\unionreg_Q^0 \subseteq \Cseparation B_Q$ and $\unionreg_{Q'}^0 \subseteq \Cseparation B_{Q'}$. Thus, by our choice of $\tau$ in \eqref{c:tau-1}, it follows from Proposition \ref{P:extree} (1) that $\ell(Q) \sim \ell(Q')$.       
		\end{proof}

\begin{defn}
We define $\ell(\cdot)$ on $X$ as follows
\begin{align}\label{e:ell(x)}
				\ell(z) =
				\begin{cases}
					\ell(Q) & \mbox{ if } z \in Q \in \calM, \\
					0 & \mbox{ otherwise}.
				\end{cases}
			\end{align}    
\end{defn}
Note that $\ell(z)=0$ above means that $z$ is contained 
inside arbitrarily small cubes $R$ that satisfy 
$\tau\delta_S(R)\leq \ell(R)$.

\begin{rem}
    Below we will construct a family of metrics $d^i$ on $X$.
    The quantity $\ell(Q)$ is defined in Lemma \ref{cubes}, where a construction is done with respect to the original metric on $X$.  We never change this quantity, despite the metric being modified (it is associated to the underlying set of points).  Similarly, $\ell(x)$ will not change even when the metric changes from $d=d^0$ to $d^i$.
\end{rem}

        \begin{lem}\label{l:six-nine}
    Let $x\in \unionreg_Q^i$ for some $i\in \{0,1,...,N\}$ and $Q \in \calM$. 
Then $\ell(x)\sim \ell(Q)$.
\end{lem}
\begin{proof}
    Suppose first that there is a  $T \in \calM$ such that $x \in T$, so that $\ell(x) = \ell(T)$. We consider two cases. If $x \in U_Q^i \cap U_{T}^i$ then it follows directly from Lemma \ref{l:comp-size-H_R} that $\ell(T) \sim \ell(Q)$, as required. 
    
    Suppose instead that $x \not\in U_{T}^i$. It suffices to construct a finite sequence of cubes $\{Q_k\}_{k=1}^K$ with $K \leq N$ such that 
    \begin{align}
        \ell(Q_1) \sim \ell(T), \ \quad \ell(Q_k) \sim \ell(Q_{k+1}) \quad \mbox{ and } \quad \ell(Q_K) \sim \ell(Q). 
    \end{align}
    
    To do this, begin by letting $j < i$ be the largest integer such that $x \in \unionreg_{T}^j$. By \eqref{e:U-doesnt-change} there must exist $Q_{1} \in \calM_{j+1}$ such that $x \in \unionreg^{j}_{Q_{1}} = U_{Q_{1}}^{j+1}$. By Lemma \ref{l:comp-size-H_R}, this cube satisfies 
    \begin{align}
        \ell(Q_{1}) \sim \ell(T). 
    \end{align}
    We will use the same idea now to do an inductive step.
    
 Suppose that we have constructed cubes $\{Q_k\}_{k=1}^{K'}$. If $x \in \unionreg_Q^i \cap \unionreg_{Q_{K'}}^i$, then Lemma \ref{l:comp-size-H_R} implies $\ell(Q) \sim \ell(Q_{K'})$ and we stop. Otherwise, if $j(Q_{K'})$ is such that $Q_{K'} \in \calM_{j(Q_{K'})}$, then repeating the above argument we find another cube $Q_{K'+1}$ with $j(Q_{K'+1}) > j(Q_{K'})$ such that $x \in U_{Q_{K'+1}}^{j(Q_{K'+1})}$ and 
 \begin{align}
     \ell(Q_{K'+1}) \sim \ell(Q_{K'}).
 \end{align}
 Since $j(Q_{k+1}) > j(Q_{k})$ for all $k$, the process must stop. 

 Next, suppose that there is no $T\in \calM$ such that $x\in T$, i.e., $\ell(x)=0$.  Thus 
 $x$ is contained inside arbitrarily small cubes $R$ satisfying 
 $\tau\delta_S(R)\leq \ell(R)$. 
 We will first see that there is no
 $P\in \calM$ so that 
 $U^0_{P}\ni x$.
Indeed, using Lemma \ref{l:comparing-distance-cube} and recalling that by Lemma \ref{l:Hdomain} we have $U^0_{P}\subset \Cseparation B_{P}$,
this would imply that
$\delta_S(P)\leq 2\ell(P) + \Cseparation\ell(P)+\delta_S(R)$.
Since $\ell(R)$ may be taken arbitrarily small, this would contradict 
$\tau\delta_S(P)>\ell(P)$ as $\tau$ may be chosen small enough (see equation \eqref{c:tau-1}).

Since $x\not\in U^0_P$ for any $P\in \calM$, then by equation \eqref{e:U-doesnt-change}, we will never have $x\in U^i_P$ for any $P\in \calM$. This contradicts the fact that $x \in U_Q^i$.
\end{proof}

			\begin{lem}\label{l:detaled-distance-change}
			For each $i \in \{0,1,\dots,N\}$ and $x,y \in X$ we have
			\begin{align}
				|d^{i+1}(x,y) - d^i(x,y) | \lesssim_{M,i} \ell(x)+\ell(y).
			\end{align}
		\end{lem}

		\begin{proof}
            
            If
			\begin{align}
				x,y \in X \setminus \bigcup_{Q' \in \calM_{i+1}} \unionreg_{Q'}^i
			\end{align}
			then $d^{i+1}(x,y) = d^{i}(x,y)$ by construction and we are done. Suppose instead that there is $Q \in \calM_{i+1}$ such that
			\begin{align}
				x \in \unionreg_Q^i \quad \mbox{ and } \quad y \in X \setminus \bigcup_{Q' \in \calM_{i+1}} \unionreg_{Q'}^i.
			\end{align}
            
            By Lemma \ref{l:six-nine},  $\ell(Q) \lesssim \ell(x).$ Let $x' \in \partial \unionreg_Q^i$ such that $\dist_i(y,\unionreg_Q^i) = d^i(x',y).$ Since $Q \in \calM_{i+1}$, we have $\unionreg_Q^{i+1} = \unionreg_Q^i$ (recall \eqref{e:keep-same}). Moreover, by Lemma \ref{l:main-iteration} \eqref{b:hypotheses}, we have $\diam_i(\unionreg_Q^i) \lesssim_{M,i} \ell(Q)$ and $\diam_{i+1}(\unionreg_Q^{i+1}) \lesssim_{M,i} \ell(Q).$ Thus, by the triangle inequality,
			\begin{align}
				|d^{i+1}(x,y) - d^i(x,y)| &\leq | d^{i+1}(x,y) - d^{i+1}(x',y)| + |d^{i+1}(x',y) - d^i(x',y)| \\
				&\hspace{2em} + |d^i(x',y) - d^i(x,y)| \\
				&\leq d^{i+1}(x,x') + d^i(x,x') \lesssim_{M,i} \ell(Q) \lesssim \ell(x).
			\end{align}
            
			Assume now that  there are $Q,Q' \in \calM_{i+1}$ such that
			\begin{align}
				x \in \unionreg_Q^i \quad \mbox{ and } \quad y \in \unionreg_{Q'}^i .
			\end{align}
			Choose any point $y' \in \partial \unionreg_{Q'}^i$. As in the previous case, $\ell(Q') \lesssim \ell(y),$ $\unionreg_{Q'}^{i+1} = \unionreg_{Q'}^i$, $\diam(\unionreg_{Q'}^i) \lesssim_{M,i} \ell(Q')$ and ${\diam}_{i+1}(\unionreg_{Q'}^{i+1}) \lesssim_{M,i} \ell(Q').$ Applying the triangle inequality and the previous case to the points $x$ and $y',$
			\begin{align}
				| d^{i+1}(x,y) - d^{i}(x,y) | &\leq |d^{i+1}(x,y) - d^{i+1}(x,y')| +|  d^{i+1}(x,y') - d^i(x,y') | \\
				&\hspace{2em}+| d^{i}(x,y') - d^i(x,y)| \\
				&\leq  d^{i+1}(y,y') + \ell(x) + d^i(y,y') \lesssim_{M,i} \ell(x) + \ell(y).
			\end{align}
		\end{proof}

				\begin{lem}\label{l:U-in-dilated-cube}
					For each $i \in \{0,1,\dots,N\}$ and $Q \in \calM$, we have $\unionreg_Q^i \subseteq CB_Q$ for some $C$ depending only on $M$ and $i.$
				\end{lem}

				\begin{proof}
			The base case $i = 0$ was already shown in \eqref{e:base-diam}. Assume now that the statement holds for some $i \in \{0,1\dots,N-1\}$ and let $x \in \unionreg_Q^{i+1}.$ By \eqref{e:U-doesnt-change}, there exists a point
			\[y \in F \coloneqq \unionreg_Q^{i+1} \cap \unionreg_Q^i \neq\emptyset.\]
			By Lemma \ref{l:main-iteration} \eqref{b:hypotheses}, we have $d^{i+1}(x,y) \lesssim_{M,i} \ell(Q).$ Since $x,y \in \unionreg_Q^{i+1}$, Lemma \ref{l:six-nine} implies $\ell(x) \sim \ell(y) \sim \ell(Q)$. Thus,
			\begin{align}
				d^{0}(x,y) \lesssim_{M,i} d^{i+1}(x,y) + \ell(Q) \lesssim_{M,i} \ell(Q)
			\end{align}
			by Lemma \ref{l:detaled-distance-change}. Combining this with the fact that $y \in \unionreg_Q^i \subseteq CB_Q$ completes the proof of the lemma.
		\end{proof}

		\subsection{\texorpdfstring{The $d^N$ metric and local LLC estimates}{LLC for dN}}\label{s:local-LLC-check}

        In the previous section we constructed the metric $d^N$ which was already shown to be upper Ahlfors 2-regular and homeomorphic to $\R^2.$ In this section we check that balls nearby $Q(S)$ are LLC. This will be done first for balls which only intersect small (in comparison to the radius) minimal cubes from $S$ (Proposition \ref{l:small-cubes}). After that, we will deal with the balls which intersect minimal cubes much larger than itself (Proposition \ref{l:large-cubes}).

		Let $\CHdomain> 1$ be the constant arising from Lemma \ref{l:circle-boundary-H} for the space $(X,d^N)$. Recalling from Lemma \ref{l:main-iteration} that $(X,d^N)$ is quasiconvex with constant depending only on $N$, it follows that $\CHdomain = \CHdomain(N).$

		The main results of this subsection are the following two propositions, which show that balls are contractible within a dilation. The first proposition is meant to deal with balls that only intersect small cubes of $\calM$.

		\begin{prop}\label{l:small-cubes}
			Let $\alpha\in(0,1]$.
			Let $B\subset \Ctopball B_{Q(S)}$ be a ball of radius $r$ (in the metric $d^N$), where $\Ctopball$ as in Notation \ref{preceeding-6.4}.  Suppose that any $Q\in \calM$ intersecting $\CHdomain B$ satisfies $\alpha\ell(Q)< \tau r$. Then, if $\tau = \tau(M,N,\alpha)>0$ is sufficiently small, $B$ is contractible in $AB$ for some $A = A(M,\alpha).$
		\end{prop}

		\begin{proof}
			Consider the set $U$ which maps (under the identity map) to $B=B^N(x,r)$, a ball in the final metric.
            Since we wish to show that $B$ is contractible, without loss of generality we may suppose $r\leq \diam_N(B)$ as this does not change the set $U$.
            
			Let $y,z\in U$ and consider the difference between $d(z,y)$ and $d^N(z,y)$ the metrics in the original $X$ and modified metric respectively.  By Lemma \ref{l:detaled-distance-change}, this difference is bounded by $\sim_{M,N} (\ell(y)+\ell(z)) \lesssim \tfrac{\tau}{\alpha} r$, where $\ell(\cdot)$ is defined in \eqref{e:ell(x)}.
			Thus, if $\tau = \tau(M,N,\alpha)$ is sufficiently small, we have that
			$U\subset B^0(x,2r)$, where $B^0(x,2r)$ is a ball of radius $2r$ in the original metric $d=d_0$. Since every $Q \in \calM$ satisfies $\ell(Q) \lesssim_M \ell(Q(S)),$ a similar argument implies
			\begin{align}\label{e:radius-bound}
				r \leq \diam_N(B) \leq \diam_0(B) + C\tau \ell(Q(S)) \leq 3C_2\ell(Q(S)).
			\end{align}

				Let $Q \in \calM$ such that $Q \cap B^0(x,2r) \neq\emptyset$ and, by Proposition \ref{P:extree}, find $R \in S$ such that $\Ctopball B_Q \subseteq \Cneighbours B_R$ and $\tau \ell(R) \lesssim \ell(Q)$ (so that $\alpha \ell(R) \lesssim r$). Let $T \in S$ be the minimal ancestor of $R$ such that $r \leq 3\Ctopball \ell(T),$ which exists by \eqref{e:radius-bound}. It follows that
				\[\Cneighbours B_T \cap B^0(x,2r) \neq\emptyset \mbox{ and } \alpha  \ell(T) \lesssim	r \leq 3 \Ctopball \ell(T).\]
				By the triangle inequality, $B^0(x,2r) \subseteq (\Cneighbours + 12\Ctopball)B_T$ and, for $\kappa = \kappa(M)$ small enough, this final ball is contractible in $CB_T$ for some $C = C(M)$ by \eqref{e:neighbours} and \eqref{e:former-lgood-nbr}. We conclude (by the triangle inequality again) that $B^0(x,2r)$ is contractible in a ball $B^0(x,C'r)$ for some $C' = C'(M,\alpha).$ Since $x \in (\Cneighbours + 12\Ctopball)B_T$ and $\ell(T) \lesssim_{M,\alpha} r$, it follows that $\DistTree_S(z) \lesssim_{M,\alpha} r$ for each $z \in B^0(x,C'r).$ Thus, by Proposition \ref{P:extree}, $\ell(z) \lesssim_{M,\alpha} \tau r$ for each $z \in B^0(x,C'r).$ Lemma \ref{l:detaled-distance-change} then gives that $B^N(x,r)$ is contractible in the set
				\begin{align}
					B^0(x,C'r) \subseteq B^N(x,C'r + C''\tau r)
				\end{align}
				for some $C'' = C''(M,N).$ Choosing $\tau$ sufficiently small depending on $C''$ finishes the proof.
			\end{proof}

				\begin{prop}\label{l:large-cubes}
					There is $\alpha = \alpha(M,N) >0$ sufficiently small such that the following holds.
					Let $B\subset \Ctopball B_{Q(S)}$ be a ball of radius $r_B$ (in the metric $d^N$), with $\Ctopball$ as in Notation \ref{preceeding-6.4}.
					Suppose there is a $Q\in \calM$ intersecting $\CHdomain B$ with $\alpha \ell(Q)\geq \tau r_B$,
                    with $\CHdomain$ as in Lemma \ref{l:circle-boundary-H}.
					Then $B$ is contractible in $AB$ for some $A = A(\Cregularity, M).$
				\end{prop}

		To prove Proposition \ref{l:large-cubes}, we will need several lemmas. 
            Recall the definition of $\calM' \subset \calM$ from \eqref{e:M'}.

			\begin{lem}\label{l:B-length-bound}
				There is $\alpha = \alpha(M,N)>0$ sufficiently small such that the following holds.
				Let $B\subset \Ctopball B_{Q(S)}$ be a ball of radius $r_B$ (in the metric $d^N$).
                Suppose there exists $Q \in \calM$ intersecting $\CHdomain B$ such that $\alpha \ell(Q) \geq \tau r_B$.
                Then, for each $x \in  \bigcup_{R \in \calM'} \partial \unionreg_R^N \cap \metricreg_B,$ we have
				\begin{align}\label{e:dist-boundary}
					{\dist}_N(x,\partial H_B) \lesssim_{\Cregularity , M , N} r_B.
				\end{align}
                 Recall that $H_B$ is as defined in Lemma \ref{l:circle-boundary-H} (with respect to $d^N$).
			\end{lem}
           Before proving Lemma \ref{l:B-length-bound} we need the following three lemmas. 
            \begin{lem}\label{l:claim1}
                Let $B$ be as in Lemma \ref{l:B-length-bound} and let $Q \in \calM'$ be the largest cube intersecting $\CHdomain B$. Then, 
                \begin{align}\label{e:H_B-subset-B0}
						\metricreg_B \subseteq B^0\left( x_Q , \frac{C\alpha \ell(Q)}{\tau}  \right)
				\end{align}
				for some $C = C(M,N).$ 
                  \end{lem}
            \begin{proof}
  By our assumptions,  $\alpha \ell(Q) \geq \tau r_B$. 
				We start by proving the (essentially) weaker statement,
				\begin{align}\label{e:weaker-statement}
					\CHdomain B \subseteq B^0\left( x_Q , \frac{C'\alpha \ell(Q)}{\tau}  \right)
				\end{align}
				for some $C' = C'(M,N).$ For any $x \in \CHdomain B$, since $Q\in\calM'$ is largest intersecting $\CHdomain B$ and by the second part of Proposition \ref{P:extree}, we have 
                $$\ell(x_B), \ell(x) \lesssim_N \ell(Q).$$ 
                Above, the dependence on $N$ comes from the the fact that Proposition \ref{P:extree} has a constant depending on the distance between the cubes which is comparable to $\CHdomain=\CHdomain(N)$.
                Thus, Lemma \ref{l:detaled-distance-change} and the inequality $\alpha \ell(Q) \geq \tau r_B$ imply
				\begin{align}\label{e:first-est}
					d^0(x,x_B) \lesssim_N d^N(x,x_B) + C_M \ell(Q) \lesssim_{M,N} \frac{\alpha \ell(Q)}{\tau}.
				\end{align}
				Since $Q$ intersects $\CHdomain B$, \eqref{e:weaker-statement} follows from \eqref{e:first-est} and the triangle inequality.

				To deduce \eqref{e:H_B-subset-B0} from \eqref{e:weaker-statement}, we proceed as follows. Let $R \in S$ be the cube guaranteed by Proposition \ref{P:extree} for $Q$ i.e., $B_Q \subseteq C_1'B_R$ (for some absolute constant $C_1'$) and $\ell(R) \sim \tau^{-1} \ell(Q).$ Let $k \in \Z$ such that
				\begin{align}
					5\cuberatio^{k+1} \leq  \frac{2C'\alpha \ell(Q)}{\tau} \leq 5\cuberatio^k
				\end{align}
				and let $T \in \cubes_k$ such that $x_Q \in T$ (recall the definitions of $\cuberatio$ and $\cubes_k$ from Lemma \ref{cubes}). For $\kappa = \kappa(\alpha , \tau)$ (as in \eqref{e:neighbours}) small enough,
				\begin{align}
					\dist(R,T) \lesssim \ell(R) \quad  \mbox{ and } \quad \kappa \ell(T) \leq \ell(R) \leq \kappa^{-1} \ell(T).
				\end{align}
				In particular, $T \in \mathcal{N}(R)$. Since $R \in S$, this implies $T \in \goodLLC(M)$ i.e., $C_1B_T$ is contractible in $MB_T.$ By the triangle inequality, the ball
				\[B^0\left( x_Q , \frac{C'\alpha \ell(Q)}{\tau}  \right) \subseteq C_1B_T\]
				is also contractible in $MB_T.$ Since
				\begin{align}
					MB_T \subseteq B^0(x_Q,2M\ell(T)) \subseteq B^0\left(  x_Q , \frac{C\alpha \ell(Q)}{\tau}  \right)
				\end{align}
				for $C = C(M,N),$ this and \eqref{e:weaker-statement} finish the proof of the lemma.
            \end{proof}

\begin{lem}\label{l:718}
There is $\alpha = \alpha(M,N)>0$ sufficiently small such that the following holds.
Let $B\subset \Ctopball B_{Q(S)}$ be a ball of radius $r_B$ (in the metric $d^N$).
Suppose there exists $Q \in \calM$ intersecting $\CHdomain B$ such that $\alpha \ell(Q) \geq \tau r_B$.
Then,
\begin{align}
|\calQ_B^0| &\coloneqq | \{R \in \calM' \colon \partial \unionreg_R^0 \cap \metricreg_B \neq\emptyset \}| \lesssim_{\Cregularity,M} 1, \label{e:bounded-cubes-bubble-0} \\
|\calQ_B^N| &\coloneqq | \{R \in \calM' \colon \partial \unionreg_R^N \cap \metricreg_B \neq\emptyset \}| \lesssim_{\Cregularity,M,N} 1, \label{e:bounded-cubes-bubble}
\end{align}
\end{lem}
\begin{proof}
    	Let $Q \in \calM'$ be the largest cube intersecting $\CHdomain B$. By assumption, $\alpha \ell(Q) \geq \tau r_B$. The proofs of \eqref{e:bounded-cubes-bubble-0} and \eqref{e:bounded-cubes-bubble} are similar and we will only give the details for \eqref{e:bounded-cubes-bubble}. 
                			First, it follows from Lemma \ref{l:U-in-dilated-cube} and Lemma \ref{l:claim1} that there is a constant $C = C(M,N)$ such that
				\begin{align}\label{e:intersection}
					B^0\left( x_Q , \frac{C\alpha \ell(Q)}{\tau}  \right) \cap CB_R \neq\emptyset
				\end{align}
				for each $R \in \calQ_B^N$.	Recall the definition of $\tau_1(\cdot)$ from Proposition \ref{P:extree}. For $\alpha$ small enough, depending only on this constant $C$,
				\begin{align}
					\tau_1\left ( \frac{C\alpha \ell(Q)}{\tau} \right) \coloneqq \frac{1}{16 + 8C\alpha \tau^{-1} \ell(Q)} = \frac{\tau}{16\tau + 8C\alpha \ell(Q)} > \tau.
				\end{align}
				Thus, Proposition \ref{P:extree} implies
				\begin{align}\label{e:same-size}
					\ell(R) \sim \ell(Q)
				\end{align}
				for each $R \in \calQ_B^N.$ A volume argument, using the Ahlfors regularity of $(X,d)$, \eqref{e:intersection} and \eqref{e:same-size}, implies \eqref{e:bounded-cubes-bubble}.      
\end{proof}

\begin{lem}\label{l:claim2}
         Let $N \geq 0$. Let $B$ and $\calQ_B^N$ be as in Lemma \ref{l:B-length-bound}. Given 
    \begin{align}
			x \in \bigcup_{R \in \calQ_B^N} \partial \unionreg_R^N \cap \metricreg_B,
	\end{align}
				there is a curve
				\begin{align}
					\gamma \colon [0,1] \to \partial \metricreg_B \cup \left(\bigcup_{R \in \calQ_B^N} \partial \unionreg_R^N \cap \metricreg_B \right)
				\end{align}
				which connects $x$ to $\partial \metricreg_B$ and satisfies $\gamma(t) \in \metricreg_B$ for each $t \in [0,1).$ \\
\end{lem}
\begin{proof}

				By Lemma \ref{l:stays-path-connected}, it suffices to prove this for $N = 0.$
                Recall that any $\unionreg_{Q}^0$ equals $\metrichatreg_{3B'}$ for some ball $B'$ and that all sets $\metrichatreg_{B'}$ are topological disks with chord arc boundaries. In particular, $\partial \unionreg_Q^0$ is path connected. 
                Let $Q_0 \in \calQ_B^0$ such that $x \in \partial \unionreg_{Q_0}^0$. First suppose $\partial \unionreg_{Q_0}^0 \cap \partial \metricreg_B \neq\emptyset$. In this case, let $\gamma$ be any curve connecting $x$ to $\partial \metricreg_B$ in $\partial \unionreg_{Q_0}^0.$ Suppose instead that
				\begin{align}
					\partial \unionreg_{Q_0}^0 \cap \partial \metricreg_B = \emptyset.
				\end{align}
				Let $\tilde{\gamma} \colon [0,1] \to \overline{\metricreg_B}$ be any curve connecting $x$ to $\partial \metricreg_B$ such that $\tilde{\gamma}(t) \in \metricreg_B$ for all $t \in [0,1).$ Construct sequences $\{t_j\}_{j=1}^J \subseteq [0,1]$ and $\{Q_j\}_{j =1}^J \subseteq \calQ_B^0$ as follows.

				Let
				\begin{align}
						t_{1}  \coloneqq \sup\{ t \in [0,1] \colon \tilde{\gamma}(t) \in \partial \unionreg_{Q_0}^0\} < 1
				\end{align}
				and $Q_1 \in \calQ_B^0$ be any cube such that $\tilde{\gamma}(t_1) \in Q_1.$ Inductively, suppose we have defined $\{t_1,\dots,t_j\}$ and $\{Q_1,\dots,Q_j\}$ for some $j \in \N$. If $\tilde{\gamma}(1) \in \unionreg_{Q_{j}}^0$ terminate the construction and set $J \coloneqq j.$ Otherwise, let
				\begin{align}
					t_{j+1}  \coloneqq \sup\{ t \in [0,1] \colon \tilde{\gamma}(t) \in \partial \unionreg_{Q_j}^0\} < 1
				\end{align}
				and $Q_{j+1} \in \calQ_B^0$ be any cube such that $\tilde{\gamma}(t_{j+1}) \in Q_{j+1}.$ The sequence constructed above satisfies
				\begin{align}\label{e:t_j}
					\tilde{\gamma}(t_j) \in \partial \unionreg_{Q_{j-1}}^0 \cap \unionreg_{Q_j}^0 \quad \mbox{ and }  \quad \tilde{\gamma}(t) \not\in \unionreg_{Q_{j-1}}^0
				\end{align}
				for each $j \in \{1,\dots,J\}$ and $t  \geq t_j$. This implies that $\{Q_j\}$ is a collection of mutually distinct cubes in $\calQ_B^0.$ Thus, the construction terminates at some
				\begin{align}
					J \leq |\calQ_B^0| \lesssim_{\Cregularity , M} 1
				\end{align}
                (using Lemma \ref{l:718})
				at which point it satisfies
				\begin{align}\label{e:gamma(1)}
					\tilde{\gamma}(1) \in \unionreg_{Q_J}^0 \cap \partial \metricreg_B .
				\end{align}
				By assumption and since $\calQ_B^0 \subseteq \calM'$, no pair of distinct domains in $\{\metricreg_B\} \cup \{\unionreg_{Q_j}^0\}_{j=1}^J$ are nested. Since they are all Jordan domains, this, the first part of \eqref{e:t_j}, and \eqref{e:gamma(1)} imply
				\begin{align}\label{e:boundaries-intersect}
					\partial \unionreg_{Q_{j-1}}^0 \cap \partial \unionreg_{Q_j}^0 \neq\emptyset \quad \mbox{ and } \quad\partial \unionreg_{Q_J}^0  \cap \partial \metricreg_B  \neq\emptyset.
				\end{align}

				To define the curve $\gamma$ (as in the statement of the lemma), let $\{z_j\}_{j=0}^J$ be a sequence of points such that $z_0 \coloneq x$, $z_j \in \partial \unionreg_{Q_{j-1}}^0 \cap \partial \unionreg_{Q_j}^0$ for $j \in \{1,\dots,J-1\},$ and $z_J \in \partial \unionreg_{Q_J}^0 \cap \partial \metricreg_B$, which exists by \eqref{e:boundaries-intersect}. For $j \in \{0,\dots,J-1\},$ let
				\begin{align}
					\gamma_j \colon \left[ \frac{j}{J+1} , \frac{j+1}{J+1} \right] \to \partial \unionreg_{Q_j}^0
				\end{align}
				be a curve from $z_j$ to $z_{j+1}$, and let
				\begin{align}
					\gamma_J \colon \left[ \frac{J}{J+1} , 1\right] \to \partial \unionreg_{Q_J}^0
				\end{align}
				be a curve from $z_J$ to $\partial H.$ The curve $\gamma$ defined by
				\begin{align}
					\gamma(t) = \gamma_j(t) \mbox { for } t \in \left[ \frac{j}{J+1} , \frac{j+1}{J+1} \right]
				\end{align}
				satisfies the conclusion of the lemma in the case $N=0$, as required. \end{proof}

			\begin{proof}[Proof of Lemma \ref{l:B-length-bound}]

                We prove \eqref{e:dist-boundary}.  Fix some
				\begin{align}
					x \in \bigcup_{R \in \calM'} \partial \unionreg_R^N \cap \metricreg_B.
				\end{align}
				Let $\Gamma = \gamma([0,1]),$ with $\gamma$ as in Lemma \ref{l:claim2}. Then, $\Gamma$ is a connected set containing $x$, intersecting $\partial \metricreg_B$ and satisfying
				\begin{align}
					\calH^1(\Gamma) \leq \sum_{Q \in \calQ_B^N} \calH^1(\partial \unionreg_Q^N \cap \metricreg_B) \lesssim_{\Cregularity , M , N} r_B,
				\end{align}
				where the final inequality follows from \eqref{e:main-interation-UR} and \eqref{e:bounded-cubes-bubble}. Inequality \eqref{e:dist-boundary} follows immediately from this.
			\end{proof}

			\begin{proof}[Proof of Proposition \ref{l:large-cubes}]
				Let $B \subseteq \Ctopball B_{Q(S)}$ satisfy the hypotheses of Proposition \ref{l:large-cubes} and choose $\alpha$ small enough such that the conclusion of Lemma \ref{l:B-length-bound} holds. By Lemma \ref{l:main-iteration}, $(X,d^N)$ is quasiconvex with constant depending only on $N$. Thus, $\metricreg_B$ is a Jordan domain containing $B$ with $\diam(\partial \metricreg_B) \lesssim_N r_B$ and it suffices to show
				\begin{align}\label{e:x-boundary}
					{\dist}(x,\partial \metricreg_B) \lesssim_{\Cregularity , M , N} r_B
				\end{align}
				for each $x \in \metricreg_B$ (recall that $N$ depends only on $\Cregularity$). 
                We will show
                \begin{align}\label{e:x-boundaryhat}
					{\dist}(x,\partial \metrichatreg_B) \lesssim_{\Cregularity , M , N} r_B
				\end{align}
                for each $x \in \metrichatreg_B$ (which is stronger, by quasiconvexity).
                To see that this holds, let $Q \in \calM'$ such that $x \in \unionreg_Q^N$ (which exists by Lemma \ref{l:covers-CB_Q}).

Take $\Gamma$ to be a curve constructed from $\partial \metrichatreg_B$ with the portions outside $U_Q^N$ replaced by pieces of $\partial  U_Q^N$. Since $x\in \metrichatreg_B\cap U_Q^N$, each such replacement keeps $x$ inside the constructed curve (i.e. $x \in H_\Gamma$). Moreover, there are at most countably many such replacements.  This  gives $\diam_N(\Gamma) \lesssim_N r_B$.

            By Lemma \ref{l:main-iteration} \eqref{b:diam}, 
            $\dist(x,\Gamma) \lesssim_N \diam(\Gamma)$.
            Let $x'\in \Gamma$ be such that 
            			\begin{align}
				d^N(x,x') = \dist(x,\Gamma) \lesssim_N \diam(\Gamma) \lesssim_N r_B.
			\end{align}
			If $x' \in \partial \metricreg_B$, we are done. If instead, $x' \in \partial \unionreg_Q^N,$ \eqref{e:dist-boundary} implies $\dist(x',\partial \metricreg_B) \leq C r_B$ for some $C = C(\Cregularity , M , N)$ and an application of the triangle inequality finishes the proof.

		\end{proof}

\subsection{\texorpdfstring{The $d_S$ metric and global LLC estimates}{The metric dS}}\label{s:global-LLC-check}
We now combine the constructions of all previous sections to prove Proposition \ref{p:LLC-UR-2}.

Let
\[B^N \coloneqq B_{d^N}(x_{Q(S)},4\ell(Q(S)))\]
 be a ball in $(X,d^N)$ and
 \[H(S) = \metrichatreg_{B^N} \mbox{ and } \Gamma(S) = \boundaryhatreg_{B^N}\]
where $\metrichatreg_B$ and $\boundaryhatreg_B$ are as in Proposition \ref{l:chord-arc} with respect to the metric space $(X,d^N).$ Since every $Q \in \calM$ satisfies $\ell(Q) \lesssim_{\Ctopball} \tau \ell(Q(S)),$ it follows from Lemma \ref{l:detaled-distance-change} that
\begin{align}\label{e:contains-3B_Q(S)}
	3B_{Q(S)} \subseteq H(S) \subseteq (\Ctopball/2) B_{Q(S)}
\end{align}
so long as $\tau = \tau(N,M)$ is small enough and $\Ctopball = \Ctopball(M,N)$ is large enough. 
Identifying $X \setminus H(S)$ with $\Gamma(S) \times [1,\infty),$ let
\begin{align}
	\Gamma(S,\lambda) = \Gamma(S) \times \{\lambda\},
\end{align}
so that $\Gamma(S) = \Gamma(S,1)$. Each $\Gamma(S,\lambda)$ is chord-arc with constant depending only on $N$.

We modify the metric one last time using Lemma \ref{l:outside-is-concrete} with $H=H(S)$ and $\Gamma=\Gamma(S)$. We call the resulting metric space $(X_S,d_S)$ (recall that the underlying space $X_S=X$).
We have
\begin{align}\label{e:lower-diam-gamma}
	\diam_{d_S}(\Gamma(S,\lambda)) \sim_{M,N} \lambda \ell(Q(S)).
\end{align}
To see \eqref{e:lower-diam-gamma}, one uses Lemma \ref{l:boundary-Jordan-domains}, Proposition \ref{l:small-cubes}, Proposition \ref{l:large-cubes} and \eqref{e:contains-3B_Q(S)} in the case that $\lambda = 1$, and one uses this first case and the specific structure of $d_S$ outside $H(S)$ in the case that $\lambda > 1.$ If $H(S,\lambda)$ is the Jordan domain bounded by $\Gamma(S,\lambda)$, then
\begin{align}\label{e:diameter-bound-H(S)}
	\diam_{d_S}(H(S,\lambda)) \lesssim_{M,N} \lambda \ell(Q(S))
\end{align}
for each $\lambda \in [1,\infty).$ \\

The following completes the proof of Proposition \ref{p:LLC-UR-2}.

\begin{prop}\label{p:dS-LLC}
	If $S$ is a stopping time as follows equation \eqref{e:former-lgood-nbr}  and $(X_S,d_S)$ is the metric space as above,  then $(X_S,d_S)$ is homeomorphic to $\R^2,$ Ahlfors 2-regular, and LLC with constants depending on 
    the Ahlfors regularity constant of $(X,d)$ and $M$ as in Definition \ref{d:WLLC}. 
    For each $\eta > 0$, if $\tau = \tau(\eta,M,N)$ is sufficiently small, then
	\begin{align}\label{e:distortion-est}
		| d_S(x,y) - d(x,y) | \leq \eta \ell(Q)
	\end{align}
	for each $Q \in S$ and $x,y \in 3B_Q.$
\end{prop}

\begin{proof}
	If $Q \in S$, then $\ell(R) \lesssim \tau \ell(Q)$ for each $R \in \calM$ such that $R \cap 3B_Q \neq\emptyset.$ It then follows from Lemma \ref{l:detaled-distance-change} that \eqref{e:distortion-est} holds with $d^N$ in place of $d_S$ so long as $\tau = \tau(\eta,M,N)$ is sufficiently small. The estimate for $d_S$ follows from \eqref{e:contains-3B_Q(S)} since then $d_S$ agrees with $d^N$ on $3B_{Q(S)}.$

	Since $(X,d^N)$ is homeomorphic to $\R^2$ and upper Ahlfors 2-regular, Lemma \ref{l:outside-is-concrete} implies the same is true of $(X_S,d_S)$. By Lemma \ref{l:LLC-LR}, it will be lower Ahlfors 2-regular once we show that it is LLC, which is the goal for the remainder of the proof.

	Let $B=B_{d_S}(x_0,r_0)\subset X_S$ be a ball.
	First suppose that $B\cap H(S)=\emptyset$.
	Using Lemma \ref{l:outside-is-concrete} we may contract $B$ inside $AB$ (with respect to to the $d_S$ metric), for some $A$ depending on the chord-arc constant of $\Gamma$. It follows from Proposition \ref{l:chord-arc} that $A = A(N).$

	Now suppose $B\cap H(S)\neq\emptyset$.
	By increasing the radius and re-centering on a point in this intersection, it suffices to consider the case that $x_0\in H(S)$. Let $\beta > 0$ (to be chosen sufficiently small below depending on $M$ and $N$).
    We will consider two cases: $4r_0 > \beta \ell(Q(S))$ and $4r_0 \leq \beta \ell(Q(S))$.
    
    First suppose that $4r_0 > \beta \ell(Q(S))$ and let $\lambda_B = \max\{ 1 , r_0/ \ell(Q(S))\}.$ It is easy to check that $B \subseteq H(S,\lambda_B).$ By \eqref{e:diameter-bound-H(S)}, we have
	\begin{align}
		H(S,\lambda_B) \subseteq B_{d_S}(x_{0} , C\lambda_B\ell(Q(S)))
	\end{align}
	for some $C = C(M,N)$. Since $\lambda_B \ell(Q(S)) \lesssim_\beta r_0$ and $\beta = \beta(M,N)$, we have that $B$ is contractible in $AB$ for some $A = A(M,N).$
    
    Now suppose that $4r_0 \leq \beta \ell(Q(S)).$ Let $B'$ be a ball centered at $x_0$ with radius $r_1 =4 r_0$ with respect to the metric $d^N$. For this choice of radius, the left-most inclusion in \eqref{e:contains-3B_Q(S)} implies $B' \subseteq \Ctopball B_{Q(S)}.$ Thus, by Proposition \ref{l:small-cubes} and Proposition \ref{l:large-cubes}, $B'$ is contractible in $A'B'$ for some $A' = A(\Cregularity,M,N)$. Let $\Omega_{B'}$ be the chord arc domain guaranteed by the contractibility of $B'$ with respect to $d^N$.

	Suppose $\Omega_{B'} \subseteq H(S)$. Then we claim that the  $d_S$ ball $B \subseteq \Omega_{B'}$.
	Assuming this for the moment, recalling that $d_S=d_N$ on $\overline{H(S)}$, it follows that $\diam_{d_S}(\Omega_{B'}) \lesssim r_0$, which implies $B$ is contractible in $AB$ for some $A = A(M,N).$ To see the claim, suppose towards a contradiction that there exists $y \in B \setminus \Omega_{B'}.$ It must be that $y \in B \setminus H(S)$, otherwise $d_N(x_0,y) = d_S(x_0,y) \leq 2r_0$, which implies $y \in B'$ and contradicts the fact that $B' \subseteq \Omega_{B'}.$
	However, if $y \in B \setminus H(S)$, recalling that $d_S$ is obtained (Lemma \ref{l:outside-is-concrete} and the paragraph preceding Proposition \ref{p:dS-LLC}) by gluing along $\Gamma(S)$, there exists a point $z \in \Gamma(S)$ such that $d_N(x_0,z) = d_S(x_0,z) \leq d_S(x_0,y) \leq 2r_0$. Hence, $z \in B' \cap \Gamma(S) \subseteq \Omega_{B'} \cap \Gamma(S)$, which contradicts the assumption that $\Omega_{B'} \subseteq H(S)$, the latter being an open set.

	Suppose instead that $\Omega_{B'} \not \subseteq H(S).$
	Let $I\subset \Gamma(S)$ be the smallest interval containing a $2r_0$ neighborhood of 
    $\Gamma(S)\cap \Omega_{B'}$.
	We have $\diam_{d_S}(I)\lesssim r_0$ (since $d_S=d_N$ on $\Gamma(S)$). 
    For $\beta$ sufficiently small, \eqref{e:lower-diam-gamma} implies that $I$ is a strict subset of $\Gamma(S)$.	Let $R_{I}$ be as in equation \eqref{e:RJ-def}, which has $\diam_{d_S}(R_{I})\lesssim r_0$.
	Moreover, $\partial R_{I} \supset I$ and, for each $x \in I$, there exists $r > 0$ such that
	\begin{align}\label{e:R_I-ball}
		B_{d_S}(x,r) \cap (X \setminus \overline{H(S)}) \subseteq R_{I}.
	\end{align}
	Define
	\begin{align}
		F \coloneqq R_{I} \cup (\overline{H(S)} \cap \Omega_{B'}) .
	\end{align}

	\noindent\textbf{Claim 1.} The set $F$ is open, connected, and $B \subseteq F.$ \\[-0.5em]

	The fact that $B \subseteq F$ is immediate from the definition of $I$ and $R_{I}.$ To see that $F$ is open, we fix $x \in F$ and find $r > 0$ such that $B_{d_S}(x,r) \subseteq F.$ If $x \in R_I \cup (H(S) \cap \Omega_{B'})$, this is clear. Thus,  we will assume $x \in \Gamma(S) \cap \Omega_{B'}.$ Since $\Omega_{B'}$ is open, there exists $r_1 > 0$ such that $B_{d_S}(x,r_1) \cap \overline{H(S)} \subseteq \overline{H(S)} \cap \Omega_{B'}.$ By \eqref{e:R_I-ball} (recalling that $\Gamma(S) \cap \Omega_{B'} \subseteq I$), there exists $r_2 > 0$ such that $B_{d_S}(x,r_2) \cap (X \setminus \overline{H(S)}) \subseteq R_I.$  Thus, if $r = \min\{r_1,r_2\},$ then $B_{d_S}(x,r) \subseteq F,$ as required.

	To see that $F$ is connected, we fix $y \in R_I$ and show that any point $z \in F$ can be connected to $y$ by a path contained in $F$. If $z \in R_I \cup (\Gamma(S) \cap \Omega_{B'}) \subseteq R_I \cup I,$ this is clear from the definition of $R_I.$ Suppose, then, that $z \in H(S) \cap \Omega_{B'}.$ Recall that $\Omega_{B'} \cap \Gamma(S) \neq\emptyset$ by assumption. Since $\Omega_{B'}$ is open and connected, there exists a $\gamma_1 \subseteq \overline{H(S)} \cup \Omega_{B'}$ connecting $z$ to a point $z' \in \Gamma(S) \cap \Omega_{B'}.$ The first case then finishes the proof of Claim 1. \\[-0.5em]

	Now let
	\begin{align}
		F' = (\overline{F})^o \mbox{ and } K = \partial F'\subset \partial F.
	\end{align}
	It is easy to check that $\calH^1(K) < \infty$ and $\diam(K) \lesssim r_0.$ Moreover, we have the following. \\[-0.5em]

	\noindent\textbf{Claim 2.} There exists a Jordan domain $G$ with $\partial G \subseteq K$ such that $F \subseteq G.$ \\[-0.5em]

	To see this, let $U$ be the unbounded component of $X \setminus \overline{F}.$ Since $F$ is bounded, $U$ is also the unbounded component of $X\setminus K$. Claim 2 now follows from Lemma \ref{l:jordan-domain}.  \\[-0.5em]

	Claim 1 and Claim 2 imply $B \subseteq G.$ Since $G$ is contractible, it suffices to show that $\diam_{d_S}(G) \lesssim r_0.$ To verify this estimate, we first write $G = I \cup \bigcup_{j \in J} G_i$, where each $G_j$ is a Jordan domain such that $\partial G_j \subseteq I \cup K$ and either
	\begin{align}\label{e:prop-G_j}
		G_j \subseteq H(S) \quad \mbox{ or  } \quad G_j \subseteq X \setminus \overline{H(S)}.
	\end{align}
	If $j \in J$ satisfies the first condition in \eqref{e:prop-G_j}, it follows from the contractibility of balls in $(X,d^N)$ that $\diam_{d_S}(G_j) \lesssim \diam_{d_S}(\partial G_j).$ Since $\partial G_j \subseteq I \cup K,$ this implies $\diam(G_j) \lesssim r_0$. If $j \in J$ satisfies the second condition in \eqref{e:prop-G_j}, it easy to check from the explicit formula for $d_S$ in $X \setminus H(S)$ that also $\diam(G_j) \lesssim \diam(\partial G_j) \lesssim r_0$. 
    Since $\partial G_j \subseteq I \cup K$ for each $j \in J,$ this implies $\diam(G) \lesssim r_0,$ as required. \\

\end{proof}

\bibliography{Ref.bib}

\begin{thebibliography}{CGLT16}

\bibitem[AS18]{azzam2018analyst}
J.~Azzam and R.~Schul.
\newblock An analyst's traveling salesman theorem for sets of dimension larger
  than one.
\newblock {\em Math. Ann.}, 370(3):1389--1476, 2018.

\bibitem[Bat22]{bate2022characterising}
D.~Bate.
\newblock Characterising rectifiable metric spaces using tangent spaces.
\newblock {\em Invent. Math.}, 230(3):995--1070, 2022.

\bibitem[Bat25]{uniform1}
D.~Bate.
\newblock On 1-regular and 1-uniform metric measure spaces.
\newblock Preprint, {arXiv}:2501.05920, 2025.

\bibitem[Bes28]{besicovitch1928fundamental}
A.~S. Besicovitch.
\newblock On the fundamental geometrical properties of linearly measurable
  plane sets of points.
\newblock {\em Math. Ann.}, 98:422--464, 1928.

\bibitem[Bes38]{besicovitch1938fundamental}
A.~S. Besicovitch.
\newblock On the fundamental geometrical properties of linearly measurable
  plane sets of points. {II}.
\newblock {\em Math. Ann.}, 115:296--329, 1938.

\bibitem[BHS23]{bate2023uniformly}
D.~Bate, M.~Hyde, and R.~Schul.
\newblock {U}niformly rectifiable metric spaces: {L}ipschitz images,
  {B}i-lateral {W}eak {G}eometric {L}emma and {C}orona {D}ecompositions.
\newblock {\em arXiv preprint arXiv:2306.12933}, 2023.

\bibitem[CGLT16]{chousionis2016square}
V.~Chousionis, J.~Garnett, T.~Le, and X.~Tolsa.
\newblock Square functions and uniform rectifiability.
\newblock {\em Trans. Am. Math. Soc.}, 368(9):6063--6102, 2016.

\bibitem[Chr90]{christ1990b}
M.~Christ.
\newblock A {{\(T(b)\)}} theorem with remarks on analytic capacity and the
  {Cauchy} integral.
\newblock {\em Colloq. Math.}, 60/61(2):601--628, 1990.

\bibitem[Dav88]{david1988morceaux}
G.~David.
\newblock Morceaux de graphes {L}ipschitziens et int{\'e}grales singuli{\`e}res
  sur une surface.
\newblock {\em Rev. Mat. Iberoam.}, 4(1):73--114, 1988.

\bibitem[Dav16]{david2016bi}
G.~C. David.
\newblock Bi-{Lipschitz} pieces between manifolds.
\newblock {\em Rev. Mat. Iberoam.}, 32(1):175--218, 2016.

\bibitem[DS91]{david1991singular}
G.~David and S.~Semmes.
\newblock {\em Singular integrals and rectifiable sets in {{\(R^ n\)}}.
  {Au}-del{\`a} des graphes {L}ipschitziens}, volume 193 of {\em
  Ast{\'e}risque}.
\newblock Soci{\'e}t{\'e} Math{\'e}matique de France, 1991.

\bibitem[DS93]{david1993analysis}
G.~David and S.~Semmes.
\newblock {\em Analysis of and on uniformly rectifiable sets}, volume~38 of
  {\em Math. Surv. Monogr.}
\newblock American Mathematical Society, 1993.

\bibitem[Fed69]{federer1969geometric}
H.~Federer.
\newblock {\em Geometric measure theory}.
\newblock Springer Berlin, Heidelberg, 1969.

\bibitem[FV25]{MR4963423}
K.~F\"{a}ssler and I.~Violo.
\newblock On various {C}arleson-type geometric lemmas and uniform
  rectifiability in metric spaces: {P}art 1.
\newblock {\em Rev. Mat. Iberoam.}, 41(6):2003--2054, 2025.

\bibitem[Hah07]{Ha-AR}
I.~Hahlomaa.
\newblock Curvature integral and {L}ipschitz parametrization in 1-regular
  metric spaces.
\newblock {\em Ann. Acad. Sci. Fenn. Math.}, 32(1):99--123, 2007.

\bibitem[HM12]{hytonen2012non}
T.~Hyt{\"o}nen and H.~Martikainen.
\newblock Non-homogeneous {{\(Tb\)}} theorem and random dyadic cubes on metric
  measure spaces.
\newblock {\em J. Geom. Anal.}, 22(4):1071--1107, 2012.

\bibitem[Kir94]{kirchheim1994rectifiable}
B.~Kirchheim.
\newblock Rectifiable metric spaces: {Local} structure and regularity of the
  {Hausdorff} measure.
\newblock {\em Proc. Am. Math. Soc.}, 121(1):113--123, 1994.

\bibitem[Kra25]{krandel2024weak}
Jared Krandel.
\newblock Weak {C}arleson conditions in uniformly rectifiable metric spaces:
  the {WCD} and $\alpha$ numbers.
\newblock {\em International Mathematics Research Notices}, 2025(23), 2025.

\bibitem[KS22]{krandel2021iterating}
J.~Krandel and R.~Schul.
\newblock Iterating the big-pieces operator and larger sets.
\newblock {\em Bulletin of the London Mathematical Society}, 54(6):2151--2161,
  2022.

\bibitem[Mar61]{marstrand1961hausdorff}
J.~M. Marstrand.
\newblock Hausdorff two-dimensional measure in {$3$}-space.
\newblock {\em Proc. Lond. Math. Soc. (3)}, 11:91--108, 1961.

\bibitem[Mat75]{mattila1975hausdorff}
P.~Mattila.
\newblock Hausdorff {$m$} regular and rectifiable sets in {$n$}-space.
\newblock {\em Trans. Amer. Math. Soc.}, 205:263--274, 1975.

\bibitem[MS21]{miller2021axiomatic}
J.~Miller and S.~Sheffield.
\newblock An axiomatic characterization of the {Brownian} map.
\newblock {\em J. {\'E}c. Polytech., Math.}, 8:609--731, 2021.

\bibitem[Pom85]{pommerenke1985continuity}
C.~Pommerenke.
\newblock On the boundary continuity of conformal maps.
\newblock {\em Pac. J. Math.}, 120:423--430, 1985.

\bibitem[Pre87]{preiss1987geometry}
D.~Preiss.
\newblock Geometry of measures in {{\(R^ n:\)}} {Distribution}, rectifiability,
  and densities.
\newblock {\em Ann. Math. (2)}, 125:537--643, 1987.

\bibitem[Sch07]{Schul-AR}
R.~Schul.
\newblock Ahlfors-regular curves in metric spaces.
\newblock {\em Ann. Acad. Sci. Fenn. Math.}, 32(2):437--460, 2007.

\bibitem[Sch09]{Schul-lip-bilip}
R.~Schul.
\newblock Bi-{L}ipschitz decomposition of {L}ipschitz functions into a metric
  space.
\newblock {\em Rev. Mat. Iberoam.}, 25(2):521--531, 2009.

\bibitem[Tol15]{tolsa2015uniform}
X.~Tolsa.
\newblock Uniform measures and uniform rectifiability.
\newblock {\em J. Lond. Math. Soc., II. Ser.}, 92(1):1--18, 2015.

\bibitem[Wa{\.z}27]{wazewski1927kontinua}
T.~Wa{\.z}ewski.
\newblock Kontinua prostowalne w zwi{\k{a}}zku z funkcjami i odwzorowaniami
  absolutnie ci{\k{a}}g{\l}emi ({R}ectifiable continua in connection with
  absolutely continuous functions and mappings).
\newblock {\em Dodatek do Rocznika Polskiego Towarzystwa Matematycznego
  (Supplement to the Annals of the Polish Mathematical Society)}, pages 9--49,
  1927.

\bibitem[Wil70]{willard1970general}
S.~Willard.
\newblock General topology.
\newblock Addison-{Wesley} {Series} in {Mathematics}. {Reading}, {Mass}. etc.:
  {Addison}-{Wesley} {Publishing} {Company}. {XII}, 369 p. (1970)., 1970.

\end{thebibliography}
\bibliographystyle{alpha}

\end{document}